\RequirePackage[l2tabu,orthodox,abort]{nag}

\documentclass[
11pt,
a4paper,
reqno
]
{amsart}

\usepackage{xcolor}
\usepackage[all,error]{onlyamsmath}
\usepackage[a4paper,left=3cm,right=3cm,top=3cm,bottom=3cm]{geometry}
\usepackage[T1]{fontenc}
\usepackage[utf8]{inputenc}
\usepackage[strict=true]{csquotes}
\usepackage{microtype}

\usepackage{amsmath}
\usepackage{amsfonts}
\usepackage{amssymb}
\usepackage{amsthm}
\usepackage{enumitem}
\usepackage{mathtools}

\theoremstyle{plain}

\newtheorem{theorem}{Theorem}[section]
\newtheorem{proposition}[theorem]{Proposition}
\newtheorem{lemma}[theorem]{Lemma}
\newtheorem{corollary}[theorem]{Corollary}
\newtheorem*{kendall}{Kendall's Markov group conjecture}
\newtheorem*{huijsmanspagter}{Huijsmans--de~Pagter problem}

\theoremstyle{definition}

\newtheorem{example}[theorem]{Example}
\newtheorem{remark}[theorem]{Remark}

\numberwithin{equation}{section}

\usepackage{needspace}

\newcounter{stepgroup}
\newcounter{step}

\newcommand{\step}[1][]{%
  \par\smallskip
  \Needspace{3\baselineskip}
  \noindent\refstepcounter{step}\textbf{Step \arabic{step}.}%
  \if\relax\detokenize{#1}\relax\else\ #1\fi
  \par\smallskip\nobreak
  \noindent\ignorespaces
}
\newcommand{\resetsteps}{\stepcounter{stepgroup}\setcounter{step}{0}}

\newcommand{\N}{\mathbb{N}}
\newcommand{\R}{\mathbb{R}}

\newcommand{\Q}{\mathbb{Q}}
\newcommand{\C}{\mathbb{C}}
\renewcommand{\P}{\mathbb{P}}
\newcommand{\E}{\mathbb{E}}
\newcommand{\cF}{\mathcal{F}}
\newcommand{\cG}{\mathcal{G}}

\newcommand{\cL}{\mathcal{L}}
\newcommand{\haQ}{\widehat{Q}}
\newcommand{\haS}{\widehat{S}}
\newcommand{\haX}{\widehat{X}}

\newcommand{\ind}{\mathbf{1}}
\newcommand{\e}{\mathrm{e}}
\newcommand{\dd}{\mathop{}\!\mathrm{d}}

\DeclareMathOperator{\re}{Re}

\DeclarePairedDelimiter{\lrp}{\lparen}{\rparen}
\DeclarePairedDelimiter{\lrb}{\lbrack}{\rbrack}

\DeclarePairedDelimiter{\set}{\lbrace}{\rbrace}
\DeclarePairedDelimiter{\abs}{\lvert}{\rvert}
\DeclarePairedDelimiter{\norm}{\lVert}{\rVert}

\DeclarePairedDelimiter{\ceil}{\lceil}{\rceil}
\DeclarePairedDelimiter{\floor}{\lfloor}{\rfloor}

\makeatletter
\newcommand{\kendallprop}[1]{\expandafter\@kendallprop\csname c@#1\endcsname}
\newcommand{\@kendallprop}[1]{\ifcase#1\or U\or F\or G\fi}
\AddEnumerateCounter{\kendallprop}{\@kendallprop}{G}
\makeatother
\setlist{itemsep=\smallskipamount}

\usepackage[colorlinks,allcolors=blue]{hyperref}
\usepackage{orcidlink}

\makeatletter
\let\mgc@setref@link\Hy@setref@link
\def\mgc@anchorprefix#1.#2\@nil{#1}
\def\mgc@itemprefix{Item}
\def\Hy@setref@link#1#2#3#4#5#6\@nil#7{%
  \edef\mgc@prefix{\mgc@anchorprefix#4.\@nil}%
  \ifx\mgc@prefix\mgc@itemprefix
    \expandafter\@firstoftwo
  \else
    \expandafter\@secondoftwo
  \fi
  {\textup{(\hyper@@link{#5}{#4}{#1})}}%
  {\mgc@setref@link{#1}{#2}{#3}{#4}{#5}#6\@nil{#7}}%
}
\makeatother

\title[The Markov group conjecture and the Huijsmans--de~Pagter problem]
  {The Markov group conjecture and\\ the Huijsmans--de~Pagter problem}
\author[Adam Gregosiewicz]{Adam Gregosiewicz\orcidlink{0000-0002-6702-8505}}
\address{%
  Lublin University of Technology\\
  Nadbystrzycka 38 D\\
  20-618 Lublin\\
  Poland}
\email{a.gregosiewicz@pollub.pl}
\date{}

\begin{document}

\begin{abstract}
Let \( T \) be a Markov semigroup on \( \ell^1 \) with generator \( A \).
We prove that \( A \) is bounded if and only if there exist \( a > 0 \) and
\( c \in (0,1] \) such that \( \norm{ T(a)x } \ge c\norm{ x } \) for every
vector \( x \) of zero mass.
This settles Kendall's Markov group conjecture, which asserts that \( A \) is
bounded whenever \( T \) extends to a strongly continuous group.
The same lower-bound criterion holds for real contraction semigroups and for
positive semigroups.
Our proof rests on a sharp bound on the exit rates of a Markov chain.
We derive it by comparing the distributions of the chain at a fixed time with
and without its first holding time.

As a quantitative strengthening of Kendall's conjecture, we establish the
two-sided estimate \( \log M \le a\norm{ A } \le M - 1 \) for every Markov group
\( T \) and all \( a > 0 \), where \( M = \norm{ T(-a) } \).
This estimate remains valid for strongly continuous groups on real \( \ell^1 \)
that are contractive for positive times.
In particular, \( a\norm{ A } \sim \log M \) as \( M \to 1^+ \).
We show, however, that \( M - 1 \) cannot in general be replaced by
\( C\log M \), even if \( C \) depends on \( T \).

Our counterexample to this logarithmic upper bound also gives a negative answer
to a long-standing question of Huijsmans and de~Pagter.
They asked whether a positive operator \( P \) on a Banach lattice must dominate
the identity if \( \sigma(P) = \set{ 1 } \).
We construct an irreducible stochastic matrix \( P \) on \( \N \) with spectrum
\( \set{ 1 } \) and a zero diagonal entry.
Thus \( P \) dominates no positive multiple of \( I \).
The compact operator \( A = P - I \) has norm two and spectrum \( \set{ 0 } \),
and it generates a Markov group with \( \log M = o(a) \) as \( a \to +\infty \).
\end{abstract}

\maketitle

\section{Introduction}
\label{sec:introduction}

Markov semigroups on \( \ell^1 \) describe how the distributions of
continuous-time Markov chains on a countable state space evolve.
Every such semigroup with a bounded generator extends to a strongly continuous
group of bounded operators.
In 1967 Kendall~\cite[p.~166]{kendall:markov:1967} asked whether the converse
holds.

\begin{kendall}
If a Markov semigroup on \( \ell^1 \) extends to a strongly continuous group of
bounded operators, then its generator is bounded.
\end{kendall}

We prove a quantitative strengthening of Kendall's conjecture
(Theorem~\ref{thm:main}).
For a Markov group \( T = (T(t))_{t \in \R} \) on \( \ell^1 \) with generator
\( A \), we obtain
\[
\log\norm{ T(-a) } \le a\norm{ A } \le \norm{ T(-a) } - 1,
\qquad a > 0.
\]
The two bounds agree to first order as \( \norm{ T(-a) } \to 1^+ \).
This raises two natural questions.
Can we replace the upper bound by \( C\log\norm{ T(-a) } \) with a universal
constant \( C > 0 \)?
Can we do so if \( C \) may depend on \( T \) but not on \( a \)?

Both questions have negative answers.
We show in Section~\ref{sec:logarithmic-problem} that the second question is
equivalent to asking whether the identity is the only stochastic matrix on
\( \N \) with spectrum \( \set{ 1 } \).
The search for a counterexample revealed an unexpected connection with a
long-standing problem in the spectral theory of positive operators, posed by
Huijsmans and
de~Pagter~\cite[Problem~11, Question~1]{huijsmans:luxemburg:positive:1992}.

\begin{huijsmanspagter}
Let \( P \) be a positive operator on a Banach lattice with
\( \sigma(P) = \set{ 1 } \).
Does this imply \( P \ge I \), in the sense that \( P - I \) is positive?
\end{huijsmanspagter}

Under additional assumptions, the spectral condition \( \sigma(P) = \set{ 1 } \)
even implies that \( P = I \).
By a theorem of Gelfand~\cite[Satz~1]{gelfand:characters:1941}, an operator on a
complex Banach space with spectrum \( \set{ 1 } \) is the identity if its
integer powers are uniformly bounded in norm.
For lattice homomorphisms on a Banach lattice, the same conclusion holds without
any condition on the powers, by a theorem of Schaefer, Wolff and
Arendt~\cite[Corollary~2.2]{schaefer:wolff:arendt:1978}.
For general positive operators, however, this conclusion fails even in dimension
two.
Huijsmans and de~Pagter asked whether a positive operator with spectrum
\( \set{ 1 } \) must at least dominate~\( I \).

A stochastic matrix that dominates \( I \) must equal \( I \), since each
diagonal entry is at least one and each row sums to one.
In Theorem~\ref{thm:singleton} we construct an irreducible stochastic matrix
\( P \) on \( \N \) such that \( P - I \) is compact and \( P \) has a zero
diagonal entry.
The matrix \( P \) has the same spectrum as the identity, yet
\( \norm{ P - I } = 2 \), the largest possible distance of a contraction from
the identity.
This answers the Huijsmans--de~Pagter problem in the negative.
Moreover, for the Markov group \( T \) generated by \( A = P - I \), there is no
constant \( C > 0 \) such that \( a\norm{ A } \le C\log\norm{ T(-a) } \) for all
\( a > 0 \).

Kmita and Lizama~\cite{kmita:lizama:markov:2026} have recently given an
independent proof of Kendall's conjecture.
When I learnt of their preprint, an earlier draft of this paper was already
complete.
Section~\ref{sec:history} compares the two results and reviews earlier work on
both problems.

\section{Main results}
\label{sec:main-results}

We write \( \N = \set{ 1,2,\dotsc } \) and \( \N_0 = \N \cup \set{ 0 } \).
Unless otherwise stated, \( \ell^1 \) denotes the real or complex Banach lattice
\( \ell^1(\N) \).
The same convention applies to \( \ell^1(J) \) for other index sets \( J \).
We use \( \norm{ \, \cdot \, } \) for vector and induced operator norms and take
spectra over \( \C \), complexifying real operators when necessary.
For \( x = (x(k))_{k \in \N} \), we write \( x \ge 0 \) if all \( x(k) \) are
real and nonnegative.
We identify distributions on \( \N \) with \emph{probability vectors}, that is,
nonnegative vectors of norm one.
A bounded linear operator on \( \ell^1 \) is \emph{positive} if it preserves
nonnegativity and \emph{Markov} if it also preserves the norms of nonnegative
vectors.

We identify bounded operators on \( \ell^1(J) \) with matrices whose absolute
row sums are uniformly bounded, and use the same symbol for an operator and its
matrix.
We write \( (e_i)_{i \in J} \) for the standard basis of \( \ell^1(J) \).
For a bounded operator \( B = (b_{ij})_{i,j \in J} \), we have
\( b_{ij} = (Be_i)(j) \) and
\( \norm{ B } = \sup_{i \in J} \sum_{j \in J} \abs{ b_{ij} } \).
We write \( Bx \) in operator notation and \( xB \) in matrix notation,
regarding \( x \) as a row vector in the latter case.

\subsection{Bounded generators of Markov semigroups}
\label{sec:bounded-generators}

A \emph{strongly continuous semigroup} on a Banach space is a family
\( T = (T(t))_{t \ge 0} \) of bounded linear operators with \( T(0) = I \),
\( T(s + t) = T(s)T(t) \) for \( s,t \ge 0 \) and \( t \mapsto T(t)x \)
continuous for every \( x \).
For a strongly continuous \emph{group}, both \( s \) and \( t \) range over
\( \R \).
We define the \emph{generator} \( A \) of \( T \) by
\( Ax = \lim_{t \to 0^+} (T(t)x - x)/t \) on the domain \( D(A) \) of vectors
for which this limit exists in norm.
The generator is bounded exactly when \( T \) is continuous at zero in the
operator norm.
In that case \( T(t) = \e^{tA} \) for \( t \ge 0 \).
For background, see~\cite{engel:nagel:2000,pazy:semigroups:1983}.

On \( \ell^1 \), we call a strongly continuous semigroup or group \( T \)
\emph{Markov} if \( T(t) \) is Markov for every \( t \ge 0 \).
For a \emph{positive} semigroup we require only that each \( T(t) \) be
positive.

An operator \( P \) on \( \ell^1 \) is \emph{bounded below} on a subspace
\( Y \) if \( \norm{ Px } \ge c\norm{ x } \) for some \( c > 0 \) and all
\( x \in Y \).
For a Markov group \( T \), the operator \( T(a) \) is invertible and hence
bounded below on all of \( \ell^1 \) for every \( a > 0 \).
We write \( \ell^1_0 \) for the \emph{zero-mass} subspace of all
\( x \in \ell^1 \) with \( \sum_{k = 1}^{+\infty} x(k) = 0 \).
Our first theorem shows that a lower bound for \( T(a) \) on \( \ell^1_0 \) at a
single positive time implies that the generator \( A \) is bounded.

We estimate \( \norm{ A } \) first in terms of \( \norm{ T(-a) } \),
then in terms of the lower bound on \( \ell^1_0 \).
The latter involves the largest point mass of the Poisson distribution
with mean \( s > 0 \), namely
\[
h(s) = \max_{n \in \N_0} \e^{-s}\frac{s^n}{n!}.
\]
We set \( h(0) = 1 \).
By Lemma~\ref{lem:poisson-mode}, \( h\colon [0,+\infty) \to (0,1] \) is a
strictly decreasing bijection.

\begin{theorem}
\label{thm:main}
Let \( T \) be a Markov semigroup on \( \ell^1 \) with generator \( A \).
Then \( A \) is bounded if and only if \( T(a) \) is bounded below on
\( \ell^1_0 \) for some \( a > 0 \).
In this case \( T \) extends to a strongly continuous group, and for every
\( a > 0 \) we have
\[
\log M \le a\norm{ A } \le M - 1,
\]
with \( M = \norm{ T(-a) } \).

If \( a > 0 \) and \( c \in (0,1] \) are such that
\begin{equation}
\label{eq:lower-bound}
\norm{ T(a)x } \ge c\norm{ x },
\qquad x \in \ell^1_0,
\end{equation}
then
\[
a\norm{ A } \le 2\min\set{ h^{-1}(c), 1/c - 1 } \le 2(1/c - 1)
\qquad \text{and}
\qquad M \le 2/c - 1.
\]
For every \( a > 0 \) and \( c \in (0,1] \), there exists a Markov semigroup
satisfying~\eqref{eq:lower-bound} which attains the bound on \( M \) and, if
\( c \ge 1/\e \), also the bound \( a\norm{ A } \le 2h^{-1}(c) = 2\log(1/c) \).
\end{theorem}

Since every Markov group satisfies~\eqref{eq:lower-bound} with
\( c = 1/\norm{ T(-a) } \), Theorem~\ref{thm:main} proves Kendall's conjecture.

Every Markov semigroup is both positive and contractive.
On real \( \ell^1 \), either of these properties alone suffices for the
equivalence in Theorem~\ref{thm:main} to hold.
In the positive case the equivalence also holds on complex \( \ell^1 \)
(Theorems~\ref{thm:real-contractions} and~\ref{thm:positive}).

The pure birth process in Example~\ref{ex:pure-birth} attains the lower bound
\( \log M \) in Theorem~\ref{thm:main}.
The two bounds \( \log M \) and \( M - 1 \) are asymptotically equivalent as
\( M \to 1^+ \).
For large \( M \), however, \( a\norm{ A } \) can exceed any fixed multiple of
\( \log M \) (see Section~\ref{sec:singleton-intro}).

\subsection{The Huijsmans--de~Pagter problem and the logarithmic bound}
\label{sec:singleton-intro}

A matrix \( P = (p_{ij})_{i,j \in J} \) on a nonempty finite or countably
infinite set \( J \) is called \emph{stochastic} if each of its rows is a
probability vector.
Equivalently, \( P \) is a Markov operator on \( \ell^1(J) \).
We call \( P \) \emph{irreducible} if for every \( i,j \in J \) there is an
\( n \in \N \) such that \( (P^n)_{ij} > 0 \).

On a finite state space a stochastic matrix with spectrum \( \set{ 1 } \) must
be the identity, since its trace equals the number of states and no diagonal
entry exceeds one.

\begin{theorem}
\label{thm:singleton}
There exists an irreducible stochastic matrix \( P \) on \( \N \) such that
\( P - I \) is compact on \( \ell^1 \) and
\[
\sigma(P) = \set{ 1 },
\qquad p_{11} = 0.
\]
\end{theorem}

Since \( p_{11} = 0 \), this matrix dominates no positive multiple of \( I \),
giving a negative answer to the Huijsmans--de~Pagter problem.
The same example settles several other open questions about positive
contractions and Markov operators (see Sections~\ref{sec:history-singleton}
and~\ref{sec:singleton-consequences}).

Since the first row of \( P - I \) has norm two and \( \norm{ P } = 1 \), we
have \( \norm{ P - I } = 2 \).
For the Markov group \( T \) generated by \( A = P - I \), no constant
\( C > 0 \) yields the logarithmic~bound
\begin{equation}
\label{eq:logarithmic-bound}
a\norm{ A } \le C\log\norm{ T(-a) },
\qquad a > 0.
\end{equation}
By Corollary~\ref{cor:subexponential-inverse},
\( a^{-1}\log\norm{ T(-a) } \to 0 \) as \( a \to +\infty \).
Since \( \norm{ A } = 2 \), for each fixed \( C > 0 \) this group
violates~\eqref{eq:logarithmic-bound} for all sufficiently large \( a \).
By choosing a suitable finite irreducible chain, we can also make the bound fail
at \( a = 1 \) for any prescribed \( C > 0 \)
(Corollary~\ref{cor:finite-log-failure}).

We prove Theorem~\ref{thm:singleton} in Section~\ref{sec:singleton}
independently of our proof of Kendall's conjecture.

\subsection{Uniformly bounded exit rates of Markov chains}
\label{sec:bounded-exit-rates}

We now turn to the result on Markov chains that underlies our proof of
Theorem~\ref{thm:main}.
To motivate it, we first interpret the lower bound on \( T(a) \) in
probabilistic terms.

Under a Markov semigroup \( T \), an initial distribution \( \mu \) evolves to
\( T(a)\mu \) at time \( a \).
Since the difference of two probability vectors has mass zero,
condition~\eqref{eq:lower-bound} gives
\[
\norm{ T(a)\mu - T(a)\nu } \ge c\norm{ \mu - \nu }
\]
for all probability vectors \( \mu \) and \( \nu \).
In other words, the total variation distance (half the \( \ell^1 \) norm of the
difference) between \( T(a)\mu \) and \( T(a)\nu \) is at least \( c \) times
the distance between \( \mu \) and \( \nu \).

Conversely, every nonzero real vector of mass zero is a positive multiple of a
difference of probability vectors, as is seen by normalising its positive and
negative parts.
For complex \( x \) of mass zero, we apply the resulting inequality to
\( \re(\e^{\mathrm{i}\theta}x) \) and integrate over \( [0,2\pi] \), using
\( \int_0^{2\pi} \abs{ \re(\e^{\mathrm{i}\theta}z) }\dd\theta = 4\abs{ z } \)
coordinatewise.
Thus the two conditions are equivalent with the same constant \( c \).

In our main probabilistic result, we consider just two initial distributions for
each state with positive exit rate.
One is the point mass at that state, and the other is the distribution of the
state reached at the first jump.
Starting the clock at that jump amounts to deleting the first holding time.
Suppose that for some \( a > 0 \) and \( c \in (0,1] \) the two resulting
distributions at time \( a \) are at least \( c \) apart in total variation
(equivalently, at least \( 2c \) apart in \( \ell^1 \)) for every such starting
state.
We show that this condition alone implies a uniform bound on the exit rates.

A \emph{\( Q \)-matrix} on a nonempty finite or countably infinite set \( J \)
is a real matrix \( Q = (q_{ij})_{i,j \in J} \) with \( q_{ij} \ge 0 \) for
\( i \ne j \) and
\[
\sum_{j \ne i} q_{ij} \le -q_{ii},
\qquad i \in J.
\]
The matrix is \emph{conservative} if equality holds for every \( i \in J \).
The finite numbers \( q_i = -q_{ii} \) are called \emph{exit rates}.
For \( i \ne j \), we call \( q_{ij} \) the \emph{jump rate} from \( i \) to
\( j \).
For the jump-process construction, we take \( J = \N \) and assume that \( Q \)
is a conservative \( Q \)-matrix.
We write
\[
q_* = \sup_{i \in \N} q_i,
\]
allowing \( q_* = +\infty \).
A state \( i \) is \emph{active} if \( q_i > 0 \), and \emph{absorbing} if
\( q_i = 0 \).
For an active state \( i \), the formulas \( \mu_i(j) = q_{ij}/q_i \) for
\( j \ne i \) and \( \mu_i(i) = 0 \) define a probability vector \( \mu_i \).

The \emph{minimal process} \( X = (X(t))_{t \ge 0} \) associated with \( Q \)
stays at an active state \( i \) for an exponential holding time with mean
\( 1/q_i \) and then jumps to a state chosen according to \( \mu_i \).
An absorbing state is never left.
If \( X \) makes infinitely many jumps in a finite time, it \emph{explodes}, and
from the explosion time on it sits at an additional cemetery state \( \Delta \).
It is \emph{nonexplosive} if explosion has probability zero for every initial
state.
Section~\ref{sec:jump-process} recalls the construction of \( X \),
following~\cite[Section~2.6]{norris:markov:1997}.

The basis vector \( e_i \) represents the point mass at \( i \).
For a probability vector \( \nu \) on \( \N \), we write \( \cL_{\nu}(X(t)) \)
for the distribution of \( X(t) \) on \( \N_{\Delta} = \N \cup \set{ \Delta } \)
when \( X(0) \) has distribution \( \nu \).
We identify distributions on \( \N_{\Delta} \) with probability vectors in
\( \ell^1(\N_{\Delta}) \) and regard \( \ell^1 \) as the subspace of vectors
vanishing at \( \Delta \).
The norm of \( \ell^1(\N_{\Delta}) \) extends that of \( \ell^1 \), and we use
the same notation for both.

\begin{theorem}[Minimal processes]
\label{thm:minimal-processes}
Let \( Q \) be a conservative \( Q \)-matrix on \( \N \), and let \( X \) be its
minimal process.
Then \( q_* < +\infty \) if and only if there exist \( a > 0 \) and
\( c \in (0,1] \) such that
\begin{equation}
\label{eq:uniform-separation}
\norm{ \cL_{e_i}(X(a)) - \cL_{\mu_i}(X(a)) } \ge 2c
\end{equation}
for every active state \( i \).
Whenever~\eqref{eq:uniform-separation} holds, \( X \) is nonexplosive and
\[
aq_* \le h^{-1}(c) \le \frac{1}{2\e c^2}.
\]
For every \( a > 0 \) and \( c \in (0,1] \), the upper bound \( h^{-1}(c) \) on
\( aq_* \) is attained by a minimal process
satisfying~\eqref{eq:uniform-separation}.
\end{theorem}

We call~\eqref{eq:uniform-separation} the \emph{uniform separation condition}
with constants \( a \) and \( c \).
For a Markov semigroup \( T \) satisfying~\eqref{eq:lower-bound},
Sections~\ref{sec:intensity-matrix}--\ref{sec:jump-representation} identify the
intensity matrix of \( T \) and show that its minimal process \( X \) is
nonexplosive and has \( T \) as its \emph{transition semigroup}.
Thus \( \cL_{\nu}(X(t)) = T(t)\nu \) for every probability vector \( \nu \) on
\( \N \) and every \( t \ge 0 \).
Since \( \mu_i(i) = 0 \) at each active state, \( e_i - \mu_i \) has mass zero
and norm two.
Applying~\eqref{eq:lower-bound} to this vector gives
\eqref{eq:uniform-separation} with the same \( a \) and \( c \).
Theorem~\ref{thm:minimal-processes} now gives \( q_* < +\infty \), so the
generator \( A \) of \( T \) is bounded and
\( a\norm{ A } = 2aq_* \le 2h^{-1}(c) \).

To get some intuition for why Theorem~\ref{thm:minimal-processes} holds,
consider a pure birth process that jumps from each state \( i \) to \( i + 1 \)
with mean holding time \( \tau \), so that \( \mu_i = e_{i + 1} \).
Deleting the first holding time then shifts the distribution at time \( a \) one
state to the right.
When \( \tau \) is small compared with \( a \), the time needed to make
\( \floor{ a/\tau } \) jumps has mean close to \( a \) and fluctuates on the
scale \( \sqrt{a\tau} \), which is much larger than \( \tau \).
Thus the distributions at time \( a \) with and without the first holding time
nearly coincide.
More precisely, the number of jumps by time \( a \) has the Poisson distribution
with mean \( a/\tau \), so the two distributions are exactly \( h(a/\tau) \)
apart in total variation, as we compute in Example~\ref{ex:pure-birth}.
The process therefore satisfies the uniform separation condition with
\( c = h(a/\tau) \), and since \( q_* = 1/\tau \), it attains the bound
\( aq_* \le h^{-1}(c) \) of Theorem~\ref{thm:minimal-processes}.
For this process, however, the best constant in~\eqref{eq:lower-bound} is
\( \e^{-2a/\tau} \), strictly smaller than \( h(a/\tau) \).
Under~\eqref{eq:lower-bound}, the estimate \( a\norm{ A } \le 2h^{-1}(c) \) in
Theorem~\ref{thm:main} is sharp for \( c \ge 1/\e \).

In a general chain, a short mean holding time may be followed by much shorter
ones.
The fluctuations in the time spent at subsequent states may then be too small to
obscure the effect of the first holding time.
The key to the proof is that~\eqref{eq:uniform-separation} applies at every
active state visited by the chain.
We can therefore repeat the comparison starting at each of these states.

\subsection{Structure of the paper and outline of the proofs}
\label{sec:structure}

After reviewing earlier work in Section~\ref{sec:history}, we turn to the proof
of Theorem~\ref{thm:main}.
In Sections~\ref{sec:intensity-matrix}--\ref{sec:jump-representation} we deduce
the uniform separation condition~\eqref{eq:uniform-separation} from the operator
inequality~\eqref{eq:lower-bound}.
We first show that each basis vector \( e_i \) belongs to \( D(A) \) and that
the vectors \( Ae_i \) form the rows of a conservative \( Q \)-matrix.
We then use a martingale argument to rule out explosion before any uniform bound
on the exit rates is available.
This allows us to identify \( T \) as the transition semigroup of the associated
minimal process.

Sections~\ref{sec:delay} and~\ref{sec:separation-to-bounded-rates} contain the
main probabilistic argument.
For a prescribed sequence of visited states we first estimate the effect of
deleting the first holding time.
We then use two running sums to select an initial segment of active visits.
The sum of the mean holding times before the current visit must be below a fixed
threshold.
The sum of the squared means, including the current one, must not exceed a
second threshold.

Applying~\eqref{eq:uniform-separation} at the initial state gives a lower bound
proportional to \( a \) for the expected duration of this segment.
Applying it at every visit in the segment gives an upper bound proportional to
the mean holding time at the initial state.
Both constants of proportionality depend only on \( c \).
Together these estimates bound the mean holding times away from zero, proving
Kendall's conjecture (Corollary~\ref{cor:kendall-conjecture}).

Once we know that \( q_* < +\infty \), we use Poisson uniformisation in
Section~\ref{sec:uniformisation} to sharpen the bounds and complete the proofs
of Theorems~\ref{thm:main} and~\ref{thm:minimal-processes}.
By changing the Poisson weights we obtain an operator inequality valid on every
nontrivial Banach space (Proposition~\ref{prop:kingman-bound}).
In particular, Corollary~\ref{cor:matrix-bound} gives
\( \norm{ Q } \le \norm{ \e^{-Q} } - 1 \) for every bounded \( Q \)-matrix,
allowing negative row sums.
For \( Q = aA \) this yields \( a\norm{ A } \le \norm{ T(-a) } - 1 \).
Estimating the inverse norm in terms of \( c \) then gives the second term in
the minimum in Theorem~\ref{thm:main}.

In Section~\ref{sec:extensions} we prove versions of Theorem~\ref{thm:main} for
contraction semigroups on real \( \ell^1 \) and for positive semigroups
(Theorems~\ref{thm:real-contractions} and~\ref{thm:positive}).
We apply Corollary~\ref{cor:matrix-bound} again to estimate the generator norm
in the real contraction case.

In Section~\ref{sec:singleton} we construct the matrix in
Theorem~\ref{thm:singleton} by successively enlarging a two-state chain.
At each step we add new states and retain all jump rates between distinct old
states.
By choosing how the chain returns from the new states, we move the nonzero
spectrum of the generator closer to zero while keeping its norm bounded away
from zero (Proposition~\ref{prop:finite-extension}).
The generators of these finite chains, extended by zero to \( \ell^1 \),
converge in operator norm to a compact operator \( A \).
A contour integral shows that \( \sigma(A) = \set{ 0 } \).
The required matrix is \( P = I + A \).
We then use \( A \) and its finite-dimensional approximations to disprove the
logarithmic bound~\eqref{eq:logarithmic-bound}.

\section*{Methodology}

The paper has two largely independent parts.
The first part concerns Theorems~\ref{thm:main} and~\ref{thm:minimal-processes}
and their extensions.
I had been working on Kendall's conjecture for a long time before I began to use
AI models in August 2026.
At first I asked them for a proof or a counterexample, without success.
My idea was to replace the group extension hypothesis by an apparently weaker
condition, a lower bound of the form \( \norm{ T(a)x } \ge c\norm{ x } \).
The probabilistic interpretation of this bound naturally suggests comparing the
distributions of the chain at time \( a \) with and without its first holding
time.

I developed the proofs of these results in collaboration with the models.
In particular, \mbox{GPT-5.6 Sol} contributed substantially to the proof of
Proposition~\ref{prop:bounded-rates}.
It helped me to choose the two thresholds and to construct the initial segment
of active visits (Section~\ref{sec:structure}).
For Theorem~\ref{thm:real-contractions}, it suggested adapting V\"ollering's
construction on a doubled state space~\cite{vollering:negative:2020} to handle
matrix entries of either sign.
Claude Fable~5 proposed the equivalent norm used in the proof of
Theorem~\ref{thm:positive}.

The second part concerns the matrix in Theorem~\ref{thm:singleton}.
I first conceived the construction while looking for a counterexample to the
logarithmic bound~\eqref{eq:logarithmic-bound}.
At that stage I had only fragmentary calculations.
Working mainly with GPT-6~Astra and Claude Fable~5.1, I corrected these
calculations and gradually developed them into the proof of
Proposition~\ref{prop:finite-extension}.
GPT-6~Astra then pointed out that the matrix also answers the question of
Huijsmans and de~Pagter, a problem I had not been aware of.

The models helped me to locate relevant literature.
In particular, they drew my attention to Fradelizi's inequality in the form
given by Bobkov and Chistyakov~\cite{bobkov:chistyakov:concentration:2015} and
to Jensen's method of uniformisation~\cite{jensen:markoff:1953}.
Most of the bibliographical suggestions came from Claude Opus~5.5.

I used the models to review successive versions of the manuscript, to look for
gaps in the proofs and to improve the exposition.
In revising the text, I also drew on their drafts of individual passages.
Computer calculations were purely exploratory.
None of the proofs depends on them.

The OpenAI models I used were GPT-5.6~Sol, GPT-6 (Sol and Astra), GPT-6.1~Sol
and GPT-6.2 (Sol and Astra).
The Anthropic models were Claude Opus (5~and~5.5) and Claude Fable
(5,~5.1~and~5.2).

The statements and proofs of
Theorems~\ref{thm:main}--\ref{thm:minimal-processes},
\ref{thm:real-contractions} and~\ref{thm:positive} have been formalised in
Lean~4.
Work on the formalisation began only after I had completed a full draft of the
paper.
Under my direction, GPT-6.2~Astra (through Codex) and Claude Fable~5.2 (through
Claude Code) generated all the Lean code from that draft and later updated it to
follow the revised text.
I checked the formal definitions and the statements of these five theorems
against the paper.
The Lean kernel verifies the formal proofs.
The arguments in this paper are independent of the formalisation.
The Lean code is available on Zenodo~\cite{gregosiewicz:lean:2026}.

I have checked all the arguments and references in this paper and take full
responsibility for them.

\section{Earlier results}
\label{sec:history}

\subsection{Kendall's conjecture and Kingman's problem}
\label{sec:history-kendall}

Kendall~\cite{kendall:markov:1967} considered the following three properties of
a Markov semigroup \( T \) on \( \ell^1 \).
\begin{enumerate}[label=\textup{(\kendallprop*)}, ref=\kendallprop*]
  \item\label{it:kendall-U} The generator of \( T \) is bounded.
  \item\label{it:kendall-F} \( \norm{ T(t) - I } < 1 \) for some \( t > 0 \).
  \item\label{it:kendall-G} \( T \) extends to a strongly continuous group.
\end{enumerate}
He observed that~\ref{it:kendall-U} implies~\ref{it:kendall-F} and
that~\ref{it:kendall-F} implies~\ref{it:kendall-G}.
Theorem~\ref{thm:main} shows that~\ref{it:kendall-G} implies~\ref{it:kendall-U},
so the three properties are equivalent.
Kendall also identified~\ref{it:kendall-U} with uniform boundedness of the exit
rates and observed that positivity of the inverse operators of a Markov group
forces \( T(t) = I \) for every \( t \).
The atomicity of \( \ell^1 \) is essential here, since translations on
\( L^1(\R) \) form a strongly continuous group of positive isometries with an
unbounded generator.

A series of partial results by Speakman~\cite{speakman:markov:1967},
Williams~\cite{williams:semigroups:1969}, Cornish~\cite{cornish:bounds:1973},
Joshi~\cite{joshi:bound:1975} and Cuthbert~\cite{cuthbert:inequality:1975}
established that stronger forms of~\ref{it:kendall-F}, with the threshold
\( 1 \) replaced by smaller constants, imply~\ref{it:kendall-U}.
Mountford~\cite[p.~57]{mountford:markov:1977} raised the threshold to \( 1 \),
thereby proving that~\ref{it:kendall-F} implies~\ref{it:kendall-U}.
He called this implication Kendall's conjecture.
Here we use the name for the implication from~\ref{it:kendall-G}
to~\ref{it:kendall-U}.
The strict inequality in~\ref{it:kendall-F} is essential.
Williams~\cite[Example~2]{williams:semigroups:1969} gives a special case of
Kingman's example in which a direct sum of two-state chains has an unbounded
generator and satisfies \( \norm{ T(t) - I } = 1 \) at every \( t > 0 \).
In the same paper~\cite[Theorem~1]{williams:semigroups:1969}, he proved that a
strongly continuous group on an arbitrary Banach space has a bounded generator
if \( \limsup_{t \to 0^+} \norm{ T(t) - I } < 2 \).

In 1983 Kingman~\cite{kingman:three:1983} included Kendall's conjecture among
three unsolved problems in discrete Markov theory.
He considered a possible counterexample formed by taking a countable direct sum
of finite-state Markov semigroups.
If \( Q_n \) is the generator of the \( n \)th summand, the direct sum would
give a counterexample exactly when the norms \( \norm{ Q_n } \) were unbounded
and the inverse norms \( \norm{ \e^{-Q_n} } \) were uniformly bounded.
Kingman~\cite[p.~186]{kingman:three:1983} conjectured that these two conditions
are incompatible and returned to the problem
in~\cite{kingman:regenerative:2006,kingman:spectra:2006}.

In~\cite[(3.1)--(3.5)]{kingman:spectra:2006} Kingman studied the supremum of
\( \norm{ Q } \) over all bounded \( Q \)-matrices satisfying
\( \norm{ \e^{-Q} } \le M \) for a given \( M > 1 \), allowing negative row
sums.
He denoted this supremum by \( K_N(M) \) on \( N \) states and by \( K(M) \) on
a countably infinite set.
While \( K_N(M) \) was known to be finite for every \( N \), it was open whether
\( K(M) \) was finite even for a single~\( M > 1 \).

Gl\"uck~\cite[Theorem~1.3]{gluck:decoupled:2021} proved the decoupled Markov
group conjecture, settling Kingman's 1983 question about countable direct sums
of finite-state Markov semigroups.
The same theorem gives \( K(M) < +\infty \) for every \( M > 1 \).
More generally, he showed that if \( B \) is the bounded generator of a positive
semigroup on a complex Banach lattice and
\( \sup_{t \ge -1} \norm{ \e^{tB} } \le M \), then \( \norm{ B } \) is bounded
by a constant depending only on \( M \).
The proof uses filter products of Banach lattices and gives no explicit
estimate.

The qualitative part of Theorem~\ref{thm:main} also follows from Kmita and
Lizama~\cite[Corollary~1.2]{kmita:lizama:markov:2026}.
Both proofs of Kendall's conjecture use a martingale argument to rule out
explosion and then compare the distributions of the chain at a fixed time with
and without its first holding time.
Kmita and Lizama deduce uniform separation of these distributions from a lower
bound on all of \( \ell^1 \).
For a minimal process, Theorem~\ref{thm:minimal-processes} shows that uniform
separation alone rules out explosion and gives a sharp bound on the exit rates.

Kmita and Lizama~\cite[Corollary~5.1]{kmita:lizama:markov:2026} also extend
their result to substochastic semigroups with a lower bound on the whole space
at some positive time.
We extend the criterion in Theorem~\ref{thm:main} to contraction semigroups on
real \( \ell^1 \) (Theorem~\ref{thm:real-contractions}) and to positive
semigroups on real or complex \( \ell^1 \) (Theorem~\ref{thm:positive}).
In both cases a lower bound on \( \ell^1_0 \) suffices.

Kmita and Lizama~\cite[Corollary~6.1]{kmita:lizama:markov:2026} obtain the
estimate \( a\norm{ A } \le M^2/2 \) for Markov groups \( T \) on \( \ell^1 \)
with generator \( A \), where \( a > 0 \) and \( M = \norm{ T(-a) } \).
In Theorem~\ref{thm:main} we improve their quadratic bound to \( M - 1 \),
obtaining \( \log M \le a\norm{ A } \le M - 1 \).
Theorem~\ref{thm:real-contractions} extends this two-sided estimate to strongly
continuous groups on real \( \ell^1 \) that are contractive for positive times.
For bounded \( Q \)-matrices, including those with negative row sums,
Corollary~\ref{cor:matrix-bound} gives \( K_N(M) \le K(M) \le M - 1 \) for
\( M > 1 \).

Kingman~\cite[Theorem~3, (3.12)]{kingman:spectra:2006} also considered the
supremum \( k \) of \( \norm{ Q } \) over all bounded \( Q \)-matrices on
\( \N \) whose spectrum lies in the half-plane \( \re z \ge -1 \).
He showed that if \( k \) were finite, Kendall's conjecture would
imply~\eqref{eq:logarithmic-bound} with \( C = k \).
The counterexample in Section~\ref{sec:singleton-intro} thus gives
\( k = +\infty \), although \( K(M) \) is finite for every \( M > 1 \), a
possibility already noted by Kingman~\cite[p.~9]{kingman:spectra:2006}.
Even on finite state spaces, \( \norm{ Q } \) can be arbitrarily large when the
spectral radius of \( \e^{-Q} \) is at most \( \e \)
(Remark~\ref{rem:kingman-constants}).

\subsection{Positive operators with singleton spectrum}
\label{sec:history-singleton}

On a finite-dimensional Banach lattice every positive operator \( P \) with
\( \sigma(P) = \set{ 1 } \) dominates \( I \), a result which
Zhang~\cite[Theorem~4.1]{zhang:spectral:1993} attributes to Beukers.
For stochastic matrices this gives the observation in
Section~\ref{sec:singleton-intro}, since the row sums then force \( P = I \).

For lattice homomorphisms, Schaefer, Wolff and
Arendt~\cite[Corollary~2.2]{schaefer:wolff:arendt:1978} proved that
\( \sigma(P) = \set{ 1 } \) implies \( P = I \) in any dimension.
This theorem prompted the Huijsmans--de~Pagter problem (see
Zhang~\cite[pp.~135--136, Question~1]{zhang:aspects:1992}).
Since the inverse of such a homomorphism is also positive with spectrum
\( \set{ 1 } \), an affirmative answer would give \( P \ge I \) and
\( P^{-1} \ge I \), hence \( P = I \).
Arendt~\cite[Corollary~3.6]{arendt:lamperti:1983} extended this conclusion to
order bounded disjointness preserving operators, and Huijsmans and
de~Pagter~\cite[Theorem~0.3]{huijsmans:pagter:disjointness:1992} gave a short
proof of this extension.

Zhang~\cite[Theorems~5.1 and~5.3]{zhang:spectral:1993} proved that a positive
operator \( P \) on a Banach lattice with \( \sigma(P) = \set{ 1 } \) dominates
\( I \) if \( 1 \) is a pole of the resolvent or, more generally, if
\( \norm{ P^{-n} } = O(\exp(bn^{\alpha})) \) for some \( b > 0 \) and
\( \alpha \in (0,1/2) \).
On Dedekind complete complex Banach lattices,
Drnov\v{s}ek~\cite[Corollary~1]{drnovsek:unipotent:2007} obtained the same
conclusion assuming \( \norm{ (P - I)^n }^{1/n} = o(1/n) \).

Emel'yanov~\cite[Question~7]{emelyanov:questions:2005} asked the
Huijsmans--de~Pagter question for arbitrary infinite-dimensional ordered Banach
spaces.
Drnov\v{s}ek~\cite[Theorem~2]{drnovsek:problem:2018} constructed an ordered
Banach algebra containing a positive element with spectrum \( \set{ 1 } \) that
does not dominate the unit.
Badea and Gl\"uck~\cite[p.~1010]{badea:gluck:problem:2024} observed that left
multiplication by this element gives a negative answer to Emel'yanov's question.
They also found counterexamples on three-dimensional ordered
spaces~\cite[Examples~2.1 and~2.2]{badea:gluck:problem:2024}.

For Banach lattices, Huijsmans and
de~Pagter~\cite[Problem~11, Question~1]{huijsmans:luxemburg:positive:1992}
also asked whether a positive operator \( P \) must dominate \( I \)
if its \emph{order spectrum} \( \sigma_o(P) \) is \( \set{ 1 } \).
This spectrum is taken in the algebra of regular operators, that is, linear
combinations of positive operators, and contains \( \sigma(P) \).
On \( \ell^1 \) every bounded operator is regular, since taking absolute values
of the matrix entries leaves the operator norm unchanged.
Thus the matrix in Theorem~\ref{thm:singleton} has
\( \sigma_o(P) = \sigma(P) = \set{ 1 } \), yet \( p_{11} = 0 \) rules out
domination of any positive multiple of \( I \).

For a positive contraction \( P \) on a Banach lattice, \( P \ge I \) forces
\( P = I \), since \( 0 \le n(P - I) \le P^n \) gives
\( n\norm{ P - I } \le 1 \) for every \( n \in \N \).
Zhang~\cite[Question~2]{zhang:aspects:1992} asked whether
\( \sigma(P) = \set{ 1 } \) alone forces \( P = I \) in this case (see also
Emel'yanov~\cite[Question~8]{emelyanov:questions:2005}).
As Zhang~\cite[Question~4, Proposition~3.2]{zhang:aspects:1992} showed, this is
equivalent to asking whether a positive contraction must be an isometry if its
spectrum is a \emph{proper} subset of the unit circle.
Schaefer's earlier question~\cite[p.~75]{schaefer:groups:1982} for \( L^p \)
spaces, \( 1 \le p < +\infty \), allowed the whole circle, and
Zhang~\cite[Example~2.1]{zhang:aspects:1992} gave a counterexample with
precisely this spectrum.

Schaefer~\cite[p.~74]{schaefer:groups:1982} also asked whether a Markov operator
on \( C(K) \) with spectrum \( \set{ 1 } \) must be the identity (see also
Zhang~\cite[Question~3]{zhang:aspects:1992} and
Emel'yanov~\cite[Question~9]{emelyanov:questions:2005}).
Here \( K \) is a compact Hausdorff space and a Markov operator on \( C(K) \) is
a positive operator fixing the constant function one.

Theorem~\ref{thm:singleton} gives negative answers to Zhang's two questions and
to Schaefer's question on \( C(K) \).
On \( \ell^1 \) the stochastic matrix \( P \) is a positive contraction with
spectrum \( \set{ 1 } \), yet it is not an isometry.
On \( \ell^{\infty} \), viewed as \( C(\beta\N) \), its adjoint \( P^* \) is a
nonidentity Markov operator with the same spectrum.
We give the details in Section~\ref{sec:singleton-consequences}.

\section{The intensity matrix of a Markov semigroup}
\label{sec:intensity-matrix}

Let \( T \) be a Markov semigroup on \( \ell^1 \) with generator \( A \).
The \emph{transition probability} from \( i \) to \( j \) in time \( t \) is
\[
p_{ij}(t) = (T(t)e_i)(j),
\qquad i,j \in \N,\ t \ge 0.
\]
The \emph{exit rates} and \emph{jump rates} of \( T \) are the limits
\[
q_i = \lim_{t \to 0^+} \frac{1 - p_{ii}(t)}{t},
\qquad q_{ij} = \lim_{t \to 0^+} \frac{p_{ij}(t)}{t},
\quad i \ne j.
\]
Doob~\cite[Theorem~9]{doob:topics:1942} proved that the first limit exists in
\( [0,+\infty] \) for every Markov semigroup.
He also proved that the second limit exists in \( [0,+\infty) \) under the
assumption \( q_i < +\infty \).
Kolmogorov~\cite[p.~54]{kolmogorov:differentiability:1951} subsequently removed
this assumption.
See also~\cite[Sections~2.2.3 and~2.2.7]{bobrowski:generators:2021}
and~\cite[Part~II, Section~2, Theorems~4 and~5]{chung:markov:1967}.
If all exit rates are finite, the matrix \( (q_{ij})_{i,j \in \N} \) with
\( q_{ii} = -q_i \) is called the \emph{intensity matrix} of \( T \).

Under~\eqref{eq:lower-bound}, we obtain finite rate limits directly from the
generator and show that the intensity matrix is a conservative \( Q \)-matrix,
as defined in Section~\ref{sec:bounded-exit-rates}.

\begin{lemma}[Finite exit rates, conservativity and the generator domain]
\label{lem:atom-domains}
Assume that \( T \) satisfies~\eqref{eq:lower-bound}.
Then all exit rates of\/ \( T \) are finite and its intensity matrix is a
conservative \( Q \)-matrix.
Moreover, for every \( i \in \N \), we have \( e_i \in D(A) \), and
\begin{equation}
\label{eq:generator-unit}
Ae_i = (q_{ij})_{j \in \N}.
\end{equation}
If \( q_i = 0 \) for some \( i \in \N \), then \( T(t)e_i = e_i \) for every
\( t \ge 0 \).
\end{lemma}

Thus, writing \( Q \) for the intensity matrix of \( T \), we have \( Ax = xQ \)
for every finitely supported vector \( x \).
By conservativity, the \( i \)th row of \( Q \) has norm \( 2q_i \).
The main difficulty is to show that these norms are uniformly bounded.

For a general Markov semigroup, every basis vector \( e_i \) belongs to
\( D(A) \) if and only if all exit rates are finite and the intensity matrix is
a conservative \( Q \)-matrix.
In that case \( Ae_i \) is given by~\eqref{eq:generator-unit};
see~\cite[Section~2.5.1]{bobrowski:generators:2021}.
Williams~\cite[p.~284]{williams:semigroups:1969} stated that these conditions
hold for every Markov group, and we derive them from~\eqref{eq:lower-bound}
alone.

Conservativity in Lemma~\ref{lem:atom-domains} does not follow from finiteness
of the exit rates.
Fatou's lemma gives only \( \sum_{j \ne i} q_{ij} \le q_i \) for each
\( i \in \N \).
In the second Kolmogorov--Kendall--Reuter example, all exit rates are finite,
but one state has exit rate \( 1 \) and all jump rates from it vanish;
see~\cite[pp.~58--59]{kolmogorov:differentiability:1951}
and~\cite[Corollary~2.2.9 and Section~2.7.1]{bobrowski:generators:2021}.

\begin{proof}[Proof of Lemma~\textnormal{\ref{lem:atom-domains}}]
For \( t \in [0,a] \) and \( x \in \ell^1 \), the semigroup law and
contractivity give
\( \norm{ T(a)x } = \norm{ T(a - t) T(t) x } \le \norm{ T(t) x } \).
Hence, condition~\eqref{eq:lower-bound} implies
\begin{equation}
\label{eq:local-lower}
\norm{ T(t)x } \ge c \norm{ x },
\qquad t \in [0,a],\ x \in \ell^1_0.
\end{equation}
Fix \( i \in \N \).

\resetsteps
\step[Bounded diagonal difference quotients.]\label{step:diagonal-quotients}%
We show that the difference quotients
\[
q_i^u = \frac{1 - p_{ii}(u)}{u},
\qquad u > 0,
\]
are bounded.
By strong continuity, we may choose \( \delta \in (0,a] \) such that for every
\( t \in [0,\delta] \) we have \( p_{ii}(t) \ge 1 - c/4 \) and hence
\( \norm{ T(t)e_i - e_i } = 2(1 - p_{ii}(t)) \le c/2 \).
Fix such a \( t \) and let \( j \ne i \).
The vector \( e_i - e_j \) has mass zero and norm two, and \( T(t)e_j \) is a
probability vector, so~\eqref{eq:local-lower} and the triangle inequality give
\[
2c
\le \norm{ T(t)(e_i - e_j) }
\le \norm{ T(t)e_i - e_i } + \norm{ e_i - T(t)e_j }
\le \frac{c}{2} + 2(1 - p_{ji}(t)).
\]
Hence \( p_{ji}(t) \le 1 - 3c/4 \), and therefore
\( p_{ii}(t) - p_{ji}(t) \ge c/2 \).

Let \( u > 0 \).
Applying \( T(t) \) to \( T(u)e_i = \sum_{j \in \N} p_{ij}(u)e_j \), using the
semigroup law and taking the \( i \)th coordinate, we obtain
\[
p_{ii}(t + u) = p_{ii}(u)p_{ii}(t) + \sum_{j \ne i} p_{ij}(u)p_{ji}(t).
\]
Since \( \sum_{j \ne i} p_{ij}(u) = 1 - p_{ii}(u) \), the preceding bound yields
\[
p_{ii}(t) - p_{ii}(t + u)
= \sum_{j \ne i} p_{ij}(u)\lrp[\big]{ p_{ii}(t) - p_{ji}(t) }
\ge \frac{c}{2}(1 - p_{ii}(u)),
\qquad t \in [0,\delta].
\]
Integrating over \( [0,\delta] \) and using \( 0 \le p_{ii}(t) \le 1 \), we
obtain
\[
\frac{c\delta}{2}(1 - p_{ii}(u))
\le \int_0^{\delta} \lrp[\big]{ p_{ii}(t) - p_{ii}(t + u) }\dd t
= \int_0^u p_{ii}(t)\dd t - \int_{\delta}^{\delta + u} p_{ii}(t)\dd t
\le u.
\]
Since \( u > 0 \) was arbitrary, we conclude that
\begin{equation}
\label{eq:qih}
q_i^u \le \frac{2}{\delta c},
\qquad u > 0.
\end{equation}
The bound is uniform in \( u \) but may depend on \( i \) through \( \delta \).

\step[The basis vector \( e_i \) belongs to
\( D(A) \).]\label{step:unit-vector-domain}%
We show that the difference quotients \( y_u = (T(u)e_i - e_i)/u \) converge in
norm as \( u \to 0^+ \).
To this end, we use the Radon--Nikodym property of \( \ell^1 \) to find
\( r \in (0,a) \) such that \( T(r)y_u \) converges, and then transfer the
convergence to \( y_u \) by means of~\eqref{eq:local-lower}.

If \( 0 \le s \le t \), then the semigroup law, the contractivity of \( T(s) \)
and~\eqref{eq:qih} give
\[
\norm{ T(t) e_i - T(s) e_i }
\le \norm{ T(t - s) e_i - e_i }
= 2(1 - p_{ii}(t - s))
\le \frac{4}{\delta c}(t - s).
\]
Thus \( t \mapsto T(t) e_i \) is Lipschitz in \( \ell^1 \).
The space \( \ell^1 \) has the Radon--Nikodym
property~\cite[Example~5.5.5(a)]{albiac:kalton:banach:2016}, so every Lipschitz
map from a compact interval into \( \ell^1 \) is differentiable in norm almost
everywhere~\cite[Theorem~5.5.2]{albiac:kalton:banach:2016}.
Choose \( r \in (0,a) \) at which \( t \mapsto T(t)e_i \) is differentiable.
Then
\[
T(r) y_u = \frac{T(r + u) e_i - T(r)e_i}{u}
\]
converges in norm as \( u \to 0^+ \).
Each \( y_u \) belongs to \( \ell^1_0 \), since \( T(u)e_i \) and \( e_i \) are
probability vectors.
Hence \( y_u - y_{u'} \in \ell^1_0 \) for all \( u, u' > 0 \),
and~\eqref{eq:local-lower} gives
\[
\norm{ y_u - y_{u'} } \le c^{-1} \norm{ T(r)y_u - T(r)y_{u'} }.
\]
The right-hand side converges to \( 0 \) as \( u, u' \to 0^+ \).
Thus, by the Cauchy criterion, \( y_u \) converges in \( \ell^1 \) as
\( u \to 0^+ \).
This proves that \( e_i \in D(A) \).
The coordinates of \( y_u \) are \( y_u(j) = p_{ij}(u)/u \) for \( j \ne i \)
and \( y_u(i) = -q_i^u \).
Since convergence in \( \ell^1 \) implies coordinatewise convergence, the limits
defining \( q_{ij} \) and \( q_i \) exist and are finite, and
\[
(Ae_i)(j) = \lim_{u \to 0^+} y_u(j) = q_{ij},
\qquad j \in \N,
\]
which is~\eqref{eq:generator-unit}.

\step[Conservativity and absorbing states.]
The subspace \( \ell^1_0 \) is closed and contains every \( y_u \) defined in
Step~\ref{step:unit-vector-domain}, so the limit \( Ae_i \) belongs to
\( \ell^1_0 \).
By~\eqref{eq:generator-unit}, this means that \( \sum_{j \ne i} q_{ij} = q_i \).
Since \( i \) was arbitrary, all exit rates are finite by
Step~\ref{step:unit-vector-domain}, and the intensity matrix, whose off-diagonal
entries are nonnegative, is a conservative \( Q \)-matrix.

If \( q_i = 0 \), conservativity forces the entire \( i \)th row to vanish, so
\( Ae_i = 0 \) by~\eqref{eq:generator-unit}.
Since \( e_i \in D(A) \), the map \( t \mapsto T(t)e_i \) is differentiable in
\( \ell^1 \) with derivative \( T(t)Ae_i = 0 \) for every \( t \ge 0 \);
see~\cite[Theorem~1.2.4]{pazy:semigroups:1983}.
This gives \( T(t)e_i = e_i \) for every \( t \ge 0 \).
\end{proof}

\section{The minimal process}
\label{sec:jump-process}

We recall the standard construction of the minimal process,
following~\cite[Section~2.6]{norris:markov:1997}.
We use an explicit product-space realisation of the embedded chain and the
exponential clocks, as in the proof
of~\cite[Theorem~12.18]{kallenberg:foundations:2002}.
This realisation lets us fix the state sequence and average over the clocks when
studying the effect of deleting the first holding time in
Section~\ref{sec:fixed-sequence}.
Throughout Sections~\ref{sec:jump-process}--\ref{sec:uniformisation}, we fix a
conservative \( Q \)-matrix \( (q_{ij})_{i,j \in \N} \).

\subsection{Construction}
\label{sec:process-construction}

We work on the product space
\[
\Omega = \N^{\N_0} \times (0,+\infty)^{\N_0}.
\]
The first factor consists of \emph{state sequences}, and the second is the
\emph{clock space}.
We equip \( \Omega \) with the product \( \sigma \)-algebra
\[
\cF
= \mathcal{P}(\N)^{\otimes \N_0} \otimes
  \mathcal{B}((0,+\infty))^{\otimes \N_0},
\]
where \( \mathcal{P}(\N) \) is the power set of \( \N \) and
\( \mathcal{B}((0,+\infty)) \) is the Borel \( \sigma \)-algebra of
\( (0,+\infty) \).
For \( \omega = ((x_n)_{n \ge 0},(\theta_n)_{n \ge 0}) \in \Omega \) and each
\( n \in \N_0 \), let
\[
X_n(\omega) = x_n,
\qquad \Theta_n(\omega) = \theta_n.
\]

Recall that a state \( i \) is active if its exit rate \( q_i = -q_{ii} \) is
positive, and absorbing if \( q_i = 0 \).
For an active state \( i \), the probability vector \( \mu_i \) on \( \N \) is
given by \( \mu_i(j) = q_{ij}/q_i \) for \( j \ne i \) and \( \mu_i(i) = 0 \).
For an absorbing state \( i \), we put \( \mu_i = e_i \).
Given a probability vector \( \nu \) on \( \N \), we specify the measure
\( \Q_{\nu} \) on the space of state sequences by
\[
\Q_{\nu} \lrp[\big]{ \set{ x \in \N^{\N_0} \colon x_0 = i_0,\dotsc,x_n = i_n } }
= \nu(i_0) \prod_{m = 0}^{n - 1} \mu_{i_m}(i_{m + 1})
\]
for all \( n \in \N_0 \) and \( i_0,\dotsc,i_n \in \N \).
Since \( \nu \) and every \( \mu_i \) are probability vectors, these values give
a consistent family of probability distributions on \( \N^{n + 1} \) for
\( n \in \N_0 \).

Let \( \Pi \) be the probability measure on the clock space under which the
coordinates are independent and each has an exponential distribution with mean
one.
The corresponding finite-dimensional distributions are consistent because they
are products of copies of the same distribution.
Daniell's extension theorem, the countable case of Kolmogorov's extension
theorem, gives the measures \( \Q_{\nu} \) and \( \Pi \), which are uniquely
determined by their finite-dimensional distributions; see~\cite[Theorem~6.14 and
Proposition~3.2]{kallenberg:foundations:2002}.

We equip \( (\Omega,\cF) \) with the product probability measure
\[
\P_{\nu} = \Q_{\nu} \otimes \Pi.
\]
As projections onto the two factors of \( \Omega \), the sequences
\( (X_n)_{n \ge 0} \) and \( (\Theta_n)_{n \ge 0} \) are independent under
\( \P_{\nu} \), with respective distributions \( \Q_{\nu} \) and \( \Pi \).
By the cylinder formula, \( (X_n)_{n \ge 0} \) is a Markov chain with initial
distribution \( \nu \) and transition distribution \( \mu_i \) at each state
\( i \).
We call this chain the \emph{embedded chain} and \( (\Theta_n)_{n \ge 0} \) the
\emph{exponential clocks}.

For an active state \( i \), we call \( \tau_i = 1/q_i \) its
\emph{holding mean}.
For every \( n \in \N_0 \), we define the \emph{holding time} \( H_n \) by
\[
H_n =
\begin{cases}
\tau_{X_n} \Theta_n, & \text{if \( X_n \) is active},\\
+\infty, & \text{if \( X_n \) is absorbing}.
\end{cases}
\]
Conditionally on the state sequence \( (X_n)_{n \ge 0} \), the holding times
\( H_n \) at active states are independent exponential random variables with
respective means \( \tau_{X_n} \).
We denote the \emph{jump times} by
\[
\sigma_n = \sum_{m = 0}^{n - 1} H_m,
\qquad n \in \N_0,
\]
and call their limit
\[
\zeta = \lim_{n \to +\infty} \sigma_n = \sum_{n = 0}^{+\infty} H_n
\]
the \emph{explosion time}.
For \( t \ge 0 \), we put
\[
X(t) =
\begin{cases}
X_n, & \text{if \( \sigma_n \le t < \sigma_{n + 1} \)},\\
\Delta, & \text{if \( t \ge \zeta \)}.
\end{cases}
\]
Here \( \Delta \notin \N \) is the \emph{cemetery state}, in which the process
remains from the explosion time on, and we write
\( \N_{\Delta} = \N \cup \set{ \Delta } \).
This defines the \emph{minimal process} \( X = (X(t))_{t \ge 0} \) of the
\( Q \)-matrix \( (q_{ij})_{i,j \in \N} \).
We write \( X(t,\omega) \) for the value of \( X(t) \) at
\( \omega \in \Omega \).
By construction, each \( X(t) \) is a measurable map from \( \Omega \) to
\( \N_{\Delta} \), and the paths of \( X \) are right-continuous.
Under \( \P_{\nu} \), the initial distribution of \( X \) is \( \nu \).
We refer to the stay of \( X \) at \( X_n \) as \emph{visit}~\( n \), and we
call this visit \emph{active} if \( X_n \) is active.

By the Markov property of the embedded chain and the memoryless property of the
exponential clocks, \( X \) is a time-homogeneous Markov process on
\( \N_{\Delta} \); see~\cite[Theorem~2.8.1]{norris:markov:1997}.
We say that \( X \) is \emph{nonexplosive} if
\( \P_{\nu}(\zeta = +\infty) = 1 \) for every probability vector \( \nu \) on
\( \N \).
The process \( X \) is nonexplosive whenever the exit rates are uniformly
bounded, that is, whenever \( q_* = \sup_{i \in \N} q_i < +\infty \);
see~\cite[Theorem~2.7.1]{norris:markov:1997}.
This follows directly from the strong law of large numbers, since
\( H_n \ge \Theta_n/q \) for every \( n \in \N_0 \) and any positive upper bound
\( q \) on the exit rates.

\subsection{Distributions and expectations}
\label{sec:distributions}

For a measurable map \( Z \colon \Omega \to \N_{\Delta} \), we write
\[
\cL_{\nu}(Z) = (\P_{\nu}(Z = j))_{j \in \N_{\Delta}}
\]
for its distribution under \( \P_{\nu} \), viewed as a probability vector in
\( \ell^1(\N_{\Delta}) \).
In particular, \( \cL_{\nu}(X(t)) \) is the distribution at time \( t \) of the
process started from \( \nu \).
We write \( \E_{\nu} \) for expectation under \( \P_{\nu} \) and take both
ordinary and conditional expectations of random vectors coordinatewise.
Thus \( \cL_{\nu}(Z) = \E_{\nu}e_Z \), where \( e_Z \) is the point mass at
\( Z \).
When the process starts at a single state \( i \), we use \( i \) rather than
\( e_i \) as the subscript, writing \( \P_i \), \( \Q_i \), \( \E_i \) and
\( \cL_i \).
By the uniqueness of \( \Q_{\nu} \), we have
\( \Q_{\nu} = \sum_{i \in \N} \nu(i)\Q_i \), and consequently
\begin{equation}
\label{eq:initial-mixture}
\P_{\nu} = \sum_{i \in \N} \nu(i)\P_i.
\end{equation}

\subsection{The shift and the restart property}
\label{sec:shift}

To describe the process after a jump time, we use the shift
\( \Phi \colon \Omega \to \Omega \) given by
\[
\Phi((x_n)_{n \ge 0},(\theta_n)_{n \ge 0})
= ((x_{n + 1})_{n \ge 0},(\theta_{n + 1})_{n \ge 0}).
\]
Each coordinate of \( \Phi(\omega) \) is a coordinate of \( \omega \), so
\( \Phi \) is measurable.
Since \( X_n \circ \Phi = X_{n + 1} \) and
\( \Theta_n \circ \Phi = \Theta_{n + 1} \), we have
\( H_n \circ \Phi = H_{n + 1} \) for every \( n \in \N_0 \), and hence
\( H_m \circ \Phi^n = H_{n + m} \) for all \( n,m \in \N_0 \).

Fix \( n \in \N_0 \) and \( \omega \in \Omega \) with
\( \sigma_n(\omega) < +\infty \).
The preceding identities give
\( \sigma_m(\Phi^n(\omega)) = \sigma_{n + m}(\omega) - \sigma_n(\omega) \) for
every \( m \in \N_0 \) and
\( \zeta(\Phi^n(\omega)) = \zeta(\omega) - \sigma_n(\omega) \).
By the definition of \( X \), we therefore have
\begin{equation}
\label{eq:shift}
X(\sigma_n(\omega) + t,\omega) = X(t,\Phi^n(\omega)),
\qquad t \ge 0.
\end{equation}

We shall use the following standard \emph{restart property}.
Let \( \nu \) be a probability vector on \( \N \).
Fix \( n \in \N_0 \) and \( i_0,\dotsc,i_n \in \N \) such that the event
\( C = \set{ X_0 = i_0,\dotsc,X_n = i_n } \) has positive
\( \P_{\nu} \)-probability.
Since the embedded chain is a Markov chain independent of the clocks, and the
clocks are independent and identically distributed, we have
\begin{equation}
\label{eq:shift-distribution}
\P_{\nu}(\Phi^n \in D \mid C) = \P_{i_n}(D),
\qquad D \in \cF.
\end{equation}

\section{Representation by the minimal process}
\label{sec:jump-representation}

If a Markov semigroup \( T \) on \( \ell^1 \) satisfies~\eqref{eq:lower-bound},
then, by Lemma~\ref{lem:atom-domains}, its intensity matrix is a conservative
\( Q \)-matrix.
We prove that the minimal process \( X \) of this matrix is nonexplosive and has
\( T \) as its transition semigroup.
We then use Theorem~\ref{thm:minimal-processes} to deduce that the generator
\( A \) of \( T \) is bounded and \( a\norm{ A } \le 2h^{-1}(c) \).
The difficulty is to rule out explosion when each exit rate is known to be
finite but no uniform bound is yet available.

\subsection{Identification of the transition semigroup}
\label{sec:identification}

In this subsection, \( (q_{ij})_{i,j \in \N} \) is an arbitrary conservative
\( Q \)-matrix and \( X \) is its minimal process.
Corollary~\ref{cor:nonexplosive-identification} shows that if \( X \) is
nonexplosive, then any Markov semigroup on \( \ell^1 \) whose generator maps
each basis vector \( e_i \) to \( (q_{ij})_{j \in \N} \) is the transition
semigroup of \( X \).
This identification does not require the lower bound~\eqref{eq:lower-bound}.
For use in Section~\ref{sec:extensions}, we state the lemmas in greater
generality.
We work with a contraction semigroup \( S \) and replace the basis vectors
\( e_i \) by vectors \( \xi_i \in \ell^1 \).
By a \emph{contraction semigroup} we mean a strongly continuous semigroup whose
operators have norm at most one.
The proof of Theorem~\ref{thm:main} uses these lemmas only with \( S = T \) and
\( \xi_i = e_i \), and the reader may keep this case in mind throughout.
The argument starts from an integral identity for the orbits of a semigroup.

\begin{lemma}[First-jump identity]
\label{lem:general-first-jump}
Let \( S \) be a strongly continuous semigroup on \( \ell^1 \) with generator
\( B \), and let \( v \in D(B) \).
If \( Bv = q(w - v) \) for some \( q > 0 \) and \( w \in \ell^1 \), then
\[
S(t)v = \e^{-qt}v + q \int_{0}^{t} \e^{-qs}S(t - s)w\dd s,
\qquad t \ge 0.
\]
If \( Bv = 0 \), then \( S(t)v = v \) for every \( t \ge 0 \).
\end{lemma}

If \( T \) is a Markov semigroup whose generator \( A \) satisfies
\( e_i \in D(A) \) and \( Ae_i = (q_{ij})_{j \in \N} \) for every
\( i \in \N \), then \( Ae_i = q_i(\mu_i - e_i) \) at every active state
\( i \), so the lemma gives
\[
T(t)e_i = \e^{-q_i t}e_i + q_i \int_0^t \e^{-q_i s}T(t - s)\mu_i\dd s,
\qquad t \ge 0.
\]
Coordinatewise, this is the integral form of the Kolmogorov backward equations
for \( T \) under these
hypotheses~\cite[Section~2.5.6]{bobrowski:generators:2021}.
For the minimal process, conditioning on the first jump gives the corresponding
formula for its transition
probabilities~\cite[equation~(2.1)]{norris:markov:1997}.
The first term accounts for a holding time longer than \( t \), and the integral
averages over the first jump time and the next state with distribution
\( \mu_i \).
We derive the identity directly from the generator in \( \ell^1 \), without
assuming that \( T \) is the transition semigroup of \( X \).

\begin{proof}
Fix \( t > 0 \).
Since \( v \in D(B) \), the orbit \( s \mapsto S(s)v \) is continuously
differentiable on \( [0,+\infty) \) in \( \ell^1 \), with derivative
\( S(s)Bv \), understood as the right derivative at \( s = 0 \).
If \( Bv = 0 \), the orbit is therefore constant and \( S(t)v = v \).
Suppose that \( Bv = q(w - v) \), so that \( qv + Bv = qw \).
Using the product rule, we obtain
\[
\frac{\dd}{\dd s} \lrp[\big]{ \e^{-qs}S(t - s)v }
= -\e^{-qs}S(t - s)(qv + Bv)
= -q\e^{-qs}S(t - s)w.
\]
The derivative is continuous on \( [0,t] \), with the usual one-sided
interpretation at the endpoints.
The values of \( \e^{-qs}S(t - s)v \) at \( s = 0 \) and \( s = t \) are
\( S(t)v \) and \( \e^{-qt}v \), respectively.
By the fundamental theorem of calculus in \( \ell^1 \), integration over
\( [0,t] \) gives the required identity for \( t > 0 \).
For \( t = 0 \) it follows from \( S(0) = I \).
\end{proof}

Let \( S \) be a contraction semigroup on \( \ell^1 \) with generator \( B \),
and let \( \xi_i \in D(B) \), \( i \in \N \), be vectors with
\( \norm{ \xi_i } \le 1 \) and
\begin{equation}
\label{eq:state-vectors}
B\xi_i = \sum_{j \ne i} q_{ij}(\xi_j - \xi_i),
\qquad i \in \N.
\end{equation}
The series converges absolutely in \( \ell^1 \), since
\( \norm{ \xi_j - \xi_i } \le 2 \) and \( \sum_{j \ne i} q_{ij} = q_i \).
If we associate the vector \( \xi_i \) with state \( i \), then a jump from
\( i \) to \( j \) changes the vector by \( \xi_j - \xi_i \).
The right-hand side of~\eqref{eq:state-vectors} is the sum of these changes
weighted by the corresponding jump rates.
For a Markov semigroup \( T \) whose generator maps each \( e_i \) to
\( (q_{ij})_{j \in \N} \), condition~\eqref{eq:state-vectors} holds with
\( S = T \) and \( \xi_i = e_i \), because conservativity gives
\( (q_{ij})_{j \in \N} = \sum_{j \ne i} q_{ij}(e_j - e_i) \).

We compare \( X \) with \( S \) through processes that follow \( X \) for
finitely many jumps and afterwards evolve according to \( S \).
For \( n \in \N_0 \) let
\[
\cG_n = \sigma(X_0,\dotsc,X_n,\Theta_0,\dotsc,\Theta_{n - 1}).
\]
The \( \sigma \)-algebra \( \cG_n \) records the first \( n + 1 \) states of the
embedded chain and the first \( n \) exponential clocks, and hence the jump
times \( \sigma_0,\dotsc,\sigma_n \).

Let \( t > 0 \), and for each \( n \in \N_0 \) define
\( \nu_n \colon \Omega \to \ell^1 \) by
\begin{equation}
\label{eq:continuation-martingale}
\nu_n =
\begin{cases}
\xi_{X(t)}, & \text{if \( t < \sigma_n \)},\\
S(t - \sigma_n)\xi_{X_n}, & \text{if \( t \ge \sigma_n \)}.
\end{cases}
\end{equation}
Because \( X(\sigma_n) = X_n \) whenever \( \sigma_n \) is finite, \( \nu_n \)
is the value of \( S(t - s)\xi_{X(s)} \) at time
\( s = \min \set{ \sigma_n,t } \).
For \( S = T \) and \( \xi_i = e_i \), \( \nu_n \) is a probability vector.
Given \( \cG_n \), it describes the distribution at time \( t \) obtained by
following \( X \) up to \( \sigma_n \) and using \( T \) for any remaining time.
Since \( \sigma_0 = 0 \), we have \( \nu_0 = S(t)\xi_{X_0} \), so that
\( \nu_0 = S(t)\xi_i \) almost surely under \( \P_i \) for each \( i \in \N \).
On every path with \( \zeta > t \), the sequence \( (\nu_n)_{n \ge 0} \)
eventually equals \( \xi_{X(t)} \).

Consider first the case \( S = T \) and \( \xi_i = e_i \).
If \( T \) were the transition semigroup of \( X \), the Markov property of
\( X \) would make \( s \mapsto T(t - s)e_{X(s)} \) a martingale on \( [0,t] \).
By Doob's optional sampling
theorem~\cite[Theorem~7.29]{kallenberg:foundations:2002}, its values at the
times \( \min \set{ \sigma_n,t } \) would then form a discrete-time martingale.
In the next lemma we instead use the first-jump identity to show, for a general
\( S \), that postponing the switch from \( X \) to \( S \) by one jump
preserves the conditional mean, so that \( (\nu_n)_{n \ge 0} \) is a martingale
with respect to \( (\cG_n)_{n \ge 0} \) under every \( \P_i \).
We also prove that this martingale converges almost surely in \( \ell^1 \), even
when explosion is possible.
Under nonexplosion, the mean of the limit gives
\( S(t)\xi_i = \E_i \xi_{X(t)} \).
We use the norm convergence in Section~\ref{sec:markov-jump-representation} to
rule out explosion under~\eqref{eq:lower-bound}.

\begin{lemma}[Continuation martingale]
\label{lem:continuation-martingale}
Let \( S \) be a contraction semigroup on \( \ell^1 \) with generator \( B \),
let \( \xi_i \in D(B) \), \( i \in \N \), be vectors of norm at most one
satisfying~\eqref{eq:state-vectors}, and let \( t > 0 \).
Then for each \( n \in \N_0 \) the vector \( \nu_n \) given
by~\eqref{eq:continuation-martingale} is \( \cG_n \)-measurable and
\( \norm{ \nu_n } \le 1 \).
Moreover,
\[
\E_i[\nu_{n + 1} \mid \cG_n] = \nu_n,
\qquad n \in \N_0,\ i \in \N,
\]
and for every \( i \in \N \) the sequence \( (\nu_n)_{n \ge 0} \) converges
\( \P_i \)-almost surely in \( \ell^1 \) to a random vector \( \nu_{\infty} \)
with \( \E_i\nu_{\infty} = S(t)\xi_i \).
If \( S \) is Markov and \( \xi_j = e_j \) for all \( j \in \N \), the limit is
a probability vector almost surely under every \( \P_i \).
If \( X \) is nonexplosive, then for each initial state \( i \) we have
\( \nu_{\infty} = \xi_{X(t)} \) almost surely.
\end{lemma}

\begin{proof}
Fix an arbitrary initial state \( i \in \N \).
Throughout the proof, all almost sure statements refer to \( \P_i \).

\resetsteps

\step[Measurability.]
On the event \( \set{ t < \sigma_n } \), we have \( X(t) \in \N \) since
\( \sigma_n \le \zeta \).
There is a unique integer \( m \) with \( 0 \le m < n \) such that
\( \sigma_m \le t < \sigma_{m + 1} \), where \( \sigma_{m + 1} \) may equal
\( +\infty \).
Thus \( X(t) = X_m \) is determined there by \( X_0,\dotsc,X_{n - 1} \) and
\( \Theta_0,\dotsc,\Theta_{n - 1} \), without any assumption of nonexplosion.
On the complementary event, \( \nu_n = S(t - \sigma_n)\xi_{X_n} \) is
\( \cG_n \)-measurable, since \( \sigma_n \) and \( X_n \) are
\( \cG_n \)-measurable and \( u \mapsto S(u)\xi_k \) is continuous for every
\( k \in \N \).
Hence each \( \nu_n \) is \( \cG_n \)-measurable, and \( \norm{ \nu_n } \le 1 \)
because \( S \) is contractive and \( \norm{ \xi_k } \le 1 \) for every
\( k \in \N \).

\step[{The martingale property: \( \E_i[\nu_{n + 1} \mid \cG_n] = \nu_n \).}]
If \( t < \sigma_n \), then \( t < \sigma_{n + 1} \), and
\( \nu_{n + 1} = \nu_n = \xi_{X(t)} \).
If \( t \ge \sigma_n \) and \( X_n \) is absorbing, then
\( \sigma_{n + 1} = +\infty \) and \( B\xi_{X_n} = 0 \)
by~\eqref{eq:state-vectors}, so Lemma~\ref{lem:general-first-jump} gives
\( S(s)\xi_{X_n} = \xi_{X_n} \) for all \( s \ge 0 \).
Hence \( \nu_{n + 1} = \nu_n = \xi_{X_n} \).
Since both these events belong to \( \cG_n \), it remains to consider, for each
active state \( j \), the event \( C_j = \set{ t \ge \sigma_n,\ X_n = j } \),
which also belongs to \( \cG_n \).

Fix such a state \( j \) and put \( U = t - \min \set{ \sigma_n,t } \), which is
a \( \cG_n \)-measurable random variable.
On \( C_j \), we have \( U = t - \sigma_n \), \( H_n = \Theta_n/q_j \) and
\( \sigma_{n + 1} = \sigma_n + H_n \), so~\eqref{eq:continuation-martingale}
gives
\[
\nu_{n + 1}
= \ind_{\set{ H_n > U }}\xi_j
  + \ind_{\set{ H_n \le U }}S(U - H_n)\xi_{X_{n + 1}}.
\]
Here and below, a term involving an indicator is understood to be zero outside
the indicated event, so that \( S \) is evaluated only at nonnegative times.
Each coordinate of the right-hand side is a bounded Borel function of \( U \),
\( \Theta_n \) and \( X_{n + 1} \), since \( \norm{ S(u)\xi_k } \le 1 \) and
\( u \mapsto S(u)\xi_k \) is continuous for every \( k \in \N \).

The clock \( \Theta_n \) is independent of the \( \sigma \)-algebra generated by
\( \cG_n \) and \( X_{n + 1} \).
Since the embedded chain is independent of the clocks, its Markov property gives
\( \P_i(X_{n + 1} = k \mid \cG_n) = \mu_{X_n}(k) \) for every \( k \in \N \).
Hence the conditional distribution of \( (\Theta_n,X_{n + 1}) \) given
\( \cG_n \) is the product of the exponential distribution with mean one and
\( \mu_{X_n} \).
Since \( U \) is \( \cG_n \)-measurable, we can compute the conditional
expectation given \( \cG_n \) by holding \( U \) fixed and integrating over
\( \Theta_n \) and \( X_{n + 1} \) with respect to this conditional
distribution.
More precisely, the disintegration
theorem~\cite[Theorem~6.4]{kallenberg:foundations:2002} gives
\[
\E_i[\varphi(U,\Theta_n,X_{n + 1}) \mid \cG_n]
= \int_0^{+\infty} \e^{-\theta}
  \sum_{k \in \N} \mu_{X_n}(k) \varphi(U,\theta,k)\dd \theta
\]
for every bounded Borel function
\( \varphi \colon [0,t] \times (0,+\infty) \times \N \to \R \).
For complex-valued \( \varphi \) we apply the formula to its real and imaginary
parts.
We now apply this identity to each coordinate of \( \nu_{n + 1} \) on \( C_j \),
where \( X_n = j \) and \( H_n = \Theta_n/q_j \).
After the substitution \( \theta = q_j s \), we obtain
\[
\E_i[\nu_{n + 1} \mid \cG_n]
= \int_0^{+\infty} q_j\e^{-q_j s} \sum_{k \in \N} \mu_j(k)
  \lrp[\big]{ \ind_{(U,+\infty)}(s)\xi_j + \ind_{(0,U]}(s)S(U - s)\xi_k }\dd s.
\]
Put \( w_j = \sum_{k \in \N} \mu_j(k)\xi_k \), so that \( w_j = \mu_j \) when
\( \xi_k = e_k \) for every \( k \in \N \).
The inner sum equals
\( \ind_{(U,+\infty)}(s)\xi_j + \ind_{(0,U]}(s)S(U - s)w_j \), since \( \mu_j \)
is a probability vector, the series defining \( w_j \) converges absolutely in
\( \ell^1 \) and \( S(U - s) \) is bounded for \( s \in [0,U] \).
Since \( \mu_j(k) = q_{jk}/q_j \) for \( k \ne j \) and \( \mu_j(j) = 0 \),
condition~\eqref{eq:state-vectors} reads \( B\xi_j = q_j(w_j - \xi_j) \).
Hence Lemma~\ref{lem:general-first-jump} gives, on \( C_j \),
\[
\E_i[\nu_{n + 1} \mid \cG_n]
= \e^{-q_j U}\xi_j + q_j \int_0^U \e^{-q_j s}S(U - s)w_j\dd s
= S(U)\xi_j
= \nu_n.
\]

\step[Almost sure convergence of \( \nu_n \) in \( \ell^1 \).]
Fix \( k \in \N \).
By the preceding step, \( (\nu_n(k))_{n \ge 0} \) is a martingale bounded in
absolute value by one.
The martingale convergence
theorem~\cite[Theorem~4.2.11]{durrett:probability:2019}, applied separately to
the real and imaginary parts in the complex case, gives almost sure convergence
to a limit \( \nu_{\infty}(k) \).
Since a martingale has constant mean, the dominated convergence theorem gives
\( \E_i\nu_{\infty}(k) = \E_i\nu_0(k) = (S(t)\xi_i)(k) \).
There are only countably many coordinates, so almost surely all of them
converge, and Fatou's lemma gives \( \norm{ \nu_{\infty} } \le 1 \).
Hence \( \nu_{\infty} \) is a random vector in \( \ell^1 \) with
\( \E_i\nu_{\infty} = S(t)\xi_i \).

If \( x_n \to x \) coordinatewise in \( \ell^1 \) and
\( \norm{ x_n } \to \norm{ x } \) as \( n \to +\infty \), then \( x_n \to x \)
in norm (see the proof of~\cite[Lemma~1.32]{kallenberg:foundations:2002} with
\( p = 1 \) and counting measure on \( \N \)).
It therefore remains to prove that
\( \norm{ \nu_n } \to \norm{ \nu_{\infty} } \) almost surely.

Suppose first that \( S \) is Markov and \( \xi_j = e_j \) for all
\( j \in \N \).
Each \( \nu_n \) is then a point mass or its image under a Markov operator, and
hence a probability vector.
Thus the coordinates of \( \nu_{\infty} \) are nonnegative, and Tonelli's
theorem gives
\[
\E_i\norm{ \nu_{\infty} }
= \sum_{k \in \N} \E_i\nu_{\infty}(k)
= \sum_{k \in \N} (S(t)e_i)(k)
= 1.
\]
Since \( \norm{ \nu_{\infty} } \le 1 \), it follows that \( \nu_{\infty} \) is
almost surely a probability vector, so that
\( \norm{ \nu_n } = 1 = \norm{ \nu_{\infty} } \) for every \( n \in \N_0 \).

In the general case, the martingale property and the conditional triangle
inequality give
\[
\abs{ \nu_n(k) }
= \abs[\big]{ \E_i[\nu_{n + 1}(k) \mid \cG_n] }
\le \E_i[\abs{ \nu_{n + 1}(k) } \mid \cG_n],
\qquad k \in \N.
\]
Summing over \( k \in \N \) and applying the monotone convergence theorem for
conditional expectations, we obtain
\( \norm{ \nu_n } \le \E_i[\norm{ \nu_{n + 1} } \mid \cG_n] \), so
\( (\norm{ \nu_n })_{n \ge 0} \) is a submartingale with values in \( [0,1] \).
The martingale convergence theorem shows that \( \norm{ \nu_n } \) converges
almost surely as \( n \to +\infty \), and Fatou's lemma gives
\( \norm{ \nu_{\infty} } \le \lim_{n \to +\infty} \norm{ \nu_n } \).
Taking expectations in the coordinatewise inequality above, we see that
\( \E_i\abs{ \nu_n(k) } \) is nondecreasing in \( n \), and the dominated
convergence theorem identifies its limit as \( \E_i\abs{ \nu_{\infty}(k) } \).
Tonelli's theorem and the monotone convergence theorem, followed by the
dominated convergence theorem for \( \norm{ \nu_n } \), give
\[
\E_i\norm{ \nu_{\infty} }
= \sum_{k \in \N} \lim_{n \to +\infty} \E_i\abs{ \nu_n(k) }
= \lim_{n \to +\infty} \E_i\norm{ \nu_n }
= \E_i \lim_{n \to +\infty} \norm{ \nu_n }.
\]
Since \( \norm{ \nu_{\infty} } \le \lim_{n \to +\infty} \norm{ \nu_n } \), we
conclude that \( \norm{ \nu_n } \to \norm{ \nu_{\infty} } \) almost surely.

\step[The limit under nonexplosion.]
If \( X \) is nonexplosive, then almost surely \( t < \sigma_n \) for all
sufficiently large \( n \).
Hence \( \nu_n \) eventually equals \( \xi_{X(t)} \).
Passing to the limit gives \( \nu_{\infty} = \xi_{X(t)} \) almost surely.
\end{proof}

\begin{corollary}[Identification under nonexplosion]
\label{cor:nonexplosive-identification}
Let \( T \) be a Markov semigroup on \( \ell^1 \) whose generator \( A \)
satisfies \( e_i \in D(A) \) and \( Ae_i = (q_{ij})_{j \in \N} \) for every
\( i \in \N \).
If \( X \) is nonexplosive, then \( T \) is the transition semigroup of \( X \),
that is,
\[
\cL_{\nu}(X(t)) = T(t)\nu
\]
for every probability vector \( \nu \) on \( \N \) and every \( t \ge 0 \).
\end{corollary}

\begin{proof}
As noted after~\eqref{eq:state-vectors}, Lemma~\ref{lem:continuation-martingale}
applies with \( S = T \) and \( \xi_i = e_i \).
Let \( i \in \N \) and \( t > 0 \), and let \( \nu_{\infty} \) be the limit in
that lemma.
Since \( \nu_{\infty} = e_{X(t)} \) almost surely under \( \P_i \) and
\( \E_i\nu_{\infty} = T(t)e_i \), we have
\[
\cL_i(X(t)) = \E_ie_{X(t)} = \E_i\nu_{\infty} = T(t)e_i.
\]
At time zero, \( \cL_i(X(0)) = e_i = T(0)e_i \).
Let \( \nu \) be a probability vector on \( \N \).
Since the series \( \sum_{i \in \N} \nu(i)e_i \) converges to \( \nu \) in
\( \ell^1 \) and each \( T(t) \) is bounded, \eqref{eq:initial-mixture} gives
\[
\cL_{\nu}(X(t))
= \sum_{i \in \N} \nu(i)\cL_i(X(t))
= \sum_{i \in \N} \nu(i)T(t)e_i
= T(t)\nu,
\qquad t \ge 0,
\]
which proves the corollary.
\end{proof}

For another proof of Corollary~\ref{cor:nonexplosive-identification}, recall
that the transition probabilities of \( X \) form the minimal nonnegative
solution of the Kolmogorov backward
equations~\cite[Theorems~2.8.3 and~2.8.4]{norris:markov:1997}.
Kato's minimal positive contraction semigroup
\( S \)~\cite[Theorem~1]{kato:semigroups:1954} also satisfies these equations,
so \( \P_i(X(t) = j) \le (S(t)e_i)(j) \).
Since \( X \) is nonexplosive and \( S \) is contractive, summing over \( j \)
forces equality in every entry.
Thus \( S \) preserves mass.
By Kato's uniqueness theorem~\cite[Theorem~3]{kato:semigroups:1954}, it is the
only strongly continuous semigroup whose generator agrees with \( A \) on the
standard basis, so \( T = S \).

We use the martingale proof because Lemma~\ref{lem:continuation-martingale}
gives convergence in norm even when explosion is possible.
This allows us to rule out explosion by the same argument in the Markov case and
in the signed representation of Section~\ref{sec:extensions}.

\subsection{Nonexplosion under the lower bound}
\label{sec:markov-jump-representation}

We use~\eqref{eq:lower-bound} to rule out explosion and then apply
Corollary~\ref{cor:nonexplosive-identification} to identify \( T \) as the
transition semigroup of \( X \).
Along almost every path exploding by time \( t \), the norm convergence in
Lemma~\ref{lem:continuation-martingale} and strong continuity would give
\( T(t)e_{X_n} \to T(\zeta)\nu_{\infty} \) in \( \ell^1 \).
Successive states on such paths are almost surely distinct,
so~\eqref{eq:lower-bound} keeps \( T(t)e_{X_n} \) and \( T(t)e_{X_{n+1}} \) at
least \( 2c^{\ceil{ t/a }} \) apart.
The following lemma shows that it suffices to bound these distances away from
zero for each fixed \( t > 0 \).

\begin{lemma}[Nonexplosion]
\label{lem:separated-jumps}
Let \( (q_{ij})_{i,j \in \N} \) be a conservative \( Q \)-matrix with minimal
process \( X \), and let \( S \) and \( (\xi_i)_{i \in \N} \) be as in
Lemma~\textnormal{\ref{lem:continuation-martingale}}.
Suppose that for every \( t > 0 \) there is \( \kappa > 0 \) such that
\begin{equation}
\label{eq:separated-jumps}
\norm{ S(t)(\xi_j - \xi_k) } \ge \kappa,
\qquad j,k \in \N,\ j \ne k.
\end{equation}
Then \( X \) is nonexplosive.
\end{lemma}

\begin{proof}
Fix \( i \in \N \) and \( t > 0 \), and choose \( \kappa > 0 \) as
in~\eqref{eq:separated-jumps}.
By Lemma~\ref{lem:continuation-martingale}, the sequence \( (\nu_n)_{n \ge 0} \)
defined by~\eqref{eq:continuation-martingale} for this \( t \) converges in
\( \ell^1 \) to \( \nu_{\infty} \) almost surely under \( \P_i \).
Since \( \mu_j(j) = 0 \) for every active state \( j \), almost surely
\( X_{n + 1} \ne X_n \) for every \( n \in \N_0 \) such that \( X_n \) is
active.
Fix a realisation with both properties and suppose that \( \zeta \le t \).
Every \( X_n \) is then active, since a visit to an absorbing state gives an
infinite holding time.

For every \( n \in \N_0 \) we have \( \sigma_n \le \zeta \le t \), so
by~\eqref{eq:continuation-martingale} and the semigroup law,
\( S(t)\xi_{X_n} = S(\sigma_n)\nu_n \).
Contractivity gives
\[
\norm{ S(t)\xi_{X_n} - S(\zeta)\nu_{\infty} }
\le \norm{ \nu_n - \nu_{\infty} }
  + \norm{ (S(\sigma_n) - S(\zeta))\nu_{\infty} }.
\]
The first term tends to zero by the choice of realisation.
Since \( \sigma_n \to \zeta < +\infty \) and \( \nu_{\infty} \) is fixed for
this realisation, the second term tends to zero by strong continuity of \( S \).
Thus \( S(t)\xi_{X_n} \to S(\zeta)\nu_{\infty} \) in \( \ell^1 \), so the
distance between successive terms tends to zero.
Since \( X_{n + 1} \ne X_n \) for every \( n \in \N_0 \),
\eqref{eq:separated-jumps} bounds each such distance below by \( \kappa > 0 \).
This contradiction gives \( \P_i(\zeta \le t) = 0 \) for every \( t > 0 \).
Letting \( t \to +\infty \) through the positive integers, we obtain
\( \P_i(\zeta < +\infty) = 0 \).
Since \( i \) was also arbitrary, \eqref{eq:initial-mixture} shows that \( X \)
is nonexplosive.
\end{proof}

\begin{proposition}[Representation by the minimal process]
\label{prop:jump-realisation}
Let \( T \) be a Markov semigroup on \( \ell^1 \)
satisfying~\eqref{eq:lower-bound}, and let \( X \) be the minimal process of its
intensity matrix.
Then \( X \) is nonexplosive and \( T \) is its transition semigroup, that is,
\[
\cL_{\nu}(X(t)) = T(t)\nu
\]
for every probability vector \( \nu \) on \( \N \) and every \( t \ge 0 \).
\end{proposition}

For Markov groups, this representation was stated by
Williams~\cite[p.~284]{williams:semigroups:1969}.
We prove it from~\eqref{eq:lower-bound} alone.

\begin{proof}
By Lemma~\ref{lem:atom-domains}, the intensity matrix of \( T \) is a
conservative \( Q \)-matrix, and the generator \( A \) of \( T \) satisfies
\( e_i \in D(A) \) and \( Ae_i = (q_{ij})_{j \in \N} \) for every
\( i \in \N \).
As noted after~\eqref{eq:state-vectors}, Lemma~\ref{lem:continuation-martingale}
thus applies with \( S = T \) and \( \xi_i = e_i \).

Let \( t > 0 \) and write \( m = \ceil{ t/a } \).
Since \( T(a) \) preserves mass, it maps \( \ell^1_0 \) into itself, and
repeated use of~\eqref{eq:lower-bound} together with contractivity gives
\[
\norm{ T(t)x } \ge \norm{ T(ma)x } \ge c^m\norm{ x },
\qquad x \in \ell^1_0.
\]
For \( j \ne k \), the vector \( e_j - e_k \) has mass zero and norm two,
so~\eqref{eq:separated-jumps} holds with \( \kappa = 2c^m \).
Lemma~\ref{lem:separated-jumps} therefore shows that \( X \) is nonexplosive,
and Corollary~\ref{cor:nonexplosive-identification} identifies \( T \) as its
transition semigroup.
\end{proof}

\subsection{Reduction to Theorem~\ref{thm:minimal-processes}}
\label{sec:reduction}

Using the representation in Proposition~\ref{prop:jump-realisation}, we deduce
condition~\eqref{eq:uniform-separation} from the lower
bound~\eqref{eq:lower-bound}, with the same \( a \) and \( c \).
We then show that if the exit rates of \( X \) are uniformly bounded, the norm
of the generator of \( T \) is twice their supremum.

\begin{proposition}[Reduction to the minimal process]
\label{prop:reduction}
Let \( T \) be a Markov semigroup on \( \ell^1 \)
satisfying~\eqref{eq:lower-bound}, let \( A \) be its generator, and let \( X \)
be the minimal process of its intensity matrix.
Then \( X \) satisfies~\eqref{eq:uniform-separation} with the same \( a \) and
\( c \).
Moreover, if \( q_* = \sup_{i \in \N} q_i \) is finite, then \( A \) is bounded
and \( \norm{ A } = 2q_* \).
\end{proposition}

\begin{proof}
By Proposition~\ref{prop:jump-realisation}, \( T \) is the transition semigroup
of \( X \).
For every active state \( i \in \N \), the vector \( e_i - \mu_i \) has mass
zero and norm two, since \( \mu_i \) is a probability vector with
\( \mu_i(i) = 0 \).
Therefore~\eqref{eq:lower-bound} gives
\[
\norm{ \cL_i(X(a)) - \cL_{\mu_i}(X(a)) } = \norm{ T(a)(e_i - \mu_i) } \ge 2c.
\]
This proves~\eqref{eq:uniform-separation}.

Suppose that \( q_* < +\infty \).
By Lemma~\ref{lem:atom-domains}, every \( e_i \) belongs to \( D(A) \), and
\( \norm{ Ae_i } = 2q_i \le 2q_* \) because the intensity matrix is
conservative.
Hence every finitely supported vector \( x \in \ell^1 \) belongs to \( D(A) \)
and satisfies \( \norm{ Ax } \le 2q_*\norm{ x } \).
The generator \( A \) is closed;
see~\cite[Corollary~1.2.5]{pazy:semigroups:1983}.
Since finitely supported vectors are dense in \( \ell^1 \), it follows that
\( D(A) = \ell^1 \) and \( \norm{ A } \le 2q_* \).
On the other hand, \( 2q_i = \norm{ Ae_i } \le \norm{ A } \) for every
\( i \in \N \), and taking the supremum over \( i \) gives
\( \norm{ A } = 2q_{*} \).
\end{proof}

For a Markov semigroup \( T \) satisfying~\eqref{eq:lower-bound},
Proposition~\ref{prop:reduction} gives the uniform separation
condition~\eqref{eq:uniform-separation} for the associated minimal process.
By Theorem~\ref{thm:minimal-processes}, \( aq_* \le h^{-1}(c) \), so the
generator \( A \) of \( T \) is bounded and
\( a\norm{ A } = 2aq_* \le 2h^{-1}(c) \).
The main task is therefore to prove Theorem~\ref{thm:minimal-processes}, in
which no semigroup appears, and we do so in
Sections~\ref{sec:delay}--\ref{sec:uniformisation}.
The bound on the exit rates obtained in
Section~\ref{sec:separation-to-bounded-rates} already proves Kendall's
conjecture; see Corollary~\ref{cor:kendall-conjecture}.
In Section~\ref{sec:markov-proof} we complete the proof of
Theorem~\ref{thm:main} by establishing the converse implication, deriving the
remaining bounds and showing that \( 2\log(1/c) \) is attained for
\( c \ge 1/\e \).

\section{Deleting a holding time}
\label{sec:delay}

Suppose that the minimal process \( X \) constructed in
Section~\ref{sec:jump-process} starts at an active state \( i \).
We delete its first holding time by taking the first jump as the new time
origin.
By the restart property~\eqref{eq:shift-distribution}, the resulting process has
the same distribution at each time as \( X \) started from \( \mu_i \), the
distribution of the state reached at the jump.
Condition~\eqref{eq:uniform-separation} therefore requires the distributions at
time \( a \) with and without the first holding time to be at least \( 2c \)
apart in \( \ell^1(\N_{\Delta}) \).

In this section, we prove upper bounds on the effect of the deletion.
We prescribe the sequence of states visited by the process, so that only the
holding times are random, and estimate the distance between the distributions of
the two processes at a given time \( t > 0 \).
Lemma~\ref{lem:terminal-coincidence} shows that this distance is small if the
process is likely to have been absorbed, or to have exploded, by time \( t \).
Suppose now that a particular visit is likely to have begun by time \( t \).
Our main estimate (Proposition~\ref{prop:finite-segment-comparison}) shows that
the distance is then small if the standard deviation of the departure time for
that visit is much larger than the mean of the deleted holding time.
This is the mechanism described in Section~\ref{sec:bounded-exit-rates} for
equal holding means.
In Section~\ref{sec:separation-to-bounded-rates}, we average both estimates over
the embedded chain and combine them with~\eqref{eq:uniform-separation} to bound
the exit rates.

\subsection{Deletion along a fixed state sequence}
\label{sec:fixed-sequence}

Let \( x = (x_n)_{n \ge 0} \) be a state sequence.
We write \( X^x \) for the process obtained from \( X \) by taking \( x \) as
its state sequence, that is,
\[
X^x(t,\theta) = X(t,x,\theta),
\qquad t \ge 0,\ \theta \in (0,+\infty)^{\N_0}.
\]
Since \( X(t) \) is measurable on \( \Omega \) for each \( t \ge 0 \), this
defines a process on the clock space with probability measure \( \Pi \).
As in Section~\ref{sec:distributions}, we view the distribution of an
\( \N_{\Delta} \)-valued random variable \( Z \) as a probability vector in
\( \ell^1(\N_{\Delta}) \), and we write \( \cL(Z) \) for this distribution when
the probability measure is clear from the context.
For random variables on the clock space, this measure is \( \Pi \).

The holding times \( (H_n^x)_{n \ge 0} \), the jump times
\( (\sigma_n^x)_{n \ge 0} \) and the explosion time \( \zeta^x \) of \( X^x \)
are obtained in the same way, so that, for example,
\( H_n^x(\theta) = H_n(x,\theta) \).
For each \( n \in \N_0 \) with \( x_n \) active, we write
\( \eta_n = \tau_{x_n} \), suppressing the dependence on \( x \).
Then \( H_n^x = \eta_n\Theta_n \), where \( \Theta_n(\theta) = \theta_n \).
Under \( \Pi \), the holding times at active states are therefore independent
exponential random variables with means \( \eta_n \).

If \( x_0 \) is active, then \( H_0^x \) is finite, and deleting it gives the
process
\[
\haX^x(t) = X^x(H_0^x + t),
\qquad t \ge 0.
\]
Since \( H_0^x(\theta) = \sigma_1(x,\theta) \), formula~\eqref{eq:shift} with
\( n = 1 \) gives
\begin{equation}
\label{eq:deleted-process}
\haX^x(t,\theta) = X(t,\Phi(x,\theta)),
\qquad t \ge 0,\ \theta \in (0,+\infty)^{\N_0}.
\end{equation}
For each \( t \ge 0 \), the map \( \theta \mapsto \haX^x(t,\theta) \) is
therefore a random variable on the clock space, obtained by fixing \( x \) in
the measurable map \( X(t) \circ \Phi \).
The process \( \haX^x \) starts at \( x_1 \) and uses the remaining holding
times \( H_1^x,H_2^x,\dotsc \).
It takes the value \( \Delta \) from time \( \zeta^x - H_0^x \) onwards.

If \( x_0 \) is active, we measure the effect of the deletion at time
\( t > 0 \) by
\begin{equation}
\label{eq:deletion-distance}
d^x(t) = \norm{ \cL(X^x(t)) - \cL(\haX^x(t)) }.
\end{equation}
Both distributions are probability vectors, so \( d^x(t) \le 2 \).
Since \( X^x \) and \( \haX^x \) are defined on the same probability space, we
can also bound \( d^x(t) \) by twice the probability that they differ at time
\( t \).
For \( \N_{\Delta} \)-valued random variables \( Z \) and \( Z' \) on the clock
space, the vector \( e_Z - e_{Z'} \) vanishes when \( Z = Z' \) and has norm two
otherwise.
Since its expectation under \( \Pi \) is \( \cL(Z) - \cL(Z') \), the triangle
inequality gives the \emph{coupling bound}
\[
\norm{ \cL(Z) - \cL(Z') } \le 2\Pi(Z \ne Z').
\]

\subsection{Absorption and explosion}
\label{sec:absorption-explosion}

Once \( X^x \) has reached an absorbing state or \( \Delta \), deleting its
first holding time no longer affects its state.
This gives an upper bound on \( d^x(t) \) in terms of the mean time to
absorption or explosion.

\begin{lemma}[Comparison after absorption or explosion]
\label{lem:terminal-coincidence}
Let \( x = (x_n)_{n \ge 0} \) be a state sequence with \( x_0 \) active.
Then
\[
d^x(t) \le \frac{2}{t} \sum_{n = 0}^N \eta_n,
\qquad t > 0,
\]
where \( N \) is the largest index such that \( x_0,\dotsc,x_N \) are active,
and \( N = +\infty \) if every state of \( x \) is active.
In the latter case, the right-hand side may be infinite.
\end{lemma}

\begin{proof}
Fix \( t > 0 \), and let \( U = \sum_{n = 0}^N H_n^x \).
If \( N \) is finite, then \( U = \sigma_{N + 1}^x \), and
\( H_{N + 1}^x = +\infty \) because \( x_{N + 1} \) is absorbing, so
\( X^x(s) = x_{N + 1} \) for every \( s \ge U \).
If \( N = +\infty \), then \( U = \zeta^x \) and \( X^x(s) = \Delta \) for every
\( s \ge U \).
In both cases, \( X^x(t) \) and \( \haX^x(t) = X^x(H_0^x + t) \) are equal on
\( \set{ U \le t } \), since \( H_0^x + t \ge t \).
The coupling bound and Markov's inequality therefore give
\[
d^x(t)
\le 2\Pi \lrp[\big]{ X^x(t) \ne \haX^x(t) }
\le 2\Pi(U > t)
\le \frac{2}{t} \sum_{n = 0}^N \eta_n,
\]
since \( U = \sum_{n = 0}^N \eta_n\Theta_n \) has mean
\( \sum_{n = 0}^N \eta_n \) by Tonelli's theorem.
\end{proof}

\subsection{The main estimate}
\label{sec:later-visit}

We now compare the two processes using the departure times for a fixed active
visit \( N \).

\begin{proposition}[Comparison at a later visit]
\label{prop:finite-segment-comparison}
Let \( N \in \N_0 \).
For every state sequence \( x = (x_n)_{n \ge 0} \) such that
\( x_0,\dotsc,x_N \) are active, we have
\[
d^x(t)
\le \frac{4}{t} \sum_{n = 0}^{N - 1} \eta_n
  + \frac{2\eta_0}{\sqrt{\sum_{n = 0}^N \eta_n^2}},
\qquad t > 0.
\]
\end{proposition}

Visit \( N \) of \( X^x \) begins at time \( \sigma_N^x \) and ends at time
\( \sigma_{N + 1}^x \).
Since the holding times are independent and exponential, \( \sigma_N^x \) has
mean \( \sum_{n = 0}^{N - 1} \eta_n \) and \( \sigma_{N + 1}^x \) has variance
\( \sum_{n = 0}^N \eta_n^2 \).
The bound is therefore small if the mean of \( \sigma_N^x \) is much smaller
than \( t \) and the standard deviation of \( \sigma_{N + 1}^x \) is much larger
than the mean \( \eta_0 \) of the deleted holding time.
The proof uses the following two lemmas.

\begin{lemma}[Comparison through a common continuation]
\label{lem:common-continuation}
Let \( Y = (Y(t))_{t \ge 0} \) be an \( \N_{\Delta} \)-valued process with
right-continuous paths.
On the same probability space, let \( U \) and \( V \) be nonnegative random
variables with densities \( f \) and \( g \), respectively.
Assume that \( U \) and \( V \) are each independent of \( Y \).
Let \( i \in \N \), and for \( s \ge 0 \) let \( Y_s = (Y_s(t))_{t \ge 0} \) be
the delayed process that stays at \( i \) until time \( s \) and then follows
\( Y \), that is,
\[
Y_s(t) =
\begin{cases}
i,& \text{if \( 0 \le t < s \)},\\
Y(t - s),& \text{if \( t \ge s \)}.
\end{cases}
\]
Write \( Y_U(t) \) for the random variable
\( \omega \mapsto Y_{U(\omega)}(t,\omega) \), and similarly for \( V \).
Then, for every \( t > 0 \),
\[
\norm{ \cL(Y_U(t)) - \cL(Y_V(t)) } \le \norm{ f - g }_{L^1(0,+\infty)}.
\]
\end{lemma}

\begin{proof}
Fix \( t > 0 \).
By right continuity of the paths of \( Y \), the map
\( (s,\omega) \mapsto Y_s(t,\omega) \) is left-continuous in \( s \).
It is also \( \sigma(Y) \)-measurable in \( \omega \) for each \( s \), hence
jointly measurable with respect to
\( \mathcal{B}([0,+\infty)) \otimes \sigma(Y) \).
Since \( U \) is independent of \( Y \), the map
\( \omega \mapsto (U(\omega),\omega) \) sends the underlying probability measure
to the product of the distribution of \( U \) and the restriction of that
measure to \( \sigma(Y) \).
The same holds for \( V \).
The change-of-variables formula and Fubini's theorem therefore give
\[
\cL(Y_U(t)) - \cL(Y_V(t)) = \int_0^{+\infty} \cL(Y_s(t))(f(s) - g(s))\dd s,
\]
where the integral is taken coordinatewise.
Each \( \cL(Y_s(t)) \) is a probability vector, so Tonelli's theorem and the
triangle inequality yield
\[
\norm{ \cL(Y_U(t)) - \cL(Y_V(t)) }
\le \int_0^{+\infty} \norm{ \cL(Y_s(t)) } \abs{ f(s) - g(s) }\dd s
= \norm{ f - g }_{L^1(0,+\infty)},
\]
which proves the lemma.
\end{proof}

\begin{lemma}[Deleting an exponential term]
\label{lem:clock-deletion}
Let \( N \in \N \), and let \( H_0,\dotsc,H_N \) be independent exponential
random variables with positive means \( \eta_0,\dotsc,\eta_N \).
Denote by \( f \) and \( g \) the densities of \( \sum_{n = 0}^N H_n \) and
\( \sum_{n = 1}^N H_n \), respectively.
Then
\[
\norm{ f - g }_{L^1(0,+\infty)}
= 2\eta_0\norm{ f }_{\infty}
\le \frac{2\eta_0}{\sqrt{\sum_{n = 0}^N \eta_n^2}},
\]
where \( \norm{ f }_{\infty} \) denotes the essential supremum of \( f \).
\end{lemma}

\begin{proof}
We take \( f \) and \( g \) to be the convolutions of the corresponding
exponential densities.
In particular, \( g \) is continuous on \( (0,+\infty) \).
The convolution formula
\[
f(t) = \frac{1}{\eta_0} \int_0^t \e^{-(t - s)/\eta_0}g(s)\dd s,
\qquad t \ge 0,
\]
therefore shows that \( f \) is continuous on \( [0,+\infty) \), with
\( f(0) = 0 \), and continuously differentiable on \( (0,+\infty) \), with
\[
\eta_0 f'(t) = g(t) - f(t),
\qquad t > 0.
\]

Exponential densities are log-concave on \( \R \).
Since convolution preserves this property
(see~\cite[Section~3.5.2]{boyd:vandenberghe:convex:2004}), the density \( f \)
is log-concave.
As \( f \) is also integrable, it is unimodal and tends to zero as
\( t \to +\infty \).
Choose \( t_* \ge 0 \) such that \( f \) is nondecreasing on \( [0,t_*] \) and
nonincreasing on \( [t_*,+\infty) \).
By continuity, we also have \( f(t_*) = \norm{ f }_{\infty} \).
Using \( \eta_0 f' = g - f \) and \( f(0) = 0 \), we therefore obtain
\[
\norm{ f - g }_{L^1(0,+\infty)}
= \eta_0 \int_0^{+\infty} \abs{ f'(t) }\dd t
= \eta_0 \int_0^{t_*} f'(t)\dd t - \eta_0 \int_{t_*}^{+\infty} f'(t)\dd t
= 2\eta_0\norm{ f }_{\infty}.
\]

By an inequality of Fradelizi~\cite[Theorem~8]{fradelizi:hyperplane:1999}, the
supremum of a log-concave probability density is at most the reciprocal of the
standard deviation of the corresponding distribution; see
also~\cite[Proposition~2.1]{bobkov:chistyakov:concentration:2015} for this
formulation and a short proof.
Independence gives \( \operatorname{Var}\lrp[\big]{ \sum_{n = 0}^N H_n }
= \sum_{n = 0}^N \eta_n^2 \), which yields the stated bound for
\( \norm{ f }_{\infty} \) and completes the proof.
\end{proof}

\begin{proof}[Proof of
Proposition~\textnormal{\ref{prop:finite-segment-comparison}}]
For \( N = 0 \), the right-hand side equals \( 2 \), so the assertion follows
from \( d^x(t) \le 2 \).
Suppose that \( N \ge 1 \).
The holding times \( H_0^x,\dotsc,H_N^x \) are finite, so
\( \sigma_{N + 1}^x < +\infty \), and we let
\[
U = \sigma_{N + 1}^x = \sum_{n = 0}^N H_n^x,
\qquad V = \sigma_{N + 1}^x - H_0^x = \sum_{n = 1}^N H_n^x.
\]
The stay of \( X^x \) at \( x_N \) occupies the interval \( [\sigma_N^x,U) \).
The corresponding interval for \( \haX^x \) is \( [\sigma_N^x - H_0^x,V) \).

Since \( H_0^x + V = U \), both processes follow the same continuation after
this stay, namely
\[
Y(t) = X^x(U + t) = \haX^x(V + t),
\qquad t \ge 0.
\]
By~\eqref{eq:shift} with \( n = N + 1 \), we have
\( Y(t,\theta) = X(t,\Phi^{N + 1}(x,\theta)) \) for all \( t \ge 0 \) and
\( \theta \in (0,+\infty)^{\N_0} \).
Hence \( Y \) has right-continuous paths and each \( Y(t) \) is a measurable
function of \( (\Theta_{N + 1 + m})_{m \ge 0} \).
Since \( U \) and \( V \) are functions of \( \Theta_0,\dotsc,\Theta_N \), the
process \( Y \) is independent of \( U \) and of \( V \).

Fix \( t > 0 \).
As in Lemma~\ref{lem:common-continuation}, for \( s \ge 0 \) let \( Y_s \) be
the process that stays at \( x_N \) until time \( s \) and then follows \( Y \).
We compare \( X^x(t) \) with \( Y_U(t) \), and \( \haX^x(t) \) with
\( Y_V(t) \).
If \( \sigma_N^x \le t < U \), both \( X^x(t) \) and \( Y_U(t) \) equal
\( x_N \).
If \( U \le t \), both equal \( Y(t - U) \), which may be \( \Delta \).
Thus \( X^x(t) = Y_U(t) \) on \( \set{ \sigma_N^x \le t } \), and the coupling
bound gives
\[
\norm{ \cL(X^x(t)) - \cL(Y_U(t)) } \le 2\Pi(\sigma_N^x > t).
\]
Similarly, \( \haX^x(t) = Y_V(t) \) on \( \set{ \sigma_N^x - H_0^x \le t } \),
giving
\[
\norm{ \cL(\haX^x(t)) - \cL(Y_V(t)) } \le 2\Pi(\sigma_N^x - H_0^x > t).
\]

Let \( f \) and \( g \) be the densities of \( U \) and \( V \), respectively.
The triangle inequality and the two coupling bounds give
\[
\begin{aligned}
d^x(t)
&\le 2\Pi(\sigma_N^x > t) + 2\Pi(\sigma_N^x - H_0^x > t)
   + \norm{ \cL(Y_U(t)) - \cL(Y_V(t)) }\\
&\le 4\Pi(\sigma_N^x > t) + \norm{ f - g }_{L^1(0,+\infty)}\\
&\le \frac{4}{t} \sum_{n = 0}^{N - 1} \eta_n
   + \frac{2\eta_0}{\sqrt{\sum_{n = 0}^N \eta_n^2}},
\end{aligned}
\]
where the second inequality uses \( \sigma_N^x - H_0^x \le \sigma_N^x \) and
Lemma~\ref{lem:common-continuation}.
The last inequality follows from Lemma~\ref{lem:clock-deletion} and Markov's
inequality applied to \( \sigma_N^x \), whose mean is
\( \sum_{n = 0}^{N - 1} \eta_n \).
\end{proof}

If every state of \( x \) is active with the same holding mean \( \tau \), then
Proposition~\ref{prop:finite-segment-comparison}, with \( N \) the integer part
of \( (t/\tau)^{2/3} \), gives
\[
d^x(t)
\le \frac{4N\tau}{t} + \frac{2}{\sqrt{N + 1}}
\le 6\lrp[\Big]{ \frac{\tau}{t} }^{1/3}.
\]
Thus, when the common holding mean \( \tau \) is small compared with \( t \),
deleting the first holding time has little effect at time \( t \).
In general, the holding means along \( x \) may vary so much that no choice of
\( N \) makes the bound small.
In Section~\ref{sec:separation-to-bounded-rates}, we use the fact
that~\eqref{eq:uniform-separation} holds at every active state and apply the
bound at every visit of a suitably chosen initial segment of the state sequence.

\section{From uniform separation to bounded exit rates}
\label{sec:separation-to-bounded-rates}

We show in Proposition~\ref{prop:bounded-rates} that
condition~\eqref{eq:uniform-separation} forces the exit rates to be uniformly
bounded, and hence that the minimal process \( X \) is nonexplosive.
We start the process at an active state \( i \) and choose an initial segment of
the embedded chain.
Using the estimates of Section~\ref{sec:delay}, we bound the expected sum of the
holding means over this segment from both sides.
Applying~\eqref{eq:uniform-separation} at \( i \) gives a lower bound
proportional to \( a \), while applying it at every visit in the segment gives
an upper bound proportional to the holding mean \( \tau_i = 1/q_i \).
Both constants of proportionality depend only on \( c \), so \( aq_i \) is
bounded uniformly in \( i \).

\subsection{The hypothesis along the embedded chain}
\label{sec:embedded-chain}

Fix \( a > 0 \).
For a state sequence \( x \) with \( x_0 \) active, we write \( d^x \) for the
distance \( d^x(a) \) defined in~\eqref{eq:deletion-distance}.
Starting at each active visit, we average this distance over the future of the
embedded chain, keeping the states visited so far fixed.
Lemma~\ref{lem:conditional-delay-lower} shows that
under~\eqref{eq:uniform-separation} this conditional mean is at least \( 2c \).

To measure the effect of deleting a holding time, we compare the distributions
obtained by starting the process at two successive visits and running it for
time \( a \) in each case.
For \( (x,\theta) \in \Omega \), put
\[
Y_0(x,\theta) = \cL(X^x(a)),
\qquad Y_n = Y_0 \circ \Phi^n,
\qquad n \in \N_0.
\]
Thus \( Y_n(x,\theta) = \cL(X^y(a)) \), where \( y = (x_{n + m})_{m \ge 0} \).
In computing this distribution we keep \( y \) fixed and average only over the
clocks.
Since \( X(a) \) is measurable, integration with respect to \( \Pi \) shows that
each coordinate of \( Y_0 \) is a measurable function of \( x \), and the same
holds for \( Y_n \).

For \( n \in \N_0 \) put
\[
d_n = \norm{ Y_n - Y_{n + 1} }.
\]
Each \( d_n \) is measurable with values in \( [0,2] \).
If \( x_n \) is active, then by~\eqref{eq:deleted-process} deleting the first
holding time of \( X^y \) shifts both the states and the clocks by one place.
Since the shifted clocks still have distribution \( \Pi \), we have
\( \cL(\haX^y(a)) = Y_{n + 1}(x,\theta) \) and hence \( d_n(x,\theta) = d^y \).

Let
\[
\cF_n = \sigma(X_0,\dotsc,X_n),
\qquad n \in \N_0.
\]
The \( \sigma \)-algebra \( \cF_n \subseteq \cF \) records the first \( n + 1 \)
states of the embedded chain but none of the exponential clocks.

\begin{lemma}[Lower bound at every active visit]
\label{lem:conditional-delay-lower}
Suppose that~\eqref{eq:uniform-separation} holds.
Then, for every \( i \in \N \) and \( n \in \N_0 \),
\begin{equation}
\label{eq:conditional-delay-lower}
\E_i[d_n \mid \cF_n] \ge 2c
\end{equation}
\( \P_i \)-almost surely on the event that \( X_n \) is active.
\end{lemma}

\begin{proof}
Fix \( i \in \N \) and \( n \in \N_0 \).
Let \( C = \set{ X_0 = i_0,\dotsc,X_n = i_n } \) be an atom of \( \cF_n \) with
\( \P_i(C) > 0 \).
By the restart property~\eqref{eq:shift-distribution}, the conditional
distribution of \( \Phi^n \) given \( C \) is \( \P_{i_n} \).
Since \( Y_n = Y_0 \circ \Phi^n \), we have
\( \E_i[Y_n \mid C] = \E_{i_n}Y_0 \).
As this holds for every such atom, we obtain, almost surely under \( \P_i \),
\[
\E_i[Y_n \mid \cF_n] = \E_{X_n}Y_0 = \cL_{X_n}(X(a)),
\]
where the last equality follows by integrating first over the clocks with
respect to \( \Pi \).
Applying this identity at \( n + 1 \) and using the tower property, we obtain
\[
\E_i[Y_{n + 1} \mid \cF_n]
= \E_i[\cL_{X_{n + 1}}(X(a)) \mid \cF_n]
= \sum_{j \in \N} \mu_{X_n}(j)\cL_j(X(a))
= \cL_{\mu_{X_n}}(X(a)),
\]
where the second equality follows from the Markov property of the embedded chain
and the last from~\eqref{eq:initial-mixture}.
The conditional triangle inequality now gives, \( \P_i \)-almost surely,
\[
\E_i[d_n \mid \cF_n]
\ge \norm{ \E_i[Y_n - Y_{n + 1} \mid \cF_n] }
= \norm{ \cL_{X_n}(X(a)) - \cL_{\mu_{X_n}}(X(a)) }.
\]
By~\eqref{eq:uniform-separation}, the right-hand side is at least \( 2c \)
whenever \( X_n \) is active.
\end{proof}

\subsection{The rate bound}
\label{sec:rate-bound}

We can now prove the main result of this section.
The time \( a > 0 \) remains fixed, and we recall that
\( q_* = \sup_{i \in \N} q_i \).

\begin{proposition}[Uniformly bounded rates]
\label{prop:bounded-rates}
If~\eqref{eq:uniform-separation} holds, then
\begin{equation}
\label{eq:rate-bound-qualitative}
q_* \le \frac{512}{3ac^4},
\end{equation}
and \( X \) is nonexplosive.
\end{proposition}

\begin{proof}
Uniformly bounded exit rates imply nonexplosion, as recalled in
Section~\ref{sec:process-construction}.
Since absorbing states have exit rate zero, \eqref{eq:rate-bound-qualitative} is
equivalent to \( \tau_i \ge 3ac^4/512 \) for every active state \( i \).
We fix such a state.
Each estimate below is first proved for a given state sequence starting at
\( i \) and then averaged over the embedded chain under \( \P_i \).

\resetsteps
\step[Choosing the initial segment.]
Choose
\[
w = \frac{ac}{8},
\qquad v = \frac{16\tau_i^2}{c^2}.
\]
Here \( w \) is a threshold for sums of holding means and \( v \) is a budget
for sums of their squares.
With this choice, \( 4w/a = c/2 \) and \( 2\tau_i/\sqrt{v} = c/2 \).
When we apply Proposition~\ref{prop:finite-segment-comparison} in
Step~\ref{step:segment-mean-lower}, each of the two terms will be at most
\( c/2 \).

Let \( x = (x_n)_{n \ge 0} \) be a state sequence with \( x_0 = i \).
As in Section~\ref{sec:fixed-sequence}, we write \( \eta_n = \tau_{x_n} \)
whenever \( x_n \) is active, so that \( \eta_0 = \tau_i \).
We call an index \( n \in \N_0 \) \emph{admissible} if \( x_0,\dotsc,x_n \) are
active and
\[
\sum_{m = 0}^{n - 1} \eta_m < w
\qquad \text{and}
\qquad \sum_{m = 0}^n \eta_m^2 \le v.
\]
We refer to these two inequalities as the \emph{threshold condition} and the
\emph{budget condition}.
The index \( 0 \) is admissible, since \( x_0 = i \) is active and
\( \eta_0^2 \le v \).
Moreover, every index preceding an admissible index is also admissible.
Hence the admissible indices are the integers \( n \) with
\( 0 \le n \le N_* \), where \( N_* \) is either a nonnegative integer or
\( +\infty \).
The visits with admissible indices form the initial segment we use below.
If \( N_* = +\infty \), the segment is the entire sequence and every state of
\( x \) is active.

Set \( u_n = \eta_n \) for \( n \le N_* \) and \( u_n = 0 \) for \( n > N_* \).
Define the sum \( W \) of the holding means over the segment and the tail sums
of squares \( V_n \) by
\[
W = \sum_{n = 0}^{+\infty} u_n,
\qquad V_n = \sum_{m = n}^{+\infty} u_m^2.
\]
Under \( \Pi \), the total duration of the segment has mean \( W \).
For \( n \le N_* \), \( V_n \) is the variance of the time remaining in the
segment at the start of visit \( n \).
We claim that
\begin{equation}
\label{eq:segment-bounds}
\sum_{0 \le n < N_*} \eta_n \le w,
\qquad V_0 \le v,
\qquad W \le w + \sqrt{v},
\end{equation}
where the first sum runs over all \( n \in \N_0 \) if \( N_* = +\infty \).
Indeed, if \( N_* \) is finite, admissibility of \( N_* \) gives the first two
bounds, and \( \eta_{N_*} \le \sqrt{V_0} \le \sqrt{v} \) gives the third.
If \( N_* = +\infty \), every partial sum of \( \sum_{n = 0}^{+\infty} \eta_n \)
is less than \( w \) and every partial sum of
\( \sum_{n = 0}^{+\infty} \eta_n^2 \) is at most \( v \), so \( W \le w \) and
\( V_0 \le v \).
The threshold condition does not restrict the last holding mean of a finite
segment, so \( W \) may exceed \( w \).

The quantities \( N_* \), \( u_n \), \( W \) and \( V_n \) depend only on the
state sequence \( x \).
On the event \( \set{ X_0 = i } \), which has \( \P_i \)-probability one, we
take \( x = (X_m)_{m \ge 0} \) and use the same symbols for the resulting
functions.
Since admissibility of \( n \) depends only on \( x_0,\dotsc,x_n \), we have
\( \set{ X_0 = i,\ n \le N_* } \in \cF_n \) for every \( n \in \N_0 \).
Thus on \( \set{ X_0 = i } \) the first inadmissible index \( N_* + 1 \) is a
possibly infinite stopping time with respect to \( (\cF_n)_{n \ge 0} \).
After extension by zero, \( u_n \) equals \( \tau_{X_n} \) on
\( \set{ X_0 = i,\ n \le N_* } \) and vanishes elsewhere, so it is
\( \cF_n \)-measurable.
Hence \( W = \sum_{n = 0}^{+\infty} u_n \) is \( \cF \)-measurable, and
by~\eqref{eq:segment-bounds} it is bounded and therefore integrable with respect
to \( \P_i \).

\step[A lower bound on \( \E_i W \).]\label{step:segment-mean-lower}%
We first show that \( d^x \le c \) for every state sequence \( x \) with
\( x_0 = i \) and \( W < w \).
Fix such a sequence.

If \( N_* = +\infty \), all states of \( x \) are active.
If \( N_* \) is finite and \( x_{N_*+1} \) is absorbing, then \( N_* \) is the
index of the last visit before absorption.
In either case the index \( N \) in Lemma~\ref{lem:terminal-coincidence} equals
\( N_* \), so the holding means in that lemma sum to \( W \).
Taking \( t = a \) gives
\[
d^x \le \frac{2W}{a} < \frac{2w}{a} = \frac{c}{4}.
\]

It remains to consider the case in which \( N_* \) is finite and \( x_{N_*+1} \)
is active.
The index \( N_*+1 \) satisfies the threshold condition, since
\( \sum_{n = 0}^{N_*} \eta_n = W < w \).
As \( x_0,\dotsc,x_{N_*+1} \) are active and \( N_*+1 \) is not admissible, the
budget condition fails for this index, that is, \( V_0 + \eta_{N_*+1}^2 > v \).
Proposition~\ref{prop:finite-segment-comparison} with \( t = a \) and
\( N = N_*+1 \) therefore gives
\[
d^x
\le \frac{4}{a} \sum_{n = 0}^{N_*} \eta_n
  + \frac{2\eta_0}{\sqrt{V_0 + \eta_{N_*+1}^2}}
\le \frac{4w}{a} + \frac{2\tau_i}{\sqrt{v}}
= \frac{c}{2} + \frac{c}{2}
= c.
\]

We now average over the embedded chain.
For \( (x,\theta) \in \Omega \) with \( x_0 = i \), we have
\( d_0(x,\theta) = d^x \), since \( i \) is active.
The bound just proved and \( d^x \le 2 \) therefore give
\[
d_0
\le c \cdot \ind_{\set{ W < w }} + 2 \cdot \ind_{\set{ W \ge w }}
\le c + 2 \cdot \ind_{\set{ W \ge w }}
\]
\( \P_i \)-almost surely.
Taking expectations in~\eqref{eq:conditional-delay-lower} with \( n = 0 \) and
in the preceding inequality, we obtain
\[
2c \le \E_i d_0 \le c + 2\P_i(W \ge w).
\]
Since \( \E_i W \ge w\P_i(W \ge w) \), it follows that
\begin{equation}
\label{eq:segment-mean-lower}
\P_i(W \ge w) \ge \frac{c}{2},
\qquad \E_i W \ge \frac{cw}{2} = \frac{ac^2}{16}.
\end{equation}

\step[An upper bound on \( \E_i W \).]
Using Proposition~\ref{prop:finite-segment-comparison}, we first bound \( d_n \)
at each visit \( n \) in the segment and then sum these bounds with the weights
\( u_n \).
Let \( \omega = (x,\theta) \in \Omega \) with \( x_0 = i \), and fix \( n \)
with \( 0 \le n \le N_* \).
Recall that \( d_n(\omega) = d^y \), where \( y = (x_{n + m})_{m \ge 0} \) and
\( y_0 = x_n \) is active.
The active states \( y_m \) of \( y \) have holding means \( \eta_{n + m} \).
If \( N_* \) is finite, the states \( y_0,\dotsc,y_{N_*-n} \) are active, so we
can apply Proposition~\ref{prop:finite-segment-comparison} to \( y \) with
\( t = a \) and \( N = N_* - n \).
Using the first bound in~\eqref{eq:segment-bounds} and the identity
\( \sum_{m = n}^{N_*} \eta_m^2 = V_n \), we obtain
\[
d_n(\omega)
\le \frac{4}{a} \sum_{m = n}^{N_*-1} \eta_m
  + \frac{2\eta_n}{\sqrt{\sum_{m = n}^{N_*} \eta_m^2}}
\le \frac{4w}{a} + \frac{2\eta_n}{\sqrt{V_n}}.
\]
If \( N_* = +\infty \), every state of \( y \) is active.
For every integer \( N \ge n \), we apply the proposition to the first
\( N - n + 1 \) visits of \( y \).
As \( \sum_{m = n}^{N - 1} \eta_m \le w \) and \( \sum_{m = n}^N \eta_m^2 \)
increases to \( V_n \ge \eta_n^2 > 0 \) as \( N \to +\infty \), the same bound
follows in the limit.
The term \( 2\eta_n/\sqrt{V_n} \) is small when the standard deviation of the
remaining duration of the segment, including visit \( n \), is large compared
with the mean of the deleted holding time.
Since \( 4w/a = c/2 \), it remains to bound the weighted sum of the ratios
\( \eta_n/\sqrt{V_n} \).

For each admissible index \( n \), the identity \( u_n^2 = V_n - V_{n + 1} \)
gives the telescoping estimate
\[
\frac{u_n \eta_n}{\sqrt{V_n}}
= \frac{u_n^2}{\sqrt{V_n}}
= \frac{V_n - V_{n + 1}}{\sqrt{V_n}}
= \lrp[\big]{ \sqrt{V_n} - \sqrt{V_{n + 1}} }
  \frac{\sqrt{V_n} + \sqrt{V_{n + 1}}}{\sqrt{V_n}}
\le 2\lrp[\big]{ \sqrt{V_n} - \sqrt{V_{n + 1}} },
\]
since \( V_{n + 1} \le V_n \).
For every integer \( m \) with \( 0 \le m \le N_* \), summing over
\( n = 0,\ldots,m \) gives
\[
\sum_{n = 0}^m \frac{u_n^2}{\sqrt{V_n}}
\le 2\lrp[\big]{ \sqrt{V_0} - \sqrt{V_{m + 1}} }
\le 2\sqrt{V_0}.
\]
The terms are nonnegative, so
\[
\sum_{0 \le n \le N_*} \frac{u_n^2}{\sqrt{V_n}} \le 2 \sqrt{V_0} \le 2 \sqrt{v}.
\]
Since \( u_n = \eta_n \) for \( n \le N_* \) and \( u_n = 0 \) otherwise, the
bound for \( d_n(\omega) \) and the last estimate yield
\[
\sum_{n = 0}^{+\infty} u_n d_n(\omega)
\le \frac{4w}{a}W + 2 \sum_{0 \le n \le N_*} \frac{u_n^2}{\sqrt{V_n}}
\le \frac{c}{2}W + 4\sqrt{v}.
\]

We now average over the embedded chain.
The upper bound just proved holds at every point of \( \set{ X_0 = i } \).
To bound the expectation of the weighted sum from below, recall that \( u_n \)
is nonnegative and \( \cF_n \)-measurable, and that \( X_n \) is active whenever
\( u_n > 0 \).
Therefore, the tower property and~\eqref{eq:conditional-delay-lower} give
\[
\E_i[u_n d_n] = \E_i\lrb[\big]{ u_n\E_i[d_n \mid \cF_n] } \ge 2c\,\E_i u_n,
\qquad n \in \N_0.
\]
Summing these inequalities over \( n \in \N_0 \), applying Tonelli's theorem and
taking expectations in the upper bound, we obtain
\[
2c\,\E_i W
\le \E_i \sum_{n = 0}^{+\infty} u_n d_n
\le \frac{c}{2} \E_i W + 4\sqrt{v}.
\]
Since \( \E_i W \) is finite by~\eqref{eq:segment-bounds}, rearranging gives
\begin{equation}
\label{eq:segment-mean-upper}
\E_i W \le \frac{8\sqrt{v}}{3c} = \frac{32\tau_i}{3c^2}.
\end{equation}

\step[Conclusion.]
Combining~\eqref{eq:segment-mean-lower} and~\eqref{eq:segment-mean-upper}, we
obtain
\[
\frac{ac^2}{16} \le \E_i W \le \frac{32\tau_i}{3c^2},
\]
and hence \( \tau_i \ge 3ac^4/512 \), as required.
\end{proof}

\subsection{Kendall's conjecture}
\label{sec:kendall}

The rate bound~\eqref{eq:rate-bound-qualitative} already yields a bounded
generator for every Markov semigroup satisfying~\eqref{eq:lower-bound}.

\begin{corollary}[Kendall's conjecture]
\label{cor:kendall-conjecture}
Let \( T \) be a Markov semigroup on \( \ell^1 \) with generator \( A \).
If~\eqref{eq:lower-bound} holds, then \( A \) is bounded.
In particular, if \( T \) extends to a strongly continuous group of bounded
operators, then \( A \) is bounded.
\end{corollary}

\begin{proof}
By Proposition~\ref{prop:reduction}, the minimal process of the intensity matrix
of \( T \) satisfies~\eqref{eq:uniform-separation} with the same \( a \) and
\( c \).
The rate bound~\eqref{eq:rate-bound-qualitative} then gives \( q_* < +\infty \),
so Proposition~\ref{prop:reduction} yields a bounded generator with
\[
a\norm{ A } = 2aq_* \le \frac{1024}{3c^4}.
\]
As shown in Section~\ref{sec:bounded-generators}, the group hypothesis
implies~\eqref{eq:lower-bound}.
\end{proof}

In Section~\ref{sec:uniformisation} Poisson uniformisation sharpens the bound to
\( a\norm{ A } \le 2h^{-1}(c) \le 1/(\e c^2) \).

\section{Uniformisation and sharp constants}
\label{sec:uniformisation}

The rate bound of Proposition~\ref{prop:bounded-rates} allows us to apply
Poisson uniformisation and complete the proofs of
Theorems~\ref{thm:minimal-processes} and~\ref{thm:main}.
For a contraction \( R \), we first estimate \( \norm{ (R - I)\e^{t(R - I)} } \)
by writing \( \e^{t(R - I)} \) as a Poisson mixture of powers of \( R \).
We then represent the distributions of the process by a semigroup with a bounded
generator, sharpen the rate bound and show that it is attained.
The reduction in Section~\ref{sec:reduction} gives
\( a\norm{ A } \le 2h^{-1}(c) \) for Markov semigroups
satisfying~\eqref{eq:lower-bound}.
As before, \( X \) is the minimal process of the conservative \( Q \)-matrix
\( (q_{ij})_{i,j \in \N} \) fixed in Section~\ref{sec:jump-process}.

\subsection{The Poisson bound}
\label{sec:poisson-bound}

We begin with properties of the function \( h \) appearing in
Theorems~\ref{thm:main} and~\ref{thm:minimal-processes}.
By definition, \( h(0) = 1 \) and
\[
h(s) = \max_{n \in \N_0} p_n(s),
\qquad p_n(s) = \e^{-s} \frac{s^n}{n!},
\qquad s > 0,
\]
where \( p_n(s) \) is the \( n \)th weight of the Poisson distribution with mean
\( s \).
At \( s = 0 \), we set \( p_0(0) = 1 \) and \( p_n(0) = 0 \) for \( n \ge 1 \).
We also put \( p_{-1}(s) = 0 \).

\begin{lemma}[Poisson mode function]
\label{lem:poisson-mode}
The following properties hold:
\begin{enumerate}
  \item\label{it:h-unimodal} For \( s > 0 \), the sequence
\( (p_n(s))_{n \ge 0} \) is nondecreasing up to \( n = \floor{ s } \) and
strictly decreasing thereafter, so that \( h(s) = p_{\floor{ s }}(s) \).
  \item\label{it:h-variation}
\( \sum_{n = 0}^{+\infty} \abs{ p_n(s) - p_{n - 1}(s) } = 2h(s) \) for
\( s > 0 \).
  \item\label{it:h-monotone} \( h \) is a continuous, strictly decreasing
bijection from \( [0,+\infty) \) onto \( (0,1] \).
  \item\label{it:h-log} \( h^{-1}(c) = \log(1/c) \) for \( c \in [1/\e,1] \).
  \item\label{it:h-square} \( h^{-1}(c) \le 1/(2\e c^2) \) for
\( c \in (0,1] \).
\end{enumerate}
\end{lemma}

\begin{proof}
Fix \( s > 0 \).
Part~\ref{it:h-unimodal} follows from \( p_n(s)/p_{n - 1}(s) = s/n \) for
\( n \ge 1 \).
Since \( p_{-1}(s) = 0 \) and \( p_n(s) \to 0 \) as \( n \to +\infty \), we
obtain
\[
\sum_{n = 0}^{+\infty} \abs{ p_n(s) - p_{n - 1}(s) }
= \sum_{n = 0}^{\floor{ s }} (p_n(s) - p_{n - 1}(s))
  + \sum_{n = \floor{ s } + 1}^{+\infty} (p_{n - 1}(s) - p_n(s))
= 2p_{\floor{ s }}(s)
= 2h(s),
\]
which is~\ref{it:h-variation}.

We now prove that \( s h(s)^2 \le 1/(2\e) \) for every \( s \ge 0 \).
By~\ref{it:h-unimodal} and \( p_n(n + 1) = p_{n + 1}(n + 1) \), we have
\( h(s) = p_n(s) \) throughout \( [n,n + 1] \) for each \( n \in \N_0 \).
Hence \( s h(s)^2 = \e^{-2s} s^{2n + 1}/(n!)^2 \) on this interval.
Differentiation shows that the maximum \( m_n \) of \( s \mapsto s h(s)^2 \) on
\( [n,n + 1] \) is attained at \( s = n + 1/2 \) and
\[
m_n = \frac{(n + \frac{1}{2})^{2n + 1} \e^{-(2n + 1)}}{(n!)^2}.
\]
This formula gives
\[
\frac{1}{2} \log \frac{m_{n + 1}}{m_n}
= \lrp[\Big]{ n + \frac{3}{2} } \log \lrp[\Big]{ n + \frac{3}{2} }
  - \lrp[\Big]{ n + \frac{1}{2} } \log \lrp[\Big]{ n + \frac{1}{2} } - 1
  - \log(n + 1).
\]
Since \( x\log x - x \) is an antiderivative of \( \log x \), this equals
\[
\int_{n + 1/2}^{n + 3/2} \log x\dd x - \log(n + 1) < 0,
\]
where the inequality follows from the strict concavity of the logarithm.
Thus \( m_n \le m_0 = 1/(2\e) \), so \( s h(s)^2 \le 1/(2\e) \) for every
\( s \ge 0 \).
In particular, \( h(s) \to 0 \) as \( s \to +\infty \).
Since \( h \) agrees with the continuous function \( p_n \) on each closed
interval \( [n,n + 1] \), it is continuous.
On each \( (n,n + 1) \) we have \( h'(s) = (n/s - 1)p_n(s) < 0 \), so \( h \) is
strictly decreasing.
Together with \( h(0) = 1 \) and the limit at infinity, this
proves~\ref{it:h-monotone}.
Part~\ref{it:h-log} follows from \( h(s) = \e^{-s} \) for \( s \in [0,1] \).
For \( c \in (0,1] \), substituting \( s = h^{-1}(c) \) into
\( s h(s)^2 \le 1/(2\e) \) gives \( h^{-1}(c)\,c^2 \le 1/(2\e) \), which
is~\ref{it:h-square}.
\end{proof}

Following Dungey's argument for power-bounded
operators~\cite[Theorem~4.2]{dungey:time-regularity:2008}, we bound the norm of
\( (R - I)\e^{t(R - I)} \) for a contraction \( R \) on \( \ell^1 \) by the sum
of the absolute differences between consecutive Poisson weights.
For Theorems~\ref{thm:main} and~\ref{thm:minimal-processes} we need the exact
value of this sum, which by Lemma~\ref{lem:poisson-mode}\ref{it:h-variation} is
\( 2h(t) \) for every \( t > 0 \).

\begin{lemma}[Poisson bound]
\label{lem:poisson-mixture}
Let \( R \) be a contraction on \( \ell^1 \).
Then, for every \( t \ge 0 \),
\[
\e^{t(R - I)} = \sum_{n = 0}^{+\infty} p_n(t)R^n,
\]
with convergence in operator norm, and
\[
\norm{ (R - I)\e^{t(R - I)} } \le 2h(t).
\]
\end{lemma}

\begin{proof}
Expanding \( \e^{tR} \) in the identity \( \e^{t(R - I)} = \e^{-t}\e^{tR} \)
gives the first assertion.
For \( t = 0 \), the bound follows from
\( \norm{ R - I } \le \norm{ R } + 1 \le 2 = 2h(0) \).
For \( t > 0 \), we have
\[
(R - I)\e^{t(R - I)}
= \sum_{n = 0}^{+\infty} p_n(t)R^{n + 1} - \sum_{n = 0}^{+\infty} p_n(t)R^n
= \sum_{n = 0}^{+\infty} (p_{n - 1}(t) - p_n(t))R^n.
\]
Hence, by Lemma~\ref{lem:poisson-mode}\ref{it:h-variation},
\[
\norm{ (R - I)\e^{t(R - I)} }
\le \sum_{n = 0}^{+\infty} \abs{ p_n(t) - p_{n - 1}(t) }
= 2h(t),
\qquad t > 0,
\]
which proves the claim.
\end{proof}

\subsection{The converse implication and the sharp bound}
\label{sec:sharp-bound}

Corollary~\ref{cor:nonexplosive-identification} and
Lemma~\ref{lem:poisson-mixture} allow us to construct and identify the
transition semigroup whenever the exit rates are uniformly bounded.

Suppose that \( q_* < +\infty \).
Since each row \( (q_{ij})_{j \in \N} \) has norm \( 2q_i \le 2q_* \), there is
a unique bounded operator \( A \) on \( \ell^1 \) with
\( Ae_i = (q_{ij})_{j \in \N} \) for every \( i \in \N \), and
\( \norm{ A } = 2q_* \).
If \( q_* > 0 \), then
\[
R = I + A/q_*
\]
is a Markov operator, because each \( Re_i \) has nonnegative coordinates
\( 1 - q_i/q_* \) at \( i \) and \( q_{ij}/q_* \) at \( j \ne i \), which sum to
one.
Writing \( A \) as \( q_*(R - I) \) is known as the uniformisation of \( X \) at
rate \( q_* \).
Lemma~\ref{lem:poisson-mixture} then expresses \( \e^{tA} \) as a Poisson
mixture of the powers of \( R \).
The method goes back to Jensen~\cite[pp.~88--89]{jensen:markoff:1953}, who
applied it to Markov processes with finitely many states.
For the uniformisation of irreducible chains on countable state spaces with
uniformly bounded rates, see~\cite[Result~3.1]{vandijk:uniformization:2018}.

\begin{corollary}[Uniformly bounded rates and the transition semigroup]
\label{cor:bounded-rate-representation}
Assume that \( q_* < +\infty \), and let \( A \) be the bounded operator on
\( \ell^1 \) with \( Ae_i = (q_{ij})_{j \in \N} \) for every \( i \in \N \).
Then \( (\e^{tA})_{t \ge 0} \) is a Markov semigroup, and it is the transition
semigroup of \( X \), that is,
\[
\cL_{\nu}(X(t)) = \e^{tA} \nu
\]
for every probability vector \( \nu \) on \( \N \) and every \( t \ge 0 \).
\end{corollary}

\begin{proof}
Uniformly bounded exit rates imply that \( X \) is nonexplosive, as recalled in
Section~\ref{sec:process-construction}.
If \( q_* = 0 \), then \( A = 0 \) and every state is absorbing, so both
assertions are immediate.

Suppose that \( q_* > 0 \), and let \( R = I + A/q_* \) be the Markov operator
introduced above.
For each \( t \ge 0 \), the operator \( \e^{tA} = \e^{tq_*(R - I)} \) is a
countable convex combination of the Markov operators \( R^n \) by
Lemma~\ref{lem:poisson-mixture}.
Thus \( (\e^{tA})_{t \ge 0} \), which is continuous in the operator norm, is a
Markov semigroup with generator \( A \).
Since \( X \) is nonexplosive, Corollary~\ref{cor:nonexplosive-identification}
shows that it is the transition semigroup of \( X \).
\end{proof}

We now turn to Theorem~\ref{thm:minimal-processes}, leaving the proof of
sharpness to Section~\ref{sec:sharpness}.

\begin{proof}[Proof of Theorem~\textnormal{\ref{thm:minimal-processes}},
equivalence and bounds]%
If~\eqref{eq:uniform-separation} holds, then
Proposition~\ref{prop:bounded-rates} shows that \( q_* < +\infty \) and that
\( X \) is nonexplosive.

To prove the converse implication, suppose that \( q_* < +\infty \), and let
\( A \) be the bounded operator introduced at the beginning of this subsection,
so that \( \norm{ A } = 2q_* \).
By Corollary~\ref{cor:bounded-rate-representation}, \( (\e^{tA})_{t \ge 0} \) is
the transition semigroup of \( X \).
Let \( a > 0 \).
Since \( \norm{ \e^{-aA} } \le \e^{2aq_*} \) and \( \norm{ e_i - \mu_i } = 2 \)
for every active state \( i \), we obtain
\[
\norm{ \cL_i(X(a)) - \cL_{\mu_i}(X(a)) }
= \norm{ \e^{aA}(e_i - \mu_i) }
\ge 2\e^{-2aq_*}.
\]
Thus~\eqref{eq:uniform-separation} holds with \( c = \e^{-2aq_*} \).

It remains to prove that~\eqref{eq:uniform-separation} implies
\( aq_* \le h^{-1}(c) \le 1/(2\e c^2) \).
Assume~\eqref{eq:uniform-separation}, so that \( q_* < +\infty \) and
\( (\e^{tA})_{t \ge 0} \) is again the transition semigroup of \( X \).
Lemma~\ref{lem:poisson-mode}\ref{it:h-square} gives the second inequality.
To prove the first, we may assume that \( q_* > 0 \).
For an active state \( i \), we have \( Ae_i = q_i(\mu_i - e_i) \),
so~\eqref{eq:uniform-separation} gives
\[
\norm{ A\e^{aA}e_i }
= \norm{ \e^{aA}Ae_i }
= q_i\norm{ \cL_{\mu_i}(X(a)) - \cL_i(X(a)) }
\ge 2cq_i,
\]
and this inequality holds trivially at an absorbing state, where \( q_i = 0 \).
Taking the supremum over \( i \in \N \) and applying
Lemma~\ref{lem:poisson-mixture} to the Markov operator \( R = I + A/q_* \), with
\( t = aq_* \), we obtain
\[
2cq_*
\le \norm{ A\e^{aA} }
= q_*\norm{ (R - I)\e^{aq_*(R - I)} }
\le 2q_*h(aq_*).
\]
Hence \( c \le h(aq_*) \), and since \( h \) is decreasing by
Lemma~\ref{lem:poisson-mode}\ref{it:h-monotone}, \( aq_* \le h^{-1}(c) \).
\end{proof}

\subsection{Sharpness in Theorem~\ref{thm:minimal-processes}}
\label{sec:sharpness}

To complete the proof of Theorem~\ref{thm:minimal-processes}, it remains to show
that the bound \( aq_* \le h^{-1}(c) \) is attained for every \( a > 0 \) and
\( c \in (0,1] \).
For \( c = 1 \), we have \( h^{-1}(1) = 0 \), and if every state is absorbing,
then \( q_* = 0 \) and~\eqref{eq:uniform-separation} holds vacuously.
For \( c \in (0,1) \), the bound is attained by the pure birth process of the
following example.

\begin{example}
\label{ex:pure-birth}
Let \( a > 0 \) and \( c \in (0,1) \), and put \( q = h^{-1}(c)/a > 0 \).
Consider the conservative \( Q \)-matrix with \( q_{i,i + 1} = q = -q_{ii} \)
for every \( i \in \N \) and all other entries equal to zero.
Its minimal process \( X \) is the pure birth process, which jumps from each
state \( i \) to \( i + 1 \) at rate \( q \), so that \( q_i = q_* = q \) and
\( \mu_i = e_{i + 1} \).
By Corollary~\ref{cor:bounded-rate-representation}, the transition semigroup of
\( X \) is \( (\e^{tA})_{t \ge 0} \), where \( A = q(R - I) \) and \( R \) is
the shift defined by \( Re_i = e_{i + 1} \).
For every \( i \in \N \), Lemma~\ref{lem:poisson-mixture} and
Lemma~\ref{lem:poisson-mode}\ref{it:h-variation} give
\[
\norm{ \e^{aA}(e_i - \mu_i) }
= \norm[\Big]{
    \sum_{n = 0}^{+\infty} \lrp[\big]{ p_n(aq) - p_{n - 1}(aq) }e_{i + n}
  }
= \sum_{n = 0}^{+\infty} \abs{ p_n(aq) - p_{n - 1}(aq) }
= 2h(aq).
\]
Since \( h(aq) = c \), we obtain equality in~\eqref{eq:uniform-separation} at
every state.
The bound in Theorem~\ref{thm:minimal-processes} is attained because
\( aq_* = aq = h^{-1}(c) \).

Write \( T(t) = \e^{tA} \) for \( t \in \R \).
We now compute the norm of \( T(-a) \) on \( \ell^1 \) and on \( \ell^1_0 \).
Since \( R^n e_i = e_{i + n} \) for \( n \in \N_0 \), we have
\[
T(-a)e_i = \e^{aq}\sum_{n = 0}^{+\infty}\frac{(-aq)^n}{n!}e_{i + n},
\qquad i \in \N.
\]
Thus \( \norm{ T(-a)e_i } = \e^{2aq} \) for every \( i \in \N \), so
\( \log\norm{ T(-a) } = 2aq = a\norm{ A } \).
The vectors \( T(-a)e_1 \) and \( T(-a)e_2 \) have opposite signs on their
common support, so \( \norm{ T(-a)(e_1 - e_2) } = 2\e^{2aq} \).
It follows that \( T(-a) \) has norm \( \e^{2aq} \) on \( \ell^1_0 \) as well.
Since \( T(a) \) and its inverse both preserve total mass, their restrictions to
\( \ell^1_0 \) are inverses of each other.
Hence the best constant in~\eqref{eq:lower-bound} is \( \e^{-2aq} \).
\end{example}

\subsection{Proof of Theorem~\ref{thm:main}}
\label{sec:markov-proof}

By Proposition~\ref{prop:reduction} and Theorem~\ref{thm:minimal-processes},
condition~\eqref{eq:lower-bound} implies that \( A \) is bounded with
\( a\norm{ A } \le 2h^{-1}(c) \).
To complete the proof of Theorem~\ref{thm:main}, we establish the converse
implication, derive the two-sided estimate and use it to obtain the bound
\( a\norm{ A } \le 2(1/c - 1) \).
The upper bound \( a\norm{ A } \le \norm{ T(-a) } - 1 \) follows from the
inequality
\[
\norm{ Q } \le \norm{ \e^{-Q} } - 1
\]
valid for every bounded \( Q \)-matrix.
This is a special case of Corollary~\ref{cor:matrix-bound} in the next
subsection.
We conclude with an example that, for prescribed \( a > 0 \) and
\( c \in (0,1] \), attains the bound \( 2/c - 1 \) on \( \norm{ T(-a) } \) and,
when \( c \ge 1/\e \), also the bound \( 2h^{-1}(c) \) on \( a\norm{ A } \).

\begin{proof}
If \( A \) is bounded, then \( T(a) = \e^{aA} \) and
\( \norm{ \e^{-aA} } \le \e^{a\norm{ A }} \), so
\[
\norm{ T(a)x } \ge \e^{-a\norm{ A }} \norm{ x },
\qquad x \in \ell^1.
\]
Thus~\eqref{eq:lower-bound} holds for every \( a > 0 \) with
\( c = \e^{-a\norm{ A }} \).

Conversely, assume~\eqref{eq:lower-bound}, and let \( X \) be the minimal
process of the intensity matrix of \( T \).
By Proposition~\ref{prop:reduction}, \( X \)
satisfies~\eqref{eq:uniform-separation} with the same \( a \) and \( c \).
Theorem~\ref{thm:minimal-processes} then gives \( q_* < +\infty \) and
\( aq_* \le h^{-1}(c) \).
Another application of Proposition~\ref{prop:reduction} shows that \( A \) is
bounded and \( \norm{ A } = 2q_* \), so
\[
a\norm{ A } = 2aq_* \le 2h^{-1}(c).
\]

Since \( A \) is bounded, \( T \) extends to the strongly continuous group
\( (\e^{tA})_{t \in \R} \).
By Lemma~\ref{lem:atom-domains}, \( A \) is a conservative \( Q \)-matrix.
For every \( u > 0 \), the estimate \( \norm{ T(-u) } \le \e^{u\norm{ A }} \)
and Corollary~\ref{cor:matrix-bound} applied to \( Q = uA \) give
\[
\log\norm{ T(-u) } \le u\norm{ A } \le \norm{ T(-u) } - 1.
\]

We now estimate \( \norm{ T(-a) } \) in terms of \( c \)
in~\eqref{eq:lower-bound}.
Let \( x \) have finite support, put \( m = \sum_{k \in \N} x(k) \) and choose
\( j \) outside the support of \( x \).
Since \( x - me_j \) has mass zero,
\[
c(\norm{ x } + \abs{ m })
\le \norm{ T(a)(x - me_j) }
\le \norm{ T(a)x } + \abs{ m }.
\]
Mass preservation gives \( \abs{ m } \le \norm{ T(a)x } \), whence
\( c\norm{ x } \le (2 - c)\norm{ T(a)x } \).
By density this holds for every \( x \in \ell^1 \), so
\( \norm{ T(-a) } \le 2/c - 1 \).
Taking \( u = a \) in the two-sided estimate, we obtain
\( a\norm{ A } \le 2(1/c - 1) \).
Together with the Poisson bound, this gives the stated minimum.
If \( c \ge 1/\e \), then by Lemma~\ref{lem:poisson-mode}\ref{it:h-log} we have
\( h^{-1}(c) = \log(1/c) \le 1/c - 1 \).

For sharpness, fix \( a > 0 \) and \( c \in (0,1] \), and put
\( q = \log(1/c)/a \).
Consider the chain in which state \( 1 \) is absorbing and the rate of a jump
from \( i \) to \( 1 \) is \( q \) for each \( i \ge 2 \), with all other jump
rates zero.
Let \( P \) be the Markov operator given by
\( Px = \lrp[\big]{ \sum_{j \in \N} x(j) }e_1 \).
Since \( P^2 = P \), the operator \( A = q(P - I) \) generates the semigroup
\[
T(t) = \e^{tA} = \e^{-qt}I + (1 - \e^{-qt})P,
\qquad t \ge 0.
\]
Each \( T(t) \) is Markov, being a convex combination of \( I \) and \( P \).
The identities \( Ae_1 = 0 \) and \( Ae_i = q(e_1 - e_i) \) for \( i \ge 2 \)
give \( \norm{ A } = 2q \).
For \( x \in \ell^1_0 \), we have \( Px = 0 \), so \( T(a)x = cx \) and equality
holds in~\eqref{eq:lower-bound}.
From \( T(-a) = c^{-1}I + (1 - c^{-1})P \) we obtain
\( \norm{ T(-a)e_2 } = 2/c - 1 \).
Thus the bound on \( M \) is attained for every \( c \in (0,1] \).
If \( c \ge 1/\e \), Lemma~\ref{lem:poisson-mode}\ref{it:h-log} gives
\( a\norm{ A } = 2aq = 2\log(1/c) = 2h^{-1}(c) \).
For \( c = 1 \) this gives the identity semigroup.
\end{proof}

Sharpness in Theorem~\ref{thm:minimal-processes} does not by itself establish
sharpness in Theorem~\ref{thm:main}.
For the pure birth process of Example~\ref{ex:pure-birth} with rate \( q > 0 \),
the best constants in~\eqref{eq:lower-bound} and~\eqref{eq:uniform-separation}
at a fixed time \( a > 0 \) are \( \e^{-2aq} \) and \( h(aq) \), respectively,
and \( \e^{-2aq} < \e^{-aq} \le h(aq) \).

\subsection{An explicit bound for Kingman's problem}

Kingman~\cite[Section~3]{kingman:spectra:2006} considered the following
question.
Given \( M > 1 \), how large can \( \norm{ Q } \) be among bounded
\( Q \)-matrices satisfying \( \norm{ \e^{-Q} } \le M \) on finite or countably
infinite state spaces?
Gl\"uck~\cite[Theorem~1.3]{gluck:decoupled:2021} showed that \( \norm{ Q } \) is
bounded in terms of \( M \) alone, but his proof gives no explicit estimate.
By changing the Poisson weights in the expansion of \( \e^Q \), we obtain the
linear bound \( \norm{ Q } \le M - 1 \).

\begin{proposition}
\label{prop:kingman-bound}
Let \( Q \) be a bounded operator on a nontrivial real or complex Banach space
and put \( t = \norm{ Q }/2 \).
If
\[
\norm{ tI + Q } \le t,
\]
then
\[
\norm{ Q } \le \norm{ \e^{-Q} } - 1.
\]
\end{proposition}

\begin{proof}
If \( t = 0 \), then \( Q = 0 \) and \( \norm{ \e^{-Q} } = 1 \).
For \( t > 0 \), put \( R = I + Q/t \), so that the hypothesis
\( \norm{ tI + Q } \le t \) is equivalent to \( \norm{ R } \le 1 \).
We also have \( \norm{ I - R } = \norm{ Q }/t = 2 \).
To obtain a lower bound for \( \norm{ \e^{-Q} } \), we seek an operator \( L \)
of large norm such that \( \e^Q L \) is a contraction, since then
\( \norm{ L } \le \norm{ \e^{-Q} }\norm{ \e^Q L } \le \norm{ \e^{-Q} } \).
We take
\[
L = I + \frac{Q^2 - Q}{t + 1}.
\]
Substituting \( Q = t(R - I) \), we obtain
\[
L = (t + 1)I - (t + s)R + sR^2,
\]
where \( s = t^2/(t + 1) \).

We first show that \( \norm{ \alpha I - \beta R } = \alpha + \beta \) for all
\( \alpha,\beta \ge 0 \).
Since \( \norm{ R } \le 1 \), the triangle inequality gives
\( \norm{ \alpha I - \beta R } \le \alpha + \beta \).
For the reverse inequality, suppose first that \( \alpha \ge \beta \).
Then
\[
\norm{ \alpha I - \beta R }
= \norm{ \alpha(I - R) + (\alpha - \beta)R }
\ge 2\alpha - (\alpha - \beta)
= \alpha + \beta.
\]
If \( \beta \ge \alpha \), writing
\( \alpha I - \beta R = \beta(I - R) - (\beta - \alpha)I \) gives
\( \norm{ \alpha I - \beta R } \ge 2\beta - (\beta - \alpha)
= \alpha + \beta \).
Consequently,
\[
\norm{ L }
\ge \norm{ (t + 1)I - (t + s)R } - s\norm{ R^2 }
\ge (t + 1) + (t + s) - s
= 1 + \norm{ Q }.
\]

It remains to show that \( \e^Q L \) is a contraction.
Since \( Q = t(R - I) \), we expand \( \e^Q \) in powers of \( R \).
Recall that \( p_n(t) = \e^{-t}t^n/n! \) for \( n \ge 0 \).
With the convention that \( p_n(t) = 0 \) for \( n < 0 \), we~have
\[
t p_{n - 1}(t) = n p_n(t),
\qquad t^2 p_{n - 2}(t) = n(n - 1)p_n(t),
\qquad n \ge 0.
\]
Absolute convergence in operator norm allows us to multiply the series for
\( \e^Q \) by \( L \) and group terms by powers of \( R \).
Using the identities above and \( t + s = t(2t + 1)/(t + 1) \), we obtain
\[
\e^Q L
= \sum_{n = 0}^{+\infty} p_n(t)
  \frac{(t + 1)^2 - (2t + 1)n + n(n - 1)}{t + 1} R^n
= \sum_{n = 0}^{+\infty} p_n(t) \frac{(n - t - 1)^2}{t + 1} R^n.
\]
The coefficients are nonnegative and sum to one, since a Poisson random variable
\( V \) of mean \( t \) satisfies
\[
\E (V - t - 1)^2 = \operatorname{Var}(V) + 1 = t + 1.
\]
Thus \( \e^Q L \) is a countable convex combination of contractions and is
therefore a contraction, as required.
\end{proof}

Since left multiplication gives an isometric unital representation, the same
estimate holds in any real or complex Banach algebra with an identity of norm
one.

\begin{corollary}
\label{cor:matrix-bound}
Let \( J \) be a nonempty finite or countably infinite set and let
\( Q = (q_{ij})_{i,j \in J} \) be a bounded real matrix on \( \ell^1(J) \) such
that
\[
\sum_{j \ne i}\abs{ q_{ij} } \le -q_{ii},
\qquad i \in J.
\]
Then
\[
\norm{ Q } \le \norm{ \e^{-Q} } - 1.
\]
\end{corollary}

\begin{proof}
Put \( t = \norm{ Q }/2 \), \( q_i = -q_{ii} \) and
\( r_i = \sum_{j \ne i}\abs{ q_{ij} } \).
Since \( r_i \le q_i \) and \( q_i + r_i \le 2t \), we have
\[
\norm{ e_i(tI + Q) }
= \abs{ t - q_i } + r_i
= \max\set{ t - q_i + r_i, q_i + r_i - t }
\le t,
\qquad i \in J.
\]
Thus \( \norm{ tI + Q } \le t \), and the assertion follows from
Proposition~\ref{prop:kingman-bound}.
\end{proof}

For matrices on \( N \) states,
Kingman~\cite[Theorem~3, (3.9) and (3.11)]{kingman:spectra:2006}
obtained the bound \( K_N(M) \le 2\sqrt{N}\log M \).
Combining this estimate with Corollary~\ref{cor:matrix-bound} gives
\[
K_N(M) \le \min\set{ M - 1, 2\sqrt{N}\log M },
\qquad M > 1.
\]
The choice \( Q = -(\log M)I \) yields \( K_N(M) \ge \log M \), so the linear
bound is sharp to first order as \( M \to 1^+ \), uniformly in \( N \).
Corollary~\ref{cor:finite-log-failure} shows that even at \( a = 1 \) no
absolute constant \( C > 0 \) makes~\eqref{eq:logarithmic-bound} valid for all
finite irreducible chains.

\section{Extensions beyond Markov semigroups}
\label{sec:extensions}

We extend the criterion in Theorem~\ref{thm:main} to contraction semigroups on
real \( \ell^1 \) and to positive semigroups on real or complex \( \ell^1 \).
For real contraction semigroups we also obtain the same two-sided estimate in
terms of the inverse norm.
Recall that a contraction semigroup is a strongly continuous semigroup whose
operators have norm at most one.

\begin{theorem}[Contraction semigroups]
\label{thm:real-contractions}
Let \( S \) be a contraction semigroup on real\/ \( \ell^1 \) with generator
\( B \).
Then \( B \) is bounded if and only if \( S(a) \) is bounded below on
\( \ell^1_0 \) for some \( a > 0 \).
In this case \( S \) extends to a strongly continuous group, and for every
\( a > 0 \) we have
\[
\log M \le a\norm{ B } \le M - 1,
\]
with \( M = \norm{ S(-a) } \).

If \( a > 0 \) and \( c \in (0,1] \) are such that
\begin{equation}
\label{eq:real-lower}
\norm{ S(a)x } \ge c\norm{ x },
\qquad x \in \ell^1,
\end{equation}
then
\[
a\norm{ B } \le 1/c - 1.
\]
\end{theorem}

A lower bound on \( \ell^1_0 \) suffices for the equivalence in
Theorem~\ref{thm:real-contractions}, whereas to obtain
\( a\norm{ B } \le 1/c - 1 \) we assume~\eqref{eq:real-lower} on all of
\( \ell^1 \).
Real scalars are essential here.
On complex \( \ell^1 \), the diagonal operators
\( \operatorname{diag}(\e^{\mathrm{i}nt})_{n \in \N} \) form a strongly
continuous group of isometries with an unbounded generator.

\begin{theorem}[Positive semigroups]
\label{thm:positive}
Let \( S \) be a positive semigroup on \( \ell^1 \).
Then the generator of \( S \) is bounded if and only if \( S(a) \) is bounded
below on \( \ell^1_0 \) for some \( a > 0 \).
\end{theorem}

The conclusion of Theorem~\ref{thm:positive} is only qualitative.
Positive semigroups can grow arbitrarily fast while satisfying the same lower
bound at time \( a \), so an estimate of the generator norm requires more
information than \( a \) and the lower-bound constant \( c \).

\subsection{The generator on the standard basis}
\label{sec:real-contractions}

To apply Theorem~\ref{thm:minimal-processes}, we construct a minimal process on
signed states whose jump rates are determined by the action of the generator on
the basis vectors \( e_i \).

\begin{lemma}[The generator on basis vectors]
\label{lem:real-atom-domains}
Let \( S \) be a contraction semigroup on real\/ \( \ell^1 \) with generator
\( B \), and suppose that~\eqref{eq:real-lower} holds for some \( a > 0 \) and
\( c \in (0,1] \).
Then \( e_i \in D(B) \) for every \( i \in \N \).
Writing \( b_{ij} = (Be_i)(j) \) for \( i,j \in \N \), put
\[
q_i = -b_{ii},
\qquad r_i = \sum_{j \ne i} \abs{ b_{ij} }.
\]
Then \( 0 \le r_i \le q_i \).
If \( q_i > 0 \), the vector \( \rho_i = q_i^{-1} \sum_{j \ne i} b_{ij}e_j \)
has norm \( r_i/q_i \le 1 \) and satisfies \( Be_i = q_i(\rho_i - e_i) \).
If \( q_i = 0 \), then \( Be_i = 0 \).
\end{lemma}

\begin{proof}
By the semigroup law and contractivity, \eqref{eq:real-lower} implies that
\( \norm{ S(t)x } \ge c\norm{ x } \) for every \( t \in [0,a] \) and every
\( x \in \ell^1 \).
Fix \( i \in \N \), and write \( s_j(t) = (S(t)e_j)(i) \) for \( j \in \N \) and
\( t \ge 0 \), so that \( \abs{ s_j(t) } \le 1 \).
By the strong continuity of \( S \), we may choose \( \delta \in (0,a] \) such
that \( \norm{ S(t)e_i - e_i } \le c/4 \), and hence \( s_i(t) \ge 1 - c/4 \),
for \( t \in [0,\delta] \).

Let \( j \ne i \) and \( t \in [0,\delta] \), and choose
\( \epsilon \in \set{ -1,1 } \) such that
\( \epsilon s_j(t) = \abs{ s_j(t) } \).
The vector \( y = \epsilon S(t)e_j \) has norm at most one and
\( y(i) = \abs{ s_j(t) } \), so
\( \norm{ e_i - y } = 1 - y(i) + \norm{ y } - \abs{ y(i) }
\le 2(1 - \abs{ s_j(t) }) \).
Since \( \norm{ e_i - \epsilon e_j } = 2 \), the lower bound for \( S(t) \) and
the triangle inequality give
\[
2c
\le \norm{ S(t)(e_i - \epsilon e_j) }
\le \norm{ S(t)e_i - e_i } + \norm{ e_i - y }
\le \frac{c}{4} + 2(1 - \abs{ s_j(t) }),
\]
and therefore \( \abs{ s_j(t) } \le 1 - 7c/8 \le s_i(t) - c/2 \), since
\( s_i(t) \ge 1 - c/4 \).

Let \( u > 0 \) and \( x = S(u)e_i \), so that
\( \sum_{j \ne i} \abs{ x(j) } \le 1 - s_i(u) \) by contractivity.
As in Step~\ref{step:diagonal-quotients} of the proof of
Lemma~\ref{lem:atom-domains}, we take the \( i \)th coordinate of
\( S(t + u)e_i = S(t)x \).
The preceding estimates then give
\begin{align*}
s_i(t + u) &= s_i(u)s_i(t) + \sum_{j \ne i} x(j)s_j(t)\\
&\le s_i(u)s_i(t) + (1 - s_i(u))\lrp[\Big]{ s_i(t) - \frac{c}{2} }\\
&= s_i(t) - \frac{c}{2}(1 - s_i(u))
\end{align*}
for \( t \in [0,\delta] \).
Integration over \( [0,\delta] \) as in that step, now with
\( \abs{ s_i(t) } \le 1 \) in place of \( 0 \le p_{ii}(t) \le 1 \), yields
\( (c\delta/2)(1 - s_i(u)) \le 2u \).
Hence \( \norm{ S(u)e_i - e_i } = 1 - s_i(u) + \sum_{j \ne i} \abs{ x(j) }
\le 2(1 - s_i(u)) \le 8u/(\delta c) \) for every \( u > 0 \).

Together with the semigroup law and contractivity, this estimate shows that
\( t \mapsto S(t)e_i \) is Lipschitz in \( \ell^1 \).
The Radon--Nikodym argument in Step~\ref{step:unit-vector-domain} of the proof
of Lemma~\ref{lem:atom-domains} then gives a point \( r \in (0,a) \) at which
this map is differentiable in norm.
Thus, with \( y_u = (S(u)e_i - e_i)/u \), the vectors \( S(r)y_u \) converge in
norm as \( u \to 0^+ \).
The lower bound for \( S(r) \) gives
\( \norm{ y_u - y_{u'} } \le c^{-1} \norm{ S(r)y_u - S(r)y_{u'} } \) for all
\( u,u' > 0 \), so \( y_u \) converges in \( \ell^1 \) as \( u \to 0^+ \) by the
Cauchy criterion, and \( e_i \in D(B) \).

The expansion \( S(u)e_i = e_i + uBe_i + o(u) \) in \( \ell^1 \) as
\( u \to 0^+ \) gives
\[
\norm{ S(u)e_i } = \abs{ 1 - uq_i } + ur_i + o(u) = 1 + u(r_i - q_i) + o(u).
\]
Since \( \norm{ S(u)e_i } \le 1 \), we have \( 0 \le r_i \le q_i \).
If \( q_i = 0 \), then \( r_i = 0 \), so \( Be_i = 0 \).
Otherwise, the coordinates of \( Be_i \) give
\( Be_i = -q_ie_i + \sum_{j \ne i} b_{ij}e_j = q_i(\rho_i - e_i) \) and
\( \norm{ \rho_i } = r_i/q_i \).
\end{proof}

\subsection{A signed representation by a minimal process}
\label{sec:signed-representation}

In this subsection all sequence spaces are real.
With \( S \) and \( B \) as in Lemma~\ref{lem:real-atom-domains}, we use the
coefficients \( b_{ij} \) and the rates \( q_i \), \( r_i \) to construct an
auxiliary jump process.
We replace each state \( i \) by two states, \( (i,1) \) and \( (i,-1) \),
representing positive and negative mass, and we add an absorbing state
\( \partial \).
The auxiliary process thus has the state space
\( E = (\N \times \set{ -1,1 }) \cup \set{ \partial } \).
A transition associated with a nonzero off-diagonal entry \( b_{ij} \) preserves
the sign if \( b_{ij} > 0 \) and reverses it if \( b_{ij} < 0 \).
From each \( (i,\epsilon) \), such transitions have total rate \( r_i \), and a
jump to \( \partial \) occurs at rate \( q_i - r_i \).
Specifically, for \( i \in \N \) and \( \epsilon = \pm 1 \),
\[
\begin{aligned}
(i,\epsilon) &\longrightarrow (j,\epsilon \operatorname{sgn} b_{ij})
&&\text{\quad at rate } \abs{ b_{ij} } \text{ for } j \ne i
  \text{ with } b_{ij} \ne 0,\\
(i,\epsilon) &\longrightarrow \partial
&&\text{\quad at rate } q_i - r_i.
\end{aligned}
\]
These rates are nonnegative and have finite sum \( q_i \), so they define a
conservative \( Q \)-matrix on \( E \), with diagonal entry \( -q_i \) at
\( (i,\epsilon) \) and a zero row at \( \partial \).
Its exit rates are therefore \( q_{(i,\epsilon)} = q_i \) and
\( q_{\partial} = 0 \).
In particular, the states \( (i,1) \) and \( (i,-1) \) are absorbing if
\( q_i = 0 \).

For this matrix, let \( X \) be the \( E \cup \set{ \Delta } \)-valued minimal
process obtained from the construction in Section~\ref{sec:jump-process}, with
\( E \) in place of \( \N \).
We retain the notation of that section.
In particular, \( \P_{\nu} \), \( \E_{\nu} \) and \( \cL_{\nu} \) refer to an
initial distribution \( \nu \) on \( E \), and \( \P_z \), \( \E_z \) and
\( \cL_z \) to an initial state \( z \in E \).
The absorbing state \( \partial \) represents killing at a jump.
The separate state \( \Delta \) is used after explosion, which requires
infinitely many jumps.
We regard \( \ell^1(E) \) as the subspace of \( \ell^1(E \cup \set{ \Delta }) \)
consisting of vectors whose \( \Delta \) coordinate is zero, and we write
\( e_z \) for the point mass at a state \( z \in E \cup \set{ \Delta } \).
We map probability vectors on \( E \cup \set{ \Delta } \) to signed vectors in
\( \ell^1 \) by subtracting the masses on the two copies of each state and
discarding the masses at \( \partial \) and \( \Delta \).
Namely, we define \( \Psi \colon \ell^1(E \cup \set{ \Delta }) \to \ell^1 \) by
\[
\Psi x = \sum_{i \in \N} (x(i,1) - x(i,-1)) e_i,
\qquad x \in \ell^1(E \cup \set{ \Delta }).
\]
This operator is a contraction and satisfies
\[
\Psi e_{(i,\epsilon)} = \epsilon e_i,
\qquad \Psi e_{\partial} = \Psi e_{\Delta} = 0.
\]
If \( X \) starts at an active state \( (i,\epsilon) \), its distribution
immediately after the first jump is
\[
\mu_{(i,\epsilon)}
= \frac{1}{q_i} \sum_{\substack{j \ne i\\ b_{ij} \ne 0}}
  \abs{ b_{ij} }e_{(j,\epsilon \operatorname{sgn} b_{ij})}
  + \frac{q_i - r_i}{q_i}e_{\partial}.
\]
By the definition of \( \Psi \),
\begin{equation}
\label{eq:signed-jump-image}
\Psi \mu_{(i,\epsilon)}
= \frac{\epsilon}{q_i} \sum_{j \ne i} b_{ij}e_j
= \epsilon \rho_i.
\end{equation}
The rates above are chosen so that the vectors \( \xi_z = \Psi e_z \),
\( z \in E \), satisfy condition~\eqref{eq:state-vectors} for \( S \) and the
\( Q \)-matrix of \( X \).
This follows from~\eqref{eq:signed-jump-image} and
Lemma~\ref{lem:real-atom-domains}, as we verify in the proof of
Proposition~\ref{prop:signed-realisation}.
Lemmas~\ref{lem:continuation-martingale} and~\ref{lem:separated-jumps} then
relate \( S \) to \( X \) in the same way as they relate a Markov semigroup to
its minimal process.

V\"ollering~\cite[Theorem~2.1]{vollering:negative:2020} considered a matrix with
uniformly bounded absolute row sums and the semigroup it generates on the space
of bounded functions.
His Feynman--Kac representation uses a process on a doubled state space in which
a jump corresponding to a negative rate reverses the sign.
Our construction requires no uniform bound on the exit rates and uses killing at
\( \partial \) in place of the Feynman--Kac weight.

\begin{proposition}[Signed representation]
\label{prop:signed-realisation}
Let \( S \) be a contraction semigroup on real\/ \( \ell^1 \)
satisfying~\eqref{eq:real-lower}, and let \( X \), \( E \), \( \Psi \) be the
process, state space and map constructed above from the generator \( B \) of
\( S \).
Then \( X \) is nonexplosive, and
\begin{equation}
\label{eq:signed-intertwining}
\Psi \cL_{\nu}(X(t)) = S(t)\Psi \nu
\end{equation}
for every probability vector \( \nu \) on \( E \) and every \( t \ge 0 \).
\end{proposition}

\begin{proof}
Let \( \xi_z = \Psi e_z \) for \( z \in E \), as above, so that
\( \xi_{(i,\epsilon)} = \epsilon e_i \) and \( \xi_{\partial} = 0 \).
We verify the hypotheses of Lemmas~\ref{lem:continuation-martingale}
and~\ref{lem:separated-jumps} for \( S \), these vectors and the \( Q \)-matrix
of \( X \).
Here the countably infinite set \( E \) replaces \( \N \) as the index set for
the \( Q \)-matrix and the vectors \( \xi_z \).
The semigroup \( S \) still acts on \( \ell^1(\N) \).

Each \( \xi_z \) has norm at most one and belongs to \( D(B) \) by
Lemma~\ref{lem:real-atom-domains}.
Let \( z = (i,\epsilon) \) be an active state.
Since \( \Psi \) is a bounded linear operator and
\( \sum_{w \ne z} q_{zw} = q_i \), it follows from~\eqref{eq:signed-jump-image}
and Lemma~\ref{lem:real-atom-domains} that
\[
\sum_{w \ne z} q_{zw}(\xi_w - \xi_z)
= q_i(\Psi \mu_z - \xi_z)
= \epsilon q_i(\rho_i - e_i)
= B\xi_z.
\]
If \( z \) is absorbing, then \( q_{zw} = 0 \) for every \( w \ne z \).
Either \( z = \partial \), in which case \( \xi_z = 0 \), or
\( z = (i,\epsilon) \) with \( q_i = 0 \), in which case
Lemma~\ref{lem:real-atom-domains} gives \( Be_i = 0 \).
In both cases \( B\xi_z = 0 \).
Thus~\eqref{eq:state-vectors} holds at every state of \( E \).

Let \( t > 0 \) and choose \( m \in \N \) with \( ma \ge t \).
By~\eqref{eq:real-lower}, the operator \( S(a)^m = S(ma - t)S(t) \) is bounded
below with constant \( c^m \), so contractivity gives
\( \norm{ S(t)x } \ge c^m\norm{ x } \) for every \( x \in \ell^1 \).
For distinct states \( z,w \in E \), the vector \( \xi_z - \xi_w \) has norm two
if neither state is \( \partial \), and norm one otherwise.
Hence~\eqref{eq:separated-jumps} holds with \( \kappa = c^m \), and \( X \) is
nonexplosive by Lemma~\ref{lem:separated-jumps}.

Let \( z \in E \) and \( t > 0 \).
Since \( X \) is nonexplosive, Lemma~\ref{lem:continuation-martingale} gives
\( \E_z \xi_{X(t)} = S(t)\xi_z \).
As a bounded linear operator, \( \Psi \) commutes with expectation, so
\[
\Psi \cL_z(X(t)) = \Psi \E_z e_{X(t)} = \E_z \xi_{X(t)} = S(t)\Psi e_z.
\]
For \( t = 0 \), the same identity follows directly from \( X(0) = z \).
Thus~\eqref{eq:signed-intertwining} holds for point masses, and it extends to
every probability vector \( \nu \) on \( E \) by~\eqref{eq:initial-mixture},
since the series \( \sum_{w \in E} \nu(w)e_w \) converges to \( \nu \) in
\( \ell^1(E) \), and \( \Psi \) and \( S(t) \) are bounded.
\end{proof}

\subsection{Proof of Theorem~\ref{thm:real-contractions}}
\label{sec:real-contraction-proof}

To apply Proposition~\ref{prop:signed-realisation}, we need a lower bound on the
whole space.

\begin{lemma}[Zero-mass lower bounds]
\label{lem:zero-mass-extension}
Let \( S \) be a strongly continuous semigroup on \( \ell^1 \), and let
\( a > 0 \).
If \( S(a) \) is bounded below on \( \ell^1_0 \), then it is bounded below on
\( \ell^1 \).
\end{lemma}

\begin{proof}
Put \( K = \ker S(a) \).
Since \( S(a) \) is bounded below on \( \ell^1_0 \), we have
\( K \cap \ell^1_0 = \set{ 0 } \).
Thus the summation functional \( x \mapsto \sum_{j \in \N} x(j) \) maps \( K \)
injectively into the scalar field, so \( \dim K \le 1 \).

Suppose that \( K \) contains a nonzero vector \( x \).
For every \( n \in \N \), the identity \( S(a/n)^n = S(a) \) implies that
\( S(a/n) \) is not injective and that \( \ker S(a/n) \subseteq K \).
Since \( \dim K = 1 \), we have \( \ker S(a/n) = K \).
Hence \( S(a/n)x = 0 \) for every \( n \in \N \), whereas strong continuity
gives \( S(a/n)x \to x \) as \( n \to +\infty \).
This contradiction shows that \( S(a) \) is injective.

Since \( \ell^1_0 \) is closed and \( S(a) \) is bounded below on it,
\( S(a)\ell^1_0 \) is closed.
The range of \( S(a) \) is also closed, being the sum of this subspace and the
span of \( S(a)e_1 \).
The bounded inverse theorem applied to \( S(a) \) as a map onto its range now
gives the required lower bound.
\end{proof}

More generally, Eisner~\cite[Theorem~3.1]{eisner:embedding:2009} showed that the
kernel of an operator embeddable in a strongly continuous semigroup is either
trivial or infinite-dimensional.

We use the signed representation to prove that the original generator is bounded
and then apply Corollary~\ref{cor:matrix-bound} to estimate its norm.

\begin{proof}[Proof of Theorem~\textnormal{\ref{thm:real-contractions}}]
If \( B \) is bounded, then \( S(a) = \e^{aB} \) and
\( \norm{ \e^{-aB} } \le \e^{a\norm{ B }} \), so
\[
\norm{ S(a)x } \ge \e^{-a\norm{ B }} \norm{ x },
\qquad x \in \ell^1.
\]
In particular, \( S(a) \) is bounded below on \( \ell^1_0 \) for every
\( a > 0 \).

Conversely, if \( S(a) \) is bounded below on \( \ell^1_0 \), then it is bounded
below on \( \ell^1 \) by Lemma~\ref{lem:zero-mass-extension}, possibly with a
smaller constant.
Fix any \( a > 0 \) and \( c \in (0,1] \) satisfying~\eqref{eq:real-lower}, and
let \( X \), \( E \) and \( \Psi \) be as in
Proposition~\ref{prop:signed-realisation}.
Let \( z = (i,\epsilon) \) be an active state of \( E \).
Since \( \rho_i(i) = 0 \), we have
\( \norm{ e_i - \rho_i } = 1 + \norm{ \rho_i } \ge 1 \).
The map \( \Psi \) is a contraction, so~\eqref{eq:signed-intertwining},
\eqref{eq:signed-jump-image} and~\eqref{eq:real-lower} give
\[
\norm{ \cL_z(X(a)) - \cL_{\mu_z}(X(a)) }
\ge \norm{ \Psi \cL_z(X(a)) - \Psi \cL_{\mu_z}(X(a)) }
= \norm{ \epsilon S(a)(e_i - \rho_i) }
\ge c.
\]
Thus \( X \) satisfies~\eqref{eq:uniform-separation} with \( c/2 \) in place of
\( c \).
Since \( E \) is countably infinite, Theorem~\ref{thm:minimal-processes} applies
to the conservative \( Q \)-matrix of \( X \) and gives
\( q_* = \sup_{z \in E} q_z = \sup_{i \in \N} q_i < +\infty \).
By Lemma~\ref{lem:real-atom-domains}, every \( e_i \) belongs to \( D(B) \) and
\( \norm{ Be_i } = q_i + r_i \le 2q_* \).
Since \( B \) is closed, it follows as in the proof of
Proposition~\ref{prop:reduction} that \( D(B) = \ell^1 \) and
\( \norm{ B } \le 2q_* \).
Thus \( S \) extends to the strongly continuous group
\( (\e^{tB})_{t \in \R} \).

By Lemma~\ref{lem:real-atom-domains}, the matrix entries
\( b_{ij} = (Be_i)(j) \) of \( B \) satisfy
\( \sum_{j \ne i}\abs{ b_{ij} } \le -b_{ii} \) for every \( i \in \N \).
For every \( u > 0 \), the estimate \( \norm{ S(-u) } \le \e^{u\norm{ B }} \)
and Corollary~\ref{cor:matrix-bound} applied to \( Q = uB \) give
\[
\log\norm{ S(-u) } \le u\norm{ B } \le \norm{ S(-u) } - 1.
\]
By~\eqref{eq:real-lower}, \( \norm{ S(-a) } \le 1/c \).
Taking \( u = a \) now yields \( a\norm{ B } \le 1/c - 1 \), as required.
\end{proof}

For \( p \in [1,+\infty) \setminus \set{ 2 } \) and \( M > 1 \),
Gl\"uck~\cite[Theorem~3.1 and p.~244]{gluck:decoupled:2021} proved that there is
a constant \( C(p,M) \) such that \( \norm{ B } \le C(p,M) \) for every bounded
generator \( B \) of a contraction semigroup on real \( L^p \) with
\( \norm{ \e^{-B} } \le M \).
On real \( \ell^1 \), Theorem~\ref{thm:real-contractions} with \( a = 1 \) gives
\( \norm{ B } \le \norm{ \e^{-B} } - 1 \le M - 1 \).

In Theorem~\ref{thm:main}, the constant \( c \) in the lower bound on
\( \ell^1_0 \) suffices to estimate \( a\norm{ A } \).
We now determine when such a bound controls \( a\norm{ B } \) for real
contraction semigroups.

\begin{proposition}[Quantitative zero-mass bounds]
\label{prop:contraction-moduli}
Let \( S \) be a contraction semigroup on real\/ \( \ell^1 \) with generator
\( B \), and suppose that \( S(a) \) is bounded below on \( \ell^1_0 \) with
constant \( c \in (0,1] \) for some \( a > 0 \).
If \( c > 1/2 \), then \( S(a) \) is bounded below on \( \ell^1 \) with constant
\( 2c - 1 \) and \( B \) is bounded with \( a\norm{ B } \le 1/(2c - 1) - 1 \).
For each such \( c \), there is a positive contraction semigroup for which the
best lower bounds for \( S(a) \) on \( \ell^1_0 \) and \( \ell^1 \) are \( c \)
and \( 2c - 1 \), respectively.
With only the lower bound \( \norm{ S(a)x } \ge \norm{ x }/2 \) on
\( \ell^1_0 \), the quantity \( a\norm{ B } \) can be arbitrarily large for
fixed \( a > 0 \), even among positive contraction semigroups with bounded
generators.
\end{proposition}

\begin{proof}
For a finitely supported \( x \in \ell^1 \), put \( m = \sum_{k \in \N} x(k) \)
and choose \( j \) outside its support.
Since \( x - me_j \) has mass zero and norm \( \norm{ x } + \abs{ m } \), the
lower bound and contractivity give
\[
c(\norm{ x } + \abs{ m })
\le \norm{ S(a)(x - me_j) }
\le \norm{ S(a)x } + \abs{ m }.
\]
Using \( \abs{ m } \le \norm{ x } \) and \( c \le 1 \), we obtain
\( \norm{ S(a)x } \ge (2c - 1)\norm{ x } \), which extends to all
\( x \in \ell^1 \) by density.
If \( c > 1/2 \), we can therefore apply Theorem~\ref{thm:real-contractions}
with \( 2c - 1 \) in place of \( c \) in~\eqref{eq:real-lower} to obtain
\( a\norm{ B } \le 1/(2c - 1) - 1 \).

For \( q \ge 0 \), let \( B_q \) be the bounded operator on \( \ell^1 \) given
by \( B_qx = (-qx(1),0,0,\dotsc) \).
The semigroup \( S_q = (\e^{tB_q})_{t \ge 0} \) is positive and contractive,
since
\[
S_q(t)x = (\e^{-qt}x(1),x(2),x(3),\dotsc),
\qquad t \ge 0,
\quad x \in \ell^1.
\]
For \( x \in \ell^1_0 \), the inequality \( \abs{ x(1) } \le \norm{ x }/2 \)
gives \( \norm{ S_q(a)x } \ge (1 + \e^{-qa})\norm{ x }/2 \), with equality for
\( x = e_1 - e_2 \).
On \( \ell^1 \) the best lower bound is \( \e^{-qa} \), attained at \( e_1 \).
For \( c \in (1/2,1] \), choose \( q \ge 0 \) so that \( \e^{-qa} = 2c - 1 \).
Then the best lower bounds on \( \ell^1_0 \) and \( \ell^1 \) are \( c \) and
\( 2c - 1 \), respectively.
The inequality \( \norm{ S_q(a)x } \ge \norm{ x }/2 \) holds on \( \ell^1_0 \)
for every \( q \ge 0 \), while \( a\norm{ B_q } = aq \to +\infty \) as
\( q \to +\infty \) for each fixed \( a > 0 \).
\end{proof}

\subsection{Positive semigroups}
\label{sec:positive}

We prove Theorem~\ref{thm:positive} by constructing an equivalent weighted
\( \ell^1 \) norm in which an exponential rescaling of the semigroup is
contractive.
This gives the qualitative result without assuming contractivity in the original
norm.
Throughout this subsection, we write \( m(x) = \sum_{k \in \N} x(k) \) for the
mass of a vector \( x \in \ell^1 \).

\begin{proof}[Proof of Theorem~\textnormal{\ref{thm:positive}}]
As before, if the generator \( B \) of \( S \) is bounded, then
\( S(a) = \e^{aB} \) and hence
\( \norm{ S(a)x } \ge \e^{-a\norm{ B }} \norm{ x } \) for all \( a > 0 \) and
\( x \in \ell^1 \), in particular for \( x \in \ell^1_0 \).
Conversely, suppose that \( S(a) \) is bounded below on \( \ell^1_0 \) for some
\( a > 0 \).
In the complex case, positivity implies that \( S \) preserves real sequences,
and the lower bound passes to the real restriction.
If the generator of this restriction is bounded, then \( B \) is its
complexification, as we see by taking the defining limit separately for the real
and imaginary parts of each vector.
It therefore suffices to work over \( \R \).

By Lemma~\ref{lem:zero-mass-extension}, there exists \( c > 0 \)
satisfying~\eqref{eq:real-lower}.
A strongly continuous semigroup is exponentially bounded;
see~\cite[Theorem~1.2.2]{pazy:semigroups:1983}.
Hence we may choose \( \lambda > 0 \) such that
\( \int_0^{+\infty} \e^{-\lambda t} \norm{ S(t) }\dd t < +\infty \).
Define the bounded positive functional \( \varphi \) on \( \ell^1 \) by
\[
\varphi(x) = \int_0^{+\infty} \e^{-\lambda t}m(S(t)x)\dd t,
\qquad x \in \ell^1.
\]
The exponential bound on \( S \) also shows that
\( K = \sup_{0 \le t \le a} \norm{ S(t) } \) is finite.
If \( x \ge 0 \), then for all \( t \in [0,a] \) the semigroup law gives
\( m(S(t)x) = \norm{ S(t)x } \ge \norm{ S(a)x }/K \ge c\norm{ x }/K \).
Multiplying both sides by \( \e^{-\lambda t} \), integrating over \( [0,a] \),
and using \( m(S(t)x) \ge 0 \) for all \( t \ge 0 \), we obtain
\[
\varphi(x) \ge \norm{ x } \frac{c}{K} \int_0^a \e^{-\lambda t}\dd t,
\qquad x \ge 0.
\]
Together with boundedness of \( \varphi \), this shows that the weights
\( \gamma_k = \varphi(e_k) \) are uniformly bounded above and away from zero.
Thus, with \( \abs{ x } = (\abs{ x(k) })_{k \in \N} \) for \( x \in \ell^1 \),
the formula \( \norm{ x }_{\varphi} = \varphi(\abs{ x })
= \sum_{k \in \N} \gamma_k\abs{ x(k) } \) defines a norm equivalent to
\( \norm{ \, \cdot \, } \), and the operator
\[
\Gamma \colon x \mapsto (\gamma_k x(k))_{k \in \N}
\]
is a positive isometric isomorphism of
\( (\ell^1,\norm{ \, \cdot \, }_{\varphi}) \) onto
\( (\ell^1,\norm{ \, \cdot \, }) \).

Let \( t \ge 0 \).
For \( x \ge 0 \), the semigroup law and a change of variables give
\[
\e^{-\lambda t} \varphi(S(t)x)
= \int_t^{+\infty} \e^{-\lambda u}m(S(u)x)\dd u
\le \varphi(x).
\]
For \( x \in \ell^1 \), positivity gives \( \abs{ S(t)x } \le S(t)\abs{ x } \),
so \( \e^{-\lambda t}S(t) \) is a contraction for
\( \norm{ \, \cdot \, }_{\varphi} \).
Thus \( (\haS(t))_{t \ge 0} \) with
\( \haS(t) = \e^{-\lambda t} \Gamma S(t)\Gamma^{-1} \) is a positive contraction
semigroup on \( (\ell^1,\norm{ \, \cdot \, }) \).
Its generator is \( \Gamma(B - \lambda I)\Gamma^{-1} \), with domain
\( \Gamma(D(B)) \), as follows directly from the definition.
Since \( \Gamma \) is bounded with bounded inverse on \( \ell^1 \),
condition~\eqref{eq:real-lower} shows that \( \haS(a) \) is bounded below on
\( \ell^1 \), and in particular on \( \ell^1_0 \).
It follows from Theorem~\ref{thm:real-contractions} that the generator of
\( \haS \) is bounded.
Hence \( \Gamma(D(B)) = \ell^1 \), so \( D(B) = \ell^1 \) and \( B \) is
bounded.
\end{proof}

For each \( t \in \R \), consider the operator on real \( \ell^1 \) that rotates
each plane spanned by \( e_{2n - 1} \) and \( e_{2n} \) through the angle
\( nt \).
Since a rotation through \( \theta \) has norm
\( \abs{ \cos \theta } + \abs{ \sin \theta } \) on each such plane, these
operators have norm at most \( \sqrt2 \).
They form a strongly continuous group whose generator maps \( e_{2n - 1} \) to
\( ne_{2n} \) and is therefore unbounded.
Hence contractivity cannot be weakened to uniform boundedness in
Theorem~\ref{thm:real-contractions}, and positivity cannot be omitted from
Theorem~\ref{thm:positive}.

\section{An irreducible stochastic matrix with singleton spectrum}
\label{sec:singleton}

We shall construct the matrix in Theorem~\ref{thm:singleton} in the form
\( P = I + A \), where \( A \) is an irreducible conservative \( Q \)-matrix on
\( \N \) defining a compact operator on \( \ell^1 \) with spectrum
\( \set{ 0 } \).
For \( P \) to be stochastic, all exit rates of \( A \) must be at most one.
For \( p_{11} \) to vanish, the exit rate at state \( 1 \) must equal one.

We shall obtain \( A \) as a norm limit of generators of finite Markov chains.
The main difficulty is to move the nonzero eigenvalues of these generators
towards zero while keeping their norms bounded away from zero.

\subsection{A finite extension of a Markov chain}
\label{sec:finite-extension}

Consider a Markov chain on a finite state space \( J \) with intensity matrix
\( Q = (q_{ij})_{i,j \in J} \).
Our aim is to enlarge the state space so that each nonzero eigenvalue of the new
intensity matrix \( Q' \) has smaller modulus than any nonzero eigenvalue of
\( Q \), while \( \norm{ Q' } \ge \norm{ Q } \).
To ensure the latter, we shall preserve all jump rates between distinct states
of \( J \).
This suffices since the norm of a finite conservative \( Q \)-matrix is twice
its largest exit rate.

We shall also require the extension to preserve irreducibility.
We call \( Q \) \emph{irreducible} if every state can be reached from every
other state by a sequence of jumps with positive rates.
The analogous condition for a stochastic matrix \( P \) is equivalent to the
definition in Section~\ref{sec:singleton-intro}, since \( (P^n)_{ij} > 0 \)
precisely when there is a path of length \( n \) from \( i \) to \( j \) along
which all transition probabilities are positive.

Throughout this subsection we use matrix notation, with matrices acting on row
vectors by right multiplication.
We write \( I \) for the identity matrix and \( \ind \) for the column of ones.
Their dimensions depend on whether we work on \( J \) or on the enlarged state
space.

To describe the location of the nonzero eigenvalues, we consider the discs
\[
D_r = \set{ z \in \C \colon \abs{ z + r } \le r/8 },
\qquad r > 0.
\]

\Needspace*{8\baselineskip}
\begin{proposition}
\label{prop:finite-extension}
Let \( Q \) be an irreducible conservative \( Q \)-matrix on a finite set
\( J \) and suppose that \( \sigma(Q) \setminus \set{ 0 } \subseteq D_r \) for
some \( r > 0 \).
Then there is an irreducible conservative \( Q \)-matrix \( Q' \) on a finite
set \( J' \) containing \( J \) such that
\[
\sigma(Q') \setminus \set{ 0 } \subseteq D_{r'},
\qquad r' = 3r/4.
\]
The extension preserves all jump rates between distinct states of \( J \) and
adds a single transition of rate \( r/12 \) from each old state to a new one.
Every new state has exit rate \( r' \).
\end{proposition}

Boyle and Handelman~\cite[Theorem~3.1]{boyle:handelman:spectra:1991} studied a
related extension problem.
Given a primitive matrix \( A \), they characterised the nonnegative square
matrices that can occur as the upper left block of a larger primitive matrix
with the same nonzero eigenvalues as \( A \), counted with algebraic
multiplicity.
Here a nonnegative matrix is called primitive if some positive integer power of
it has strictly positive entries.
In our extension the block corresponding to the old states is \( Q - (r/12)I \).
Its diagonal entries are negative, so their theorem does not apply directly to
\( Q' \).
Our spectral requirement is that the nonzero eigenvalues of \( Q' \) lie in
\( D_{r'} \).
We also control the changes in the old rows and the exit rates at the new states
to ensure convergence in operator norm under iteration.

In Section~\ref{sec:singleton-proof} we shall apply
Proposition~\ref{prop:finite-extension} repeatedly, starting with a two-state
chain.
Since \( D_r = rD_1 \) and \( r' = 3r/4 \), the nonzero eigenvalues of the
successive generators tend uniformly to zero, while all jump rates between
previously existing states remain unchanged.
The constants are chosen so that, for a suitable initial chain, all exit rates
remain bounded by one and the exit rate at state \( 1 \) tends to one.

\begin{proof}
We first describe the form of the extension and derive sufficient conditions for
its nonzero eigenvalues to lie in \( D_{r'} \).
We shall then construct an extension satisfying these conditions.

\resetsteps
\step[Reduction of the spectral condition.]\label{step:extension-spectrum}%
We enlarge the state space to \( J' = \set{ 0,\ldots,N }\times J \), where
\( N \in \N \) will be chosen later.
For \( j = 0,\ldots,N \), we call \( \set{ j }\times J \) \emph{layer \( j \)}
and identify \( J \) with layer zero via \( i \mapsto (0,i) \).
From layer zero the only new jumps will be from \( (0,i) \) to \( (1,i) \).
From \( (j,i) \) with \( j > 0 \) the chain can only return to layer zero or, if
\( j < N \), advance to \( (j + 1,i) \).
In a matrix on \( J' \), the \( (i,j) \) block has its rows in layer \( i \) and
its columns in layer \( j \).

Since the disc \( D_{r'} \) is centred at \( -r' \), it is convenient to
consider the shifted matrix \( Q' + r'I \).
We allow no jumps within any new layer.
Thus, if every new state is to have exit rate \( r' \), all diagonal blocks of
\( Q' + r'I \) except the first must vanish.
On layer zero the prescribed rates require
\[
Q'_{00} + r'I = Q + (r' - r/12)I.
\]
Since \( Q \) is conservative, each row of this block sums to
\( b = r' - r/12 = 2r/3 \).
We normalise the block by setting
\[
B = I + Q/b.
\]
Then \( \pi B = \pi \) for every probability vector \( \pi \) satisfying
\( \pi Q = 0 \).
Since \( B\ind = \ind \), \( B \) leaves the zero-mass subspace
\( Z = \set{ x \in \C^J \colon x\ind = 0 } \) invariant.
In Step~\ref{step:zero-mass-powers} we shall show that the powers of \( B \)
tend to zero on \( Z \).

To describe the jumps between layers we use positive numbers
\( g_1,\ldots,g_N \) and matrices \( C_2,\ldots,C_{N + 1} \) on \( J \).
Put \( g_0 = 1 \) and \( C_1 = B \).
Ordering the layers from \( 0 \) to \( N \), we seek \( Q' \) such that
\begin{equation}
\label{eq:layer-rates}
K = \frac{Q' + r'I}{b} =
\begin{pmatrix}
C_1 & g_1 I & 0 & \cdots & 0 \\
C_2/g_1 & 0 & (g_2/g_1)I & \ddots & \vdots \\
\vdots & \vdots & \ddots & \ddots & 0 \\
C_N/g_{N - 1} & 0 & \cdots & 0 & (g_N/g_{N - 1})I \\
C_{N + 1}/g_N & 0 & \cdots & 0 & 0
\end{pmatrix}.
\end{equation}
For \( j = 1,\ldots,N \), the product of the blocks of \( K \) along the path
from layer zero through layers \( 1,\ldots,j \) and back to layer zero is
\[
\lrp[\bigg]{ \prod_{i = 0}^{j - 1} K_{i,i + 1} } K_{j0}
= g_j I \frac{C_{j + 1}}{g_j}
= C_{j + 1}.
\]
We call \( C_{j + 1} \) the \emph{return matrix} for layer \( j \).
The block \( Q'_{j0} = (b/g_j)C_{j + 1} \) will contain the jump rates from
layer \( j \) to layer zero, so \( C_{j + 1} \) must have nonnegative entries.
We shall make them strictly positive so that the chain can return from any new
state to any old state in a single jump.

Assume for the moment that \( Q' \) is a conservative \( Q \)-matrix.
Suppose that \( z \notin D_{r'} \) is a nonzero eigenvalue of \( Q' \) and
choose \( x = (x_0,\ldots,x_N) \ne 0 \) with \( xQ' = zx \), where \( x_j \) is
the restriction of \( x \) to layer \( j \).
Since \( Q' = bK - r'I \) and \( \abs{ z + r' } > r'/8 \), we can write the
eigenvalue equation in the form
\[
x = uxK,
\qquad u = \frac{b}{z + r'},
\qquad \abs{ u } < \frac{8b}{r'} < 8.
\]
By~\eqref{eq:layer-rates}, the equations for layers \( 1,\ldots,N \) give
\[
x_j = u\frac{g_j}{g_{j - 1}}x_{j - 1} = g_j u^j x_0,
\qquad j = 1,\ldots,N.
\]
In particular, \( x_0 \ne 0 \).
Substituting these expressions for \( x_j \) in the equation for layer zero, we
obtain
\[
x_0
= u\sum_{j = 0}^N x_j \frac{C_{j + 1}}{g_j}
= x_0\sum_{j = 0}^N u^{j + 1} C_{j + 1}.
\]
Equivalently, \( x_0 H(u) = 0 \), where
\[
H(u) = I - \sum_{k = 1}^{N + 1} C_k u^k.
\]

By conservativity, \( z(x\ind) = xQ'\ind = 0 \).
Since \( z \ne 0 \), it follows that
\[
0 = x\ind = \sum_{j = 0}^N x_j\ind = G(u)(x_0\ind),
\qquad G(u) = \sum_{j = 0}^N g_j u^j.
\]
If \( G(u) \ne 0 \), then \( x_0 \) is a nonzero vector in \( Z \) annihilated
by \( H(u) \).
Thus, to exclude all such eigenvalues, it suffices to arrange that
\[
G(u) \ne 0
\quad\text{and}
\quad H(u) \text{ is invertible on } Z,
\qquad \abs{ u } \le 8.
\]
We shall meet these conditions while keeping all entries of the return matrices
strictly positive.
In Step~\ref{step:extension-construction} we shall verify that \( Q' \) is an
irreducible conservative \( Q \)-matrix with the prescribed rates.

\step[Powers of \( B \) on the zero-mass
subspace.]\label{step:zero-mass-powers}%
For sufficiently small \( \epsilon > 0 \), the matrix \( I + \epsilon Q \) is
stochastic and irreducible.
Since \( (I + \epsilon Q)\ind = \ind \), \( 1 \) is an eigenvalue.
Each row has \( \ell^1 \)-norm one, so \( \norm{ I + \epsilon Q } = 1 \) and the
spectral radius is also one.
By the Perron--Frobenius theorem, its eigenvalue \( 1 \) is algebraically simple
and has a strictly positive left eigenvector \( \pi \), which we normalise by
\( \pi\ind = 1 \).
Thus \( \pi Q = 0 \) and zero is a simple eigenvalue of \( Q \).

Since \( \pi\ind = 1 \), we have the direct sum decomposition
\[
\C^J = \C\pi \oplus Z.
\]
We shall write each \( y \in \C^J \) as \( \beta\pi + x \), where
\( \beta = y\ind \) is the mass of \( y \) and \( x = y - \beta\pi \in Z \).
Since \( \pi Q = 0 \) and \( Q\ind = 0 \), both summands are invariant under
\( Q \) and hence also under \( B = I + Q/b \).
We regard the restrictions \( Q_{|Z} \) and \( B_{|Z} \) as operators from
\( Z \) to \( Z \).
The restriction of \( Q \) to \( \C\pi \) is zero, so
\( \sigma(Q) = \set{ 0 } \cup \sigma(Q_{|Z}) \).
As zero is a simple eigenvalue of \( Q \), it cannot belong to
\( \sigma(Q_{|Z}) \).
Consequently,
\[
\sigma(Q_{|Z}) = \sigma(Q) \setminus \set{ 0 } \subseteq D_r.
\]

By the spectral mapping theorem, every \( \mu \in \sigma(B_{|Z}) \) is of the
form \( \mu = 1 + \lambda/b \) for some \( \lambda \in \sigma(Q_{|Z}) \).
Since \( b = 2r/3 \), we have \( 1 - r/b = -1/2 \).
Together with \( \lambda \in D_r \), this gives
\[
\abs[\bigg]{ \mu + \frac12 }
= \frac{\abs{ \lambda + r }}{b}
\le \frac{r}{8b}
= \frac{3}{16}.
\]
Hence
\[
\frac{5}{16} \le \abs{ \mu } \le \frac{11}{16} < 1,
\qquad \mu \in \sigma(B_{|Z}).
\]
By the upper bound and Gelfand's formula, for some \( \alpha \in (0,1) \) we
have \( \norm{ (B_{|Z})^k } \le \alpha^k \) for all sufficiently large \( k \).

To estimate the rows of the return matrices, we shall use the decomposition
\( e_i = \pi + (e_i - \pi) \) for \( i \in J \).
Since \( e_i - \pi \in Z \), the preceding estimate gives
\( k(e_i - \pi)B^k \to 0 \) as \( k \to +\infty \).
As \( J \) is finite and all entries of \( \pi \) are strictly positive, we can
choose \( m \in \N \) such that, coordinatewise,
\begin{equation}
\label{eq:return-powers}
\abs{ (e_i - \pi)B^k } < \frac{1}{64k}\pi,
\qquad i \in J,\ k > m.
\end{equation}

\step[The action of \( H(u) \) on \( Z \).]\label{step:action-on-z}%
Suppose that for each \( k = 2,\ldots,N + 1 \) we took all rows of \( C_k \)
equal to \( c_k\pi \) for some \( c_k > 0 \).
All the return matrices would then have strictly positive entries, and at each
return the chain would choose an old state according to \( \pi \).
Since \( xC_k = x (c_k \ind \pi) = c_k(x\ind)\pi = 0 \) for \( x \in Z \), we
would have \( H(u) = I - uB \) on \( Z \) for every choice of
\( c_2,\ldots,c_{N + 1} \).
By Step~\ref{step:zero-mass-powers}, \( \abs{ \mu } \ge 5/16 \) for every
\( \mu \in \sigma(B_{|Z}) \).
For each such \( \mu \), the matrix \( H(u) \) would be singular on \( Z \) at
\( u = 1/\mu \), where \( \abs{ u } \le 16/5 < 8 \).

We shall add higher powers of \( uB \) to \( I - uB \) so that
\( H(u) = F(uB) \) on \( Z \) for a suitable scalar polynomial \( F \).
For \( \abs{ u } \le 8 \), the upper bound \( \abs{ \mu } \le 11/16 \) from
Step~\ref{step:zero-mass-powers} gives \( \abs{ u\mu } < 8 \) for every
\( \mu \in \sigma(B_{|Z}) \).
By the spectral mapping theorem, \( F(uB) \) will therefore be invertible on
\( Z \) throughout this disc if \( F \) has no zeros there.

To retain the constant and linear terms of \( H(u) \), we seek \( F \) in the
form
\[
F(u) = 1 - u + \sum_{k = 2}^{N + 1} f_k u^k,
\]
where \( N \) will be chosen later.
Each term \( f_k(uB)^k \) contributes a correction to the rows of \( C_k \).
To keep their entries strictly positive, we shall use
estimate~\eqref{eq:return-powers} to control the size of these corrections.
Since we have this estimate for \( k > m \), we set \( f_k = 0 \) for
\( 2 \le k \le m \).

For \( k = 2,\ldots,N + 1 \) we keep \( \pi C_k = c_k\pi \).
On \( Z \) we want the term \( -u^k C_k \) in \( H(u) \) to give
\( f_k(uB)^k \), so we set
\[
xC_k = -f_k xB^k,
\qquad x \in Z.
\]
Since \( e_i - \pi \in Z \), the \( i \)th row of \( C_k \) is now
\[
e_i C_k = \pi C_k + (e_i - \pi)C_k = c_k\pi - f_k(e_i - \pi)B^k.
\]
Because \( B \) leaves \( Z \) invariant, the correction has mass zero, so the
row sum remains \( c_k \).
Its entries may have either sign, but for \( k > m \)
estimate~\eqref{eq:return-powers} bounds their absolute values coordinatewise by
\( \abs{ f_k }\pi/(64k) \).
In Step~\ref{step:return-matrices} we shall show that \( c_k\pi \) strictly
dominates the correction in absolute value.

The condition \( f_k = 0 \) for \( 2 \le k \le m \) amounts to requiring
\( F(u) = 1 - u + O(u^{m + 1}) \) as \( u \to 0 \).
The polynomial \( 1 - u \) has the required initial coefficients but vanishes at
\( u = 1 \).
To construct a function with the same initial coefficients and no zeros, put
\( L_d(u) = \sum_{k = 1}^d u^k/k \) for \( d \in \N \).
Since \( -L_m(u) = \log(1 - u) + O(u^{m + 1}) \) as \( u \to 0 \),
exponentiation gives
\[
\e^{-L_m(u)} = (1 - u)\lrp[\big]{ 1 + O(u^{m + 1}) } = 1 - u + O(u^{m + 1}).
\]
Let \( F \) be the \( n \)th Taylor polynomial of \( \e^{-L_m(u)} \) at the
origin.
The Taylor series converges uniformly on \( \abs{ u } \le 8 \), where
\( \e^{-L_m(u)} \) has strictly positive minimum modulus.
We can therefore choose \( n > m \) so large that \( F \) has no zeros on this
disc.
For this choice of \( n \), \( F(uB) \) is invertible on \( Z \) whenever
\( \abs{ u } \le 8 \).

\step[The action of \( H(u) \) on \( \C\pi \).]\label{step:action-on-pi}%
We use the row sums of \( K \) to determine those of \( H(u) \).
Since \( Q' = bK - r'I \), conservativity of \( Q' \) requires each row of
\( K \) to sum to
\[
\rho = r'/b = 9/8.
\]
Setting \( g_{N + 1} = 0 \) and using the block form of \( K \)
in~\eqref{eq:layer-rates}, we can write this condition as
\[
C_{j + 1}\ind = (\rho g_j - g_{j + 1})\ind,
\qquad j = 0,\ldots,N.
\]
Multiplying by \( u^{j + 1} \) and summing over \( j \), we see that these
conditions are equivalent to the polynomial identity
\[
H(u)\ind = (1 - \rho u)G(u)\ind,
\]
since \( g_0 = 1 \).

Thus \( H(u) \) must multiply the mass of each vector by \( (1 - \rho u)G(u) \).
To meet this requirement while retaining the action on \( Z \) prescribed in
Step~\ref{step:action-on-z}, we define \( H(u) \) on \( \C^J \) by
\begin{equation}
\label{eq:return-factors}
(\beta\pi + x)H(u) = \beta(1 - \rho u)G(u)\pi + xF(uB),
\qquad \beta \in \C,\ x \in Z.
\end{equation}
Since \( B \) leaves \( Z \) invariant, \( xF(uB) \in Z \), so the right-hand
side has mass \( \beta(1 - \rho u)G(u) \), as required.

\step[The choice of \( G \).]\label{step:choice-of-g}%
With \( F \) fixed, we now seek a polynomial \( G(u) = \sum_{k = 0}^N g_k u^k \)
with no zeros on \( \abs{ u } \le 8 \).
At the same time, we want to choose its coefficients so that the return matrices
have strictly positive entries.
To see what this requires, let \( N > n \) and put \( f_0 = 1 \) and
\( f_1 = -1 \).
Since \( g_0 = 1 \), formula~\eqref{eq:return-factors} defines a matrix
polynomial of degree at most \( N + 1 \) with constant term \( I \).
With \( g_{N + 1} = 0 \) as in Step~\ref{step:action-on-pi}, we have
\[
(1 - \rho u)G(u) = 1 + \sum_{k = 1}^{N + 1} (g_k - \rho g_{k - 1})u^k.
\]
Writing \( H(u) = I - \sum_{k = 1}^{N + 1} C_k u^k \) and comparing the
coefficients of \( u^k \) on both sides of~\eqref{eq:return-factors}, we obtain
\[
(\beta\pi + x)C_k = \beta(\rho g_{k - 1} - g_k)\pi - f_k xB^k,
\qquad k = 1,\ldots,N + 1,
\]
where \( f_k = 0 \) for \( k > n \).
Taking \( \beta = 1 \) and \( x = e_i - \pi \) gives
\begin{equation}
\label{eq:return-coefficients}
e_i C_k = (\rho g_{k - 1} - g_k)\pi - f_k(e_i - \pi)B^k,
\qquad i \in J,\ k = 1,\ldots,N + 1.
\end{equation}
For \( k = 1 \), formula~\eqref{eq:return-coefficients} reduces to
\( e_i C_1 = e_i B + (\rho - g_1 - 1)\pi \), since \( f_1 = -1 \) and
\( \pi B = \pi \).
Thus \( C_1 = B \) precisely when \( g_1 = \rho - 1 = 1/8 \).

For \( k = 2,\ldots,N + 1 \), comparing~\eqref{eq:return-coefficients} with the
expression for \( e_i C_k \) in Step~\ref{step:action-on-z} gives
\( c_k = \rho g_{k - 1} - g_k \).
Since \( F \) agrees with \( 1 - u \) through degree \( m \) and has degree at
most \( n \), the correction \( -f_k(e_i - \pi)B^k \) to \( c_k\pi \) in row
\( i \) vanishes unless \( m < k \le n \).
In this range, estimate~\eqref{eq:return-powers} and the bound
\( \abs{ f_k } \le 1 \), to be proved in Step~\ref{step:return-matrices}, give
\[
\abs{ f_k(e_i - \pi)B^k } < \frac{1}{64k}\pi,
\qquad i \in J.
\]
To keep the entries of \( C_k \) strictly positive, we therefore aim for
\( c_k \ge 1/(64k) \) whenever \( m < k \le n \).
Since \( \rho = 9/8 \), we can write
\[
c_k = \rho(g_{k - 1} - g_k) + \frac{g_k}{8}.
\]
This suggests choosing \( G \) with positive, nonincreasing coefficients
satisfying \( g_k \ge 1/(8k) \) for \( m < k \le n \).

We chose \( m \) so that~\eqref{eq:return-powers} holds for \( k > m \) and then
\( n > m \) so that \( F \) has no zeros on \( \abs{ u } \le 8 \).
By~\eqref{eq:return-factors}, we can now choose \( G \) without changing the
action of \( H(u) \) on \( Z \).

Since the coefficient of \( u^k \) in \( L_n(u)/8 \) is \( 1/(8k) \) for
\( k = 1,\ldots,n \), we take \( G \) to be the \( N \)th Taylor polynomial of
\( \e^{L_n(u)/8} \) at the origin.
In particular, \( g_0 = 1 \) and \( g_1 = 1/8 \), as required.
For \( N > n \), the coefficients \( g_0,\ldots,g_n \) are independent of
\( N \).
By~\eqref{eq:return-coefficients}, increasing \( N \) therefore leaves \( C_k \)
unchanged throughout the range \( m < k \le n \) where the correction may occur.
The same uniform convergence argument as in Step~\ref{step:action-on-z} now
allows us to choose \( N > n \) so large that \( G \) has no zeros on
\( \abs{ u } \le 8 \).

\step[Positivity of the return matrices.]\label{step:return-matrices}%
For \( k = 2,\ldots,N + 1 \), we shall prove the coordinatewise inequality
\( \abs{ f_k(e_i - \pi)B^k } < c_k\pi \) for every \( i \in J \).

For \( d \in \N \) and \( t \in \R \), write
\( \e^{tL_d(u)} = \sum_{k = 0}^{+\infty} a_k u^k \).
Differentiating and using \( L_d'(u) = 1 + u + \dotsc + u^{d - 1} \), we obtain
the recurrence
\[
k a_k = t \sum_{j = \max(0,k - d)}^{k - 1} a_j,
\qquad k \in \N.
\]
Taking \( d = m \) and \( t = -1 \) gives \( a_k = f_k \) for
\( k = 0,\ldots,n \).
We prove \( \abs{ f_k } \le 1 \) by induction, starting from \( f_0 = 1 \).
For \( 1 \le k \le n \), suppose that \( \abs{ f_j } \le 1 \) for
\( 0 \le j < k \).
The recurrence then gives
\[
k\abs{ f_k }
\le \sum_{j = \max(0,k - m)}^{k - 1} \abs{ f_j }
\le \min(k,m)
\le k.
\]
Dividing by \( k \) proves the claim.

Taking \( d = n \) and \( t = 1/8 \) in the same recurrence, we have
\( a_k = g_k \) for \( k = 0,\ldots,N \).
The sum always contains \( g_{k - 1} \), so induction starting from
\( g_0 = 1 \) gives \( g_k > 0 \) for \( k = 1,\ldots,N \).
For \( k = 1,\ldots,n \) the sum also contains \( g_0 = 1 \), so
\( g_k \ge 1/(8k) \).
Moreover, for \( k = 2,\ldots,N \), every term of the sum except \( g_{k - 1} \)
also occurs in the sum obtained by replacing \( k \) with \( k - 1 \).
By positivity,
\[
k g_k \le (k - 1)g_{k - 1} + \frac18 g_{k - 1} < k g_{k - 1}.
\]
Since \( g_1 = 1/8 \), it follows that
\[
1 = g_0 > g_1 > \dotsc > g_N > 0.
\]

We can now compare the two terms in~\eqref{eq:return-coefficients}.
Since \( \rho = 9/8 \) and \( g_{N + 1} = 0 \), the monotonicity of the
coefficients gives \( c_k = \rho g_{k - 1} - g_k \ge g_{k - 1}/8 > 0 \) for
\( k = 2,\ldots,N + 1 \).
As \( \pi \) has strictly positive entries, so does \( c_k\pi \).
The correction \( -f_k(e_i - \pi)B^k \) vanishes unless \( m < k \le n \).
In this range, \( \abs{ f_k } \le 1 \) and~\eqref{eq:return-powers} give
\[
\abs{ f_k(e_i - \pi)B^k } < \frac{1}{64k}\pi \le \frac{g_k}{8}\pi \le c_k\pi,
\qquad i \in J.
\]
Thus \( C_2,\ldots,C_{N + 1} \) have strictly positive entries.

\step[Construction of the extension.]\label{step:extension-construction}%
By Steps~\ref{step:choice-of-g} and~\ref{step:return-matrices}, \( C_1 = B \),
\( g_0,\ldots,g_N \) are positive and \( C_2,\ldots,C_{N + 1} \) have strictly
positive entries.
With these coefficients we form \( K \) as in~\eqref{eq:layer-rates} and put
\( Q' = b(K - \rho I) \).
Since \( B = I + Q/b \) has nonnegative off-diagonal entries, so do \( K \) and
\( Q' \).

Consider the row of \( K \) corresponding to the state \( (j,i) \), where
\( j = 0,\ldots,N \) and \( i \in J \).
Since \( \pi\ind = 1 \) and \( (e_i - \pi)B^{j + 1} \in Z \), summing the
entries in~\eqref{eq:return-coefficients} for \( k = j + 1 \) gives
\[
e_i C_{j + 1}\ind = \rho g_j - g_{j + 1}.
\]
Hence the sum of this row of \( K \) is
\[
\frac{\rho g_j - g_{j + 1}}{g_j} + \frac{g_{j + 1}}{g_j} = \rho,
\]
where the second term vanishes in the last layer since \( g_{N + 1} = 0 \).

Since \( C_1 = B \) and \( g_1 = 1/8 \), we have
\[
Q'_{00} = b(B - \rho I) = Q - (r/12)I,
\qquad Q'_{01} = bg_1 I = (r/12)I.
\]
All other diagonal blocks equal \( -b\rho I = -r'I \).
Thus \( Q' \) is conservative and has the jump and exit rates specified in the
proposition.

For \( j < N \) and \( i \in J \), the jump from \( (j,i) \) to \( (j + 1,i) \)
has rate \( bg_{j + 1}/g_j > 0 \).
Thus the chain can reach the last layer from any state.
Since \( f_{N + 1} = g_{N + 1} = 0 \), formula~\eqref{eq:return-coefficients}
gives \( e_i K_{N0} = e_i C_{N + 1}/g_N = \rho\pi \) for every \( i \in J \).
As every entry of \( \pi \) is positive, the chain can return to any old state
\( (0,i) \).
From there it can reach \( (j,i) \) for every \( j = 1,\ldots,N \), so \( Q' \)
is irreducible.

Finally, Step~\ref{step:choice-of-g} ensures that \( G \) has no zeros on the
disc \( \abs{ u } \le 8 \).
Formula~\eqref{eq:return-factors} shows that \( H(u) \) agrees on \( Z \) with
\( F(uB) \), which is invertible there throughout this disc by
Step~\ref{step:action-on-z}.
Both conditions in Step~\ref{step:extension-spectrum} are therefore satisfied,
so all nonzero eigenvalues of \( Q' \) lie in \( D_{r'} \).
\end{proof}

Every cycle in the weighted directed graph of \( K \) in~\eqref{eq:layer-rates}
meets layer zero.
For \( k =\nobreak 1,\ldots,N + 1 \), the matrix \( C_k \) records the weights
of paths returning to this layer for the first time after \( k \) steps.
Thus in \( H(u) = I - u(C_1 + uC_2 + \dotsb + u^N C_{N + 1}) \) the factor in
parentheses is the polynomial matrix described by Boyle and
Lind~\cite[Remark~3.5]{boyle:lind:small:2002}.
Its constant term \( C_1 = B \) may have negative diagonal entries.
In our construction we must choose the coefficients
in~\eqref{eq:return-coefficients} so that the nonzero eigenvalues of \( Q' \)
lie in \( D_{r'} \), each row of \( K \) sums to \( \rho \) and all entries of
\( C_2,\ldots,C_{N + 1} \) are strictly positive.

\subsection{Proof of Theorem~\ref{thm:singleton}}
\label{sec:singleton-proof}

We shall construct the matrix \( P = I + A \) in Theorem~\ref{thm:singleton} by
successive applications of Proposition~\ref{prop:finite-extension}, starting
with a Markov chain on \( J_0 = \set{ 1,2 } \).
We first explain how to choose its generator \( Q_0 \).

We require the two jump rates to be positive and to sum to one, so that the
nonzero eigenvalue of \( Q_0 \) is its trace \( -1 \), the centre of \( D_1 \).
This leaves us free to choose the jump rate from state \( 1 \) to state \( 2 \).

By Proposition~\ref{prop:finite-extension}, the first extension with \( r = 1 \)
increases the exit rate at state \( 1 \) by \( 1/12 \), and each subsequent
increase is three quarters of the preceding one.
The total increase is therefore
\[
\frac{1}{12}\sum_{n = 0}^{+\infty}\lrp[\Big]{ \frac{3}{4} }^n = \frac{1}{3}.
\]
For \( p_{11} \) to vanish, the exit rate at state \( 1 \) in the limiting
generator \( A \) must equal one.
We therefore take
\[
Q_0 =
\begin{pmatrix}
-2/3 & 2/3\\
 1/3 & -1/3
\end{pmatrix}.
\]

\begin{proof}[Proof of Theorem~\textnormal{\ref{thm:singleton}}]
\resetsteps \step[Construction of the finite chains.]
Put \( r_n = (3/4)^n \) for \( n \in \N_0 \).
Starting with \( Q_0 \), we apply Proposition~\ref{prop:finite-extension}
repeatedly, with \( r = r_n \) at the \( (n + 1) \)st extension.
Since \( -1 \in D_{r_0} \) and \( r_{n + 1} = 3r_n/4 \), this gives a sequence
\( (Q_n)_{n \ge 0} \) of finite irreducible conservative \( Q \)-matrices on
increasing sets \( J_n \) such that all nonzero eigenvalues of \( Q_n \) lie in
\( D_{r_n} \).

\step[The limiting generator.]\label{step:limiting-generator}%
We identify the sets \( J_n \) with initial segments of \( \N \) and extend each
\( Q_n \) by zero outside \( J_n \times J_n \), retaining the notation \( Q_n \)
for the extended matrix.
For \( i \in J_n \), Proposition~\ref{prop:finite-extension} shows that the only
nonzero entries in the \( i \)th row of \( Q_{n + 1} - Q_n \) are the new jump
rate \( r_n/12 \) and the diagonal correction \( -r_n/12 \).
Thus the \( \ell^1 \)-norm of this row is \( 2r_n/12 \).
For \( i \in J_{n + 1} \setminus J_n \), the \( i \)th row of the difference
coincides with that of \( Q_{n + 1} \).
Since \( Q_{n + 1} \) is conservative and the exit rate at \( i \) is
\( r_{n + 1} \), this row has \( \ell^1 \)-norm \( 2r_{n + 1} \).
For \( i \in \N \setminus J_{n + 1} \), the \( i \)th row of the difference
vanishes.
Since \( r_{n + 1} = 3r_n/4 > r_n/12 \), we have
\( \norm{ Q_{n + 1} - Q_n } = 2r_{n + 1} \), and hence
\[
\sum_{n = 0}^{+\infty}\norm{ Q_{n + 1} - Q_n }
= 2\sum_{n = 0}^{+\infty} r_{n + 1}
< +\infty.
\]
Thus \( (Q_n)_{n \ge 0} \) converges in operator norm to an operator \( A \) on
\( \ell^1 \).
As a norm limit of finite-rank operators, \( A \) is compact.
For each \( i \in \N \), the \( i \)th row of \( Q_n \) converges in
\( \ell^1 \) to the corresponding row of \( A \).
In particular, convergence is coordinatewise, so the off-diagonal entries of
\( A \) are nonnegative.
By continuity of the summation functional on \( \ell^1 \), each row of \( A \)
sums to zero.
Any two states belong to some \( J_n \), and every path of positive jump rates
between them persists at all subsequent stages.
Thus \( A \) is irreducible.

Fix a state \( i \) and let \( j \) be the least index such that
\( i \in J_j \).
If \( j = 0 \), then \( i \) is one of the two initial states.
Otherwise \( i \in J_j \setminus J_{j - 1} \), so \( i \) first appears at the
\( j \)th extension.
The subsequent increases in its exit rate sum to
\[
\sum_{n = j}^{+\infty}\frac{r_n}{12}
= \frac{1}{3}\sum_{n = j}^{+\infty}(r_n - r_{n + 1})
= \frac{r_j}{3}.
\]
For the two initial states this gives the limiting exit rates
\( q_1 = 2/3 + 1/3 = 1 \) and \( q_2 = 1/3 + 1/3 = 2/3 \).
For \( j \in \N \), each state added at the \( j \)th extension starts with exit
rate \( r_j \), so its exit rate in \( A \) is \( r_j + r_j/3 = 4r_j/3 \le 1 \).

\step[The spectrum of \( A \).]
Suppose that \( \lambda \in \sigma(A) \setminus \set{ 0 } \).
Since \( A \) is compact, the Riesz--Schauder theorem implies that \( \lambda \)
is an isolated eigenvalue (see~\cite[Theorem~III.6.26]{kato:perturbation:1995}).
Choose a nonzero vector \( x \) such that \( Ax = \lambda x \).
Let \( U \) be an open disc centred at \( \lambda \) such that
\( 0 \notin \overline{U} \) and
\( \overline{U} \cap \sigma(A) = \set{ \lambda } \).

By Proposition~\ref{prop:finite-extension}, the spectrum of \( Q_n \) lies in
the disc \( \abs{ z } \le 9r_n/8 \), which is disjoint from \( \overline{U} \)
for all sufficiently large \( n \).
For such \( n \) the resolvent \( (zI - Q_n)^{-1} \) is holomorphic on a
neighbourhood of \( \overline{U} \)
(see~\cite[Theorem~III.6.7]{kato:perturbation:1995}).
To pass to the limit on \( \partial U \), we write
\[
zI - Q_n = \lrp[\big]{ I - (Q_n - A)(zI - A)^{-1} }(zI - A).
\]
By the same theorem, the resolvent of \( A \) is holomorphic on a neighbourhood
of \( \partial U \) and hence continuous in operator norm.
It is therefore bounded on the compact set \( \partial U \).
Together with \( Q_n \to A \) in operator norm, this implies that the first
factor on the right-hand side tends uniformly to \( I \) on \( \partial U \) as
\( n \to +\infty \).
By the Neumann series, so does its inverse.
Thus \( (zI - Q_n)^{-1} \to (zI - A)^{-1} \) uniformly on \( \partial U \) as
\( n \to +\infty \).

Since \( Ax = \lambda x \), we have \( (zI - A)^{-1}x = x/(z - \lambda) \) for
\( z \in \partial U \).
Integrating counterclockwise along \( \partial U \) and applying Cauchy's
theorem and integral formula coordinatewise, we obtain
\[
0
= \frac{1}{2\pi\mathrm{i}}
  \int_{\partial U} (zI - Q_n)^{-1}x\dd z \to \frac{1}{2\pi\mathrm{i}}
  \int_{\partial U}\frac{x}{z - \lambda}\dd z
= x
\]
as \( n \to +\infty \), contradicting \( x \ne 0 \).
Thus \( \sigma(A) \subseteq \set{ 0 } \).
By conservativity, the range of \( A \) is contained in \( \ell^1_0 \), so
\( A \) is not surjective and \( 0 \in \sigma(A) \).
Hence \( \sigma(A) = \set{ 0 } \).

Put \( P = I + A \) and write \( P = (p_{ij})_{i,j \in \N} \).
All exit rates of \( A \) are at most one, so \( P \) is stochastic.
Moreover, \( p_{11} = 1 - q_1 = 0 \).
Since \( P \) and \( A \) have the same off-diagonal entries and \( A \) is
irreducible, \( P \) is irreducible as well.
Finally \( P - I \) is compact and \( \sigma(P) = 1 + \sigma(A) = \set{ 1 } \).
\end{proof}

Note that the matrix \( P \) constructed above has exactly \( 2N + 1 \) zero
diagonal entries, where \( N \) is the number of layers added in the first
extension.
To see this, recall from Step~\ref{step:limiting-generator} that the limiting
exit rate at a state added in the \( j \)th extension is
\( 4r_j/3 = (3/4)^{j - 1} \).
Thus the diagonal entries vanish precisely at state \( 1 \) and at the two
states in each of the \( N \) layers added in the first extension.
As we can choose \( N \) arbitrarily large, we obtain infinitely many such
matrices even up to relabelling of the states.

\subsection{Growth of the inverse norm}
\label{sec:logarithmic-problem}

We now explain how the logarithmic bound~\eqref{eq:logarithmic-bound} is related
to the Huijsmans--de~Pagter problem.

Let \( A \) be a bounded operator on \( \ell^1(J) \), where \( J \) is a
nonempty finite or countably infinite set.
We write \( s(A) = \max\set{ \re z \colon z \in \sigma(A) } \) for its
\emph{spectral bound}.
Applying~\cite[Proposition~IV.2.2 and Corollary~IV.2.4]{engel:nagel:2000} to the
uniformly continuous semigroup generated by \( -A \), we obtain
\begin{equation}
\label{eq:inverse-growth}
\inf_{a > 0}\frac{\log\norm{ \e^{-aA} }}{a}
= \lim_{a \to +\infty}\frac{\log\norm{ \e^{-aA} }}{a}
= s(-A).
\end{equation}
Let \( T = (\e^{tA})_{t \in \R} \) and fix \( C > 0 \).
Dividing~\eqref{eq:logarithmic-bound} by \( a \) and taking the infimum over
\( a > 0 \), we see that the logarithmic bound holds if and only if
\[
\norm{ A } \le C s(-A).
\]

By Theorem~\ref{thm:main} and uniformisation (Section~\ref{sec:sharp-bound}),
every nonzero generator of a Markov group on \( \ell^1 \) is of the form
\( A = q(P - I) \), where \( q > 0 \) and \( P \ne I \) is a stochastic matrix
on \( \N \).
Conversely, if \( A = q(P - I) \), then for every \( t \ge 0 \)
Lemma~\ref{lem:poisson-mixture} expresses \( \e^{tA} \) as a convex combination
of the powers of \( P \) with Poisson weights of mean \( qt \).
Thus every operator of this form generates a Markov group.

For \( A = q(P - I) \) as above, we have \( \sigma(-A) = q(1 - \sigma(P)) \).
Since \( \norm{ P } = 1 \), the spectrum of \( P \) lies in the closed unit
disc.
Hence
\[
s(-A) = q\lrp[\big]{ 1 - \min\set{ \re z \colon z \in \sigma(P) } } \ge 0,
\]
with equality precisely when \( \sigma(P) = \set{ 1 } \).
For \( s(-A) > 0 \), the optimal constant in~\eqref{eq:logarithmic-bound} is
\( \norm{ A }/s(-A) \).
If \( s(-A) = 0 \), \eqref{eq:logarithmic-bound} would force \( A = 0 \),
contrary to our assumption.

Thus there exists a Markov group \( T \) on \( \ell^1 \) for which
\eqref{eq:logarithmic-bound} fails for every \( C > 0 \) if and only if there
exists a stochastic matrix \( P \ne I \) on \( \N \) with spectrum
\( \set{ 1 } \).
Theorem~\ref{thm:singleton} provides such a matrix.

\begin{corollary}
\label{cor:subexponential-inverse}
Let \( P = (p_{ij})_{i,j \in \N} \) be an irreducible stochastic matrix with
\( \sigma(P) = \set{ 1 } \) and \( p_{11} = 0 \).
Then \( A = P - I \) has norm two and spectrum \( \set{ 0 } \).
The Markov group \( T \) generated by \( A \) satisfies
\[
\lim_{t \to +\infty}\frac{\log\norm{ T(-t) }}{t} = 0.
\]
In particular, for every fixed \( C > 0 \) and all sufficiently large \( t \),
\[
t\norm{ A } > C\log\norm{ T(-t) }.
\]
Moreover, \( (T(t)e_i)(j) > 0 \) for all \( i,j \in \N \) and every \( t > 0 \).
\end{corollary}

\begin{proof}
Since \( p_{11} = 0 \), the first row of \( A = P - I \) has norm two.
As \( \norm{ P } = 1 \), we have \( \norm{ A } = 2 \).
Moreover, \( \sigma(A) = \sigma(P) - 1 = \set{ 0 } \), so the asserted limit
follows from~\eqref{eq:inverse-growth}.
Since \( \norm{ A } = 2 \), the logarithmic bound fails for every fixed
\( C > 0 \) and all sufficiently large \( t \).

By Lemma~\ref{lem:poisson-mixture},
\( T(t) = \e^{-t}\sum_{n = 0}^{+\infty}(t^n/n!)P^n \) for \( t \ge 0 \).
For any \( i,j \in \N \), irreducibility gives an \( n \in \N \) with
\( (P^n)_{ij} > 0 \).
The corresponding Poisson weight is positive for every \( t > 0 \), so
\( (T(t)e_i)(j) > 0 \).
\end{proof}

For any group \( T \) as in Corollary~\ref{cor:subexponential-inverse},
\eqref{eq:lower-bound} holds on all of \( \ell^1 \) with
\( c = 1/\norm{ T(-a) } \) for every \( a > 0 \).
Thus even under this stronger hypothesis no absolute constant \( C > 0 \) gives
the bound \( a\norm{ A } \le C\log(1/c) \) for all \( c \in (0,1] \).

\begin{remark}
\label{rem:inverse-norm-growth}
The inverse norms of two Markov groups whose generators have the same norm may
grow at very different rates.
For the matrix \( P \) of Theorem~\ref{thm:singleton}, let \( A = P - I \) and
\( T(t) = \e^{tA} \) as in Corollary~\ref{cor:subexponential-inverse}.
Since \( \norm{ A } = 2 \), Theorem~\ref{thm:main} gives
\[
\norm{ T(-t) } \ge 1 + 2t,
\qquad t > 0.
\]
Thus \( \norm{ T(-t) } \to +\infty \) while \( t^{-1}\log\norm{ T(-t) } \to 0 \)
as \( t \to +\infty \).
For the pure birth process in Example~\ref{ex:pure-birth} with \( q = 1 \), the
generator also has norm two, but the inverse norm at \( t \) is \( \e^{2t} \).
\end{remark}

\subsection{Finite chains and Kingman's constants}
\label{sec:kingman-constants}

We can also violate~\eqref{eq:logarithmic-bound} at the fixed time \( a = 1 \)
by rescaling the generators \( Q_n \) of the finite chains constructed in
Section~\ref{sec:singleton-proof}.
We compare \( s(-Q_n) \) with \( \norm{ Q_n } \) on the original state space
\( J_n \).

By Step~\ref{step:zero-mass-powers} of the proof of
Proposition~\ref{prop:finite-extension}, zero is a simple eigenvalue of
\( Q_n \).
Since \( J_n \) has at least two elements, \( Q_n \) has a nonzero eigenvalue.
By construction, all such eigenvalues lie in \( D_{r_n} \), where
\( r_n = (3/4)^n \).
Hence
\[
7r_n/8 \le s(-Q_n) \le 9r_n/8.
\]

As we saw in Step~\ref{step:limiting-generator} of the proof of
Theorem~\ref{thm:singleton}, the subsequent extensions increase the exit rate at
each state of \( J_n \) by \( r_n/3 \) in total.
Since the largest limiting exit rate is one and is attained at state \( 1 \), we
have
\[
\norm{ Q_n } = 2\lrp[\Big]{ 1 - \frac{r_n}{3} } \ge \frac{4}{3}.
\]

\begin{corollary}
\label{cor:finite-log-failure}
For every \( C > 0 \) there is a finite irreducible conservative \( Q \)-matrix
\( Q \) such that \( \norm{ Q } > C\log\norm{ \e^{-Q} } \).
\end{corollary}

\begin{proof}
Since \( s(-Q_n) \to 0 \) as \( n \to +\infty \) and \( \norm{ Q_n } \ge 4/3 \)
for every \( n \), we can choose \( n \) such that
\( \norm{ Q_n } > C s(-Q_n) \).
For this fixed \( n \), \eqref{eq:inverse-growth} with \( A = Q_n \) gives
\( t\norm{ Q_n } >\nobreak C\log\norm{ \e^{-tQ_n} } \) for all sufficiently
large \( t \).
For any such \( t \), the matrix \( Q = tQ_n \) has the required properties.
\end{proof}

\begin{remark}[Kingman's constants]
\label{rem:kingman-constants}
The same construction shows that the condition \( s(-Q) \le 1 \) does not
suffice to bound \( \norm{ Q } \) independently of the number of states.
In the notation of~\cite[Theorem~3]{kingman:spectra:2006}, let \( k_N \) be the
supremum of \( \norm{ Q } \) over all bounded \( Q \)-matrices on \( N \) states
satisfying this condition, and let \( k \) be the corresponding supremum on a
countably infinite set.
In both cases we allow negative row sums.
Kingman~\cite[Theorem~3, (3.9)]{kingman:spectra:2006} proved that
\( k_N \le 2\sqrt{N} \) for every \( N \in \N \).

After \( n \) extensions we have the matrix \( Q_n \) on \( \abs{ J_n } \)
states.
Since \( s(-Q_n) \ge 7r_n/8 > 0 \), we can divide \( Q_n \) by \( s(-Q_n) \),
obtaining a conservative matrix \( \haQ_n \) with \( s(-\haQ_n) = 1 \).
Its norm is at least \( (4/3)/(9r_n/8) \) and therefore tends to infinity as
\( n \to +\infty \).
Since adjoining isolated absorbing states preserves both the norm and the
spectral bound, \( k_N \to +\infty \) as \( N \to +\infty \) and
\( k = +\infty \).

In contrast, Corollary~\ref{cor:matrix-bound} gives
\( K_N(M) \le K(M) \le M - 1 \) for \( M > 1 \), uniformly in \( N \).
\end{remark}

The same finite chains also give information about the spread of a matrix
\( S \), that is, the diameter \( \operatorname{diam}\sigma(S) \) of its
spectrum.
For \( d \ge 3 \), Drnov\v{s}ek~\cite[Theorem~2.6]{drnovsek:spread:2021} proved
that every nonnegative \( d \times d \) matrix \( S \) of spectral radius one
with a zero diagonal entry satisfies
\( \operatorname{diam}\sigma(S) > 2/(2 + \sqrt{2d}) \).
He asked for the infimum of the spread in this class for each fixed
dimension~\cite[p.~799]{drnovsek:spread:2021}.

Our construction shows that these infima tend to zero as \( d \to +\infty \).
We first consider the dimensions \( d = \abs{ J_n } \).
For \( n \ge 0 \), we normalise \( Q_n \) by its largest exit rate
\( {a_n = \norm{ Q_n }/2 = 1 - r_n/3} \) and put \( S_n = I + Q_n/a_n \) on
\( J_n \).
Then \( S_n \) is stochastic, and since this rate is attained at state \( 1 \),
we have \( (S_n)_{11} = 0 \).
It is irreducible since its positive off-diagonal entries occur in the same
positions as those of \( Q_n \).
The disc \( D_{r_n} \) has diameter \( r_n/4 \) and every point in it has
modulus at most \( 9r_n/8 \).
The inclusion \( \sigma(Q_n) \subseteq \set{ 0 } \cup D_{r_n} \) therefore gives
\[
\operatorname{diam}\sigma(S_n)
= \frac{\operatorname{diam}\sigma(Q_n)}{a_n}
\le \frac{9r_n}{8a_n} \to 0
\qquad \text{as } n \to +\infty.
\]

Since \( 1 \in \sigma(S_n) \), adjoining an identity block of any size to
\( S_n \) leaves its spectrum unchanged.
Thus the infima in Drnov\v{s}ek's question tend to zero as \( d \to +\infty \).
This argument does not determine the infimum for a fixed dimension.
The spectra of the irreducible matrices \( S_n \) concentrate at \( 1 \) even
though \( \norm{ S_n - I } = 2 \) for every \( n \).

\subsection{Further consequences of Theorem~\ref{thm:singleton}}
\label{sec:singleton-consequences}

Fix any matrix \( P \) as in Theorem~\ref{thm:singleton}.
Since \( p_{11} = 0 \), \( P \) does not dominate \( I \).
By the criteria recalled in Section~\ref{sec:history-singleton}, this limits how
rapidly the powers of \( P - I \) can decay and how slowly the negative powers
of \( P \) can grow.
Throughout this subsection we work on complex \( \ell^1 \) so that we can apply
the results of Drnov\v{s}ek~\cite{drnovsek:unipotent:2007} and
Zhang~\cite{zhang:spectral:1993} directly.

Since \( \sigma(P - I) = \set{ 0 } \), the spectral radius formula gives
\( \norm{ (P - I)^n }^{1/n} \to 0 \) as \( n \to +\infty \).
For each fixed \( c > 0 \), these roots are therefore less than
\( \e^{-(c + 1)} \) for all sufficiently large \( n \), so
\[
\e^{cn}\norm{ (P - I)^n } \le \e^{-n} \to 0
\qquad \text{as } n \to +\infty.
\]
Thus \( (P - I)^n \) tends to zero in norm faster than any exponential.
Yet the \( n \)th roots themselves cannot satisfy
\( \norm{ (P - I)^n }^{1/n} = o(1/n) \), since on the Dedekind complete Banach
lattice \( \ell^1 \) this would imply \( P \ge I \) by Drnov\v{s}ek's
criterion~\cite[Corollary~1]{drnovsek:unipotent:2007}.

Similarly, \( \sigma(P^{-1}) = \set{ 1 } \) gives
\( \norm{ P^{-n} }^{1/n} \to 1 \) as \( n \to +\infty \).
For each \( c > 0 \), these roots are eventually less than \( \e^{c/2} \), so
\[
\e^{-cn}\norm{ P^{-n} } \le \e^{-cn/2} \to 0
\qquad \text{as } n \to +\infty.
\]
Thus \( \norm{ P^{-n} } \) grows subexponentially, as does
\( \norm{ \e^{-t(P - I)} } \) by Corollary~\ref{cor:subexponential-inverse}.
However, if \( \norm{ P^{-n} } = O(\exp(bn^{\alpha})) \) for some \( b > 0 \)
and \( \alpha \in (0,1/2) \), Zhang's
theorem~\cite[Theorem~5.1]{zhang:spectral:1993} would again give \( P \ge I \).
In particular, the negative powers of \( P \) are unbounded.

In Corollary~\ref{cor:zhang-schaefer} we use this fact to show that \( P \)
cannot be an isometry.
This gives negative answers to Zhang's
questions~\cite[Questions~2 and~4]{zhang:aspects:1992} and, on passing to the
adjoint, to Schaefer's question~\cite[p.~74]{schaefer:groups:1982}
on \( C(K) \).

\begin{corollary}
\label{cor:zhang-schaefer}
Let \( P \) be as in Theorem~\textnormal{\ref{thm:singleton}}.
Then \( P \) is a positive contraction with spectrum \( \set{ 1 } \) and is not
an isometry.
Its adjoint \( P^* \) is a nonidentity Markov operator on \( C(\beta\N) \) with
the same spectrum.
\end{corollary}

Here \( \beta\N \) denotes the Stone--\v{C}ech compactification of the discrete
space \( \N \).
Restriction to \( \N \) identifies \( C(\beta\N) \) isometrically with
\( \ell^{\infty} \)~\cite[p.~86]{albiac:kalton:banach:2016}.
Since \( \N \) is dense in \( \beta\N \), this identification preserves the
order in both directions.

\begin{proof}
The stochastic matrix \( P \) is a positive contraction.
If \( P \) were an isometry, its inverse would also be an isometry, giving
\( \norm{ P^{-n} } = 1 \) for every \( n \in \N \), a contradiction.

The adjoint \( P^* \) acts on \( \ell^{\infty} \) by
\( (P^*f)(i) = \sum_{j \in \N} p_{ij} f(j) \) for \( i \in \N \).
Since each row of \( P \) is a probability vector, \( P^* \) is positive and
fixes the constant function one.
Thus \( P^* \) is a Markov operator on \( C(\beta\N) \) with
\( \sigma(P^*) = \sigma(P) = \set{ 1 } \).
Yet for the indicator \( f \) of the first state we have
\( (P^*f)(1) = p_{11} = 0 \ne f(1) \), and hence \( P^* \ne I \).
\end{proof}

This zero entry \( p_{11} \) shows that \( P \) dominates no positive multiple
of \( I \).
Since the resolvent set \( \C \setminus \set{ 1 } \) contains zero and is both
connected and unbounded, Zhang's theorem~\cite[Theorem~2.6]{zhang:spectral:1993}
gives \( P^n \ge \delta I \) for some \( n \in \N \) and \( \delta > 0 \).
Hence \( n \ge 2 \).
By the spectral mapping theorem, \( \sigma(P^n) = \set{ 1 } \).
Moreover, \( P^n \ne I \), since otherwise the negative powers of \( P \) would
be periodic and hence bounded.
By stochasticity, \( P^n \) cannot dominate \( I \), so in particular
\( \delta < 1 \).
Thus \( P^n \) itself is a counterexample to the Huijsmans--de~Pagter problem,
even though its diagonal entries are bounded away from zero.

We can in fact prescribe any lower bound \( \epsilon \in (0,1) \) for the
diagonal entries and require all entries to be strictly positive.

\begin{corollary}[Counterexamples with strictly positive entries]
\label{cor:huijsmans-pagter}
For every \( \epsilon \in (0,1) \) there exists a stochastic matrix
\( P_\epsilon \) on \( \N \) with strictly positive entries and
\( \sigma(P_\epsilon) = \set{ 1 } \) such that \( P_\epsilon \) dominates
\( \epsilon I \) but does not dominate \( I \).
\end{corollary}

\begin{proof}
Choose an irreducible stochastic matrix \( P \) on \( \N \) as in
Theorem~\ref{thm:singleton}.
Let \( T \) be the Markov group generated by \( A = P - I \)
(Corollary~\ref{cor:subexponential-inverse}).
Put \( P_\epsilon = T(t) \), where \( t = -\log\epsilon > 0 \).
Since \( \sigma(A) = \set{ 0 } \), the spectral mapping theorem gives
\( \sigma(P_\epsilon) = \set{ 1 } \).
Keeping only the \( n = 0 \) term in the Poisson expansion of \( T(t) \), we
obtain \( P_\epsilon \ge \e^{-t}I = \epsilon I \).
By Corollary~\ref{cor:subexponential-inverse}, all entries of \( P_\epsilon \)
are strictly positive.
Since each row sums to one, every diagonal entry is less than one, so
\( P_\epsilon \) does not dominate \( I \).
\end{proof}

\section*{Acknowledgements}

I am very grateful to Wojciech Chojnacki, Adam Bobrowski and Elżbieta Ratajczyk,
who heard me speak about the proof at our seminar and later read an early draft
of the manuscript.
Their thoughtful comments have greatly improved the paper.

\bibliographystyle{aomplain}
\bibliography{references}
\end{document}